\documentclass[11pt]{amsart}
\usepackage{amssymb,amsmath,mathtools}
\usepackage[margin=1.1in]{geometry}
\usepackage{booktabs}
\usepackage{hyperref}

\newtheorem{theorem}{Theorem}[section]
\newtheorem{proposition}[theorem]{Proposition}
\newtheorem{lemma}[theorem]{Lemma}
\newtheorem{corollary}[theorem]{Corollary}
\theoremstyle{definition}
\newtheorem{definition}[theorem]{Definition}
\newtheorem{example}[theorem]{Example}
\theoremstyle{remark}
\newtheorem{remark}[theorem]{Remark}

\newcommand{\tr}{\operatorname{Tr}}
\newcommand{\Cov}{\operatorname{Cov}}
\newcommand{\Var}{\operatorname{Var}}
\newcommand{\Btr}{\mathcal B_{\mathrm{tr}}}
\newcommand{\Bv}{\mathcal B^{\vee}}
\newcommand{\abs}[1]{\lvert #1\rvert}
\newcommand{\norm}[1]{\lVert #1\rVert}
\newcommand{\ip}[2]{\langle #1,#2\rangle}
\newcommand{\vr}{\varrho}
\newcommand{\ran}{\operatorname{ran}}
\newcommand{\rank}{\operatorname{rank}}
\newcommand{\adj}{\operatorname{adj}}

\begin{document}

\title[Both sides of Hayashi's trace-norm uncertainty relation]{Both sides of Hayashi's trace-norm uncertainty relation: two-fermion corrections and commutant duality}
\author{Tomoharu Suzuki}
\address{Japan}
\date{}

\begin{abstract}
For two observables $A,B$ in a state $\rho$ on $\mathbb C^d$, let $D$ be the determinant of their real covariance matrix and put $H=i\rho^{1/2}[A,B]\rho^{1/2}$. Hayashi's bound is $D\ge (\mathrm{Tr}|H|)^2/4$. For every state this bound is the largest quasiconvex minorant, and hence the largest convex one, of the infimum of $D$ at fixed commutator, as a function of the commutator. In particular, after subtraction of the squared covariance, the bounds of Kimura et al.\ and Yamashita et al.\ considered here are dominated by Hayashi's bound. We strengthen Hayashi's inequality using the second elementary symmetric function $e_2$ on the Jordan parts $H_+,H_-$. A sharp estimate in terms of the Helstrom overlap controls the difference $e_2(H_+)-e_2(H_-)$ after subtraction of a two-fermion Robertson term. On the equality set the corrected difference vanishes. For faithful states the uncorrected difference can be nonzero there only if the balanced complexified observable has rank at least two. Let $\lambda_1\le\cdots\le\lambda_d$ be the eigenvalues of $\rho$, with $\mathrm{rank}\,\rho\ge 2$. The best coefficient of the absolute uncorrected difference as an additive improvement is $(\lambda_1+\lambda_2)/\lambda_3$ for $d=3$ and zero for non-tracial states in $d\ge4$. A weighted correction holds for all states in every dimension. We also compare the restrictions of one functional to the matrix algebra and its commutant. These give a dual bound and Hayashi's bound, respectively. Neither dominates the other for any faithful non-tracial state in dimension at least three. A symmetric splitting of the covariance yields a further two-fermion inequality for arbitrary states.
\end{abstract}

\maketitle

\section{Introduction}\label{sec:intro}

Let $\rho$ be a state on $\mathbb C^d$ and $A,B$ self-adjoint. Hayashi's trace-norm uncertainty relation \cite[Exercise~7.15, (7.39)]{Hayashi} reads
\[
D(A,B):=\Var(A)\Var(B)-\Cov(A,B)^2\ \ge\ \Btr:=\tfrac14\bigl(\tr\abs{\vr[A,B]\vr}\bigr)^2,\qquad\vr=\rho^{1/2},
\]
and, writing $D=D(A,B)$, refines $D\ge\frac14\abs{\tr\rho[A,B]}^2$, the covariance refinement due to Schr\"odinger of the Robertson bound $\Var(A)\Var(B)\ge\frac14\abs{\tr\rho[A,B]}^2$ \cite{Robertson29}; we call $\frac14\abs{\tr\rho[A,B]}^2$ the Robertson term. We ask how much the determinant $D$ can exceed Hayashi's bound, and what information is lost when only the commutator is retained.

The answer to the first question is an overlap. After a change of frame, $2(\sqrt D-\sqrt{\Btr})$ is the Helstrom overlap of two positive matrices $P,Q$ whose difference is $2i\vr[A,B]\vr$, and Section~\ref{sec:W} bounds this overlap from below by second elementary symmetric functions. For the second question, Section~\ref{sec:layers} shows that no lower bound for $D$ that is a convex, or only quasiconvex, function of the commutator exceeds $\Btr$, and describes the pairs for which $D=\Btr$; Sections~\ref{sec:d3}--\ref{sec:FCA} determine what remains of the two-fermion terms when only the commutator is used. Section~\ref{sec:dual} compares $\Btr$ with a second lower bound for $D$ that is dual to it.

The duality in the title refers to the exchange of an algebra and its commutant in the standard representation. The algebra $M=M_d(\mathbb C)$ acts on the Hilbert--Schmidt space by left multiplication, its commutant $M'$ by right multiplication, and the modular conjugation $J\colon x\mapsto x^{\ast}$ exchanges them, $M'=JMJ$. Hayashi's bound comes from the restriction of one functional to $M'$, and the dual bound from the restriction of the same functional to $M$. The word ``duality'' does not refer here to the dual of a Banach space, and the two bounds are in general different.

The commutator term $\tr\abs{\vr[A,B]\vr}$ is the one in Nagaoka's bound for two-parameter estimation \cite{Nagaoka89,Nagaoka91}, and Hayashi's relation and Nagaoka's bound come from one family of positive matrices. For self-adjoint $W$ with $-1\le W\le1$ the operator $I_2\otimes\rho+i\Omega\otimes\vr W\vr$ on $\mathbb C^2\otimes\mathbb C^d$, $\Omega=\bigl(\begin{smallmatrix}0&1\\-1&0\end{smallmatrix}\bigr)$, is positive, being unitarily equivalent to $\vr(I+W)\vr\oplus\vr(I-W)\vr$; so, with $X_1=\hat A$, $X_2=\hat B$ and its $d\times d$ blocks $\mathcal R_{jk}$, the matrix $\bigl(\tr(X_j\mathcal R_{jk}X_k)\bigr)_{j,k}$ is positive semidefinite with diagonal $\Var(A),\Var(B)$. The real part of its off-diagonal entry has absolute value $\frac12\abs{\tr(W\,i\vr[A,B]\vr)}$, so in a frame with $\Cov(A,B)=0$ its determinant gives, in particular, $D\ge\Btr$ for $W$ the sign of $i\vr[A,B]\vr$, and the Robertson--Schr\"odinger bound for $W=\pm1$. In two-parameter estimation at a faithful state, Yamagata \cite[Theorem~B.1]{Yamagata} forms the same matrices from locally unbiased estimators in place of $A,B$ and obtains Nagaoka's bound, and Holevo's bound \cite{Holevo11} for $W$ a multiple of the identity, from the sum of their entries, optimised over $W$ and the estimators. Hayashi's relation thus comes from the determinant and Nagaoka's bound from the sum of the entries of matrices in the same family. For phases imprinted by commuting generators, the vanishing of this commutator term for the symmetric logarithmic derivatives, $\vr[L_1,L_2]\vr=0$, is the condition of Wang and Qiu \cite[Theorem~2]{WangQiu} for the state to have a decomposition into pure states that loses no quantum Fisher information.

\subsection*{The quantities}
If $D>0$, after an $SL_2(\mathbb R)$ change of frame we may assume that the complexified observable $Z=\hat A+i\hat B$ is balanced, $\tr\rho Z^2=0$ (Section~\ref{sec:prelim}). Put $P=\vr Z^{\ast}Z\vr$, $Q=\vr ZZ^{\ast}\vr$ and $H=i\vr[A,B]\vr$, so that $P-Q=2H$. The algebra $M=M_d(\mathbb C)$ acts on the Hilbert--Schmidt space $\mathcal H$ by left multiplication; put $\xi=\vr$, $\omega_\eta(x)=\ip\eta{x\eta}$ and $\phi_Z=\omega_{Z\xi}-\omega_{Z^{\ast}\xi}$. Each of the first four rows of the following table is the \emph{square of one quarter of a norm}: the quantity is $\bigl(\frac14\norm{\phi_Z|_{\mathcal A}}\bigr)^2$, where $\mathcal A$ is the algebra named in the last column (Proposition~\ref{prop:restrictions}).

\begin{center}
\renewcommand{\arraystretch}{1.3}
\begin{tabular}{@{}lll@{}}
\toprule
quantity & expression & reading (Section~\ref{sec:dual})\\
\midrule
$D$ & $\bigl(\frac14\tr(P+Q)\bigr)^2$ & $\mathcal A=B(\mathcal H)$, no restriction\\
$\Btr$ & $\bigl(\frac14\norm{P-Q}_1\bigr)^2$ & $\mathcal A=M'$, the commutant\\
$\Bv$ & $\bigl(\frac14\norm{Z\rho Z^{\ast}-Z^{\ast}\rho Z}_1\bigr)^2$ & $\mathcal A=M$, the algebra\\
Robertson & $\bigl(\frac14\tr(P-Q)\bigr)^2$ & $\mathcal A=M\cap M'$, the centre\\
$2\delta$ & $\frac12\bigl(\tr(P+Q)-\norm{P-Q}_1\bigr)$ & Helstrom overlap of $P$ and $Q$\\
$T_s$ & $e_2(H_+)-e_2(H_-)$ & two-fermion term of the Jordan parts\\
$T_{PQ}$ & $\frac14\bigl(e_2(P)-e_2(Q)\bigr)$ & two-fermion Robertson term\\
\bottomrule
\end{tabular}
\end{center}

\noindent Here $\delta=\sqrt D-\sqrt{\Btr}$, $T=\abs{T_s}$ and $e_2=\tr\wedge^2$ is the second elementary symmetric function. The name of $T_{PQ}$ is explained by the identity $T_{PQ}=\frac14\tr\bigl(\wedge^2\rho\,[(\wedge^2Z)^{\ast},\wedge^2Z]\bigr)$ of Section~\ref{sec:prelim}, the two-fermion analogue of $\frac14\tr(P-Q)=\frac14\tr\bigl(\rho\,[Z^{\ast},Z]\bigr)$, whose square is the Robertson term.

\subsection*{Main results}
\emph{1. A two-fermion correction in every dimension.} For all $d$ and all states,
\[
-\delta\,a\ \le\ T_s-T_{PQ}\ \le\ \delta\,b,\qquad a=\tr H_+,\ b=\tr H_-,
\]
with best constant $1$ for $d\ge3$, which is attained for some non-faithful states and, for faithful states, approached but attained only in trivial cases (Propositions~\ref{prop:W2-sharp} and \ref{prop:W2-equality}). Consequently $D\ge\Btr+k_{ab}\abs{T_s-T_{PQ}}+\delta^2$ with $k_{ab}=(a+b)/\max(a,b)\in[1,2]$ ($k_{ab}=2$ when $H=0$), and $k_{ab}\ge1+\lambda_1/\lambda_d$ for faithful $\rho$ (Theorem~\ref{thm:W2}). Since $T_{PQ}$ is not determined by $H$, not even together with the covariance matrix of $(A,B)$, but involves the operator $P+Q$ of the balanced frame (Lemma~\ref{lem:TPQ-invariant} and the example after it), this is not a lower bound for $D$ by commutator data alone; bounds of the latter kind are the subject of items 2 and 3. It is the specialisation of a matrix inequality for arbitrary positive $P,Q$ (Theorem~\ref{thm:W1}), whose proof is elementary: the Helstrom overlap controls the discrepancy between $e_2$ of $P,Q$ and $e_2$ of the Jordan parts of $P-Q$. For $\rho=\frac1dI$, $T_{PQ}=0$ and one obtains $D\ge\Btr+2T+\delta^2$, with the coefficient $2$ best possible for $d\ge3$ (Corollary~\ref{cor:tracial}); without the term $\delta^2$ this inequality, with its best coefficient, is known from \cite{SuzukiP39} (Remark~\ref{rem:P39}).

\emph{2. The equality set and dimension three.} For $D>0$, Hayashi's inequality is an equality exactly when $Z\rho Z=0$. For faithful $\rho$ the equality set is stratified by $r=\rank Z$, with $2r\le d$; on the layer $r$ the inertia of $H$ is $(r,r)$ and $T=\abs{T_{PQ}}$, which vanishes for $r=1$ (Proposition~\ref{prop:layers}). The first layer already shows that, for faithful $\rho$, $\sqrt{\Btr}$, as a function of the commutator, is the largest sublinear function below the square root of the best commutator bound, the infimum of $D$ over the pairs with given $[A,B]$; and $\Btr$ is the largest convex minorant of that best bound (Proposition~\ref{prop:envelope}). For every state, faithful or not, $\Btr$ is even its largest quasiconvex minorant, that is, the largest one with convex sublevel sets (Remark~\ref{rem:quasiconvex}). In particular, no positive semidefinite quadratic form in $[A,B]$ that bounds $D$ from below exceeds $\Btr$ anywhere. Bounds above $\Btr$ that are not quasiconvex do exist: the covariance matrix of $(A,B)$ does not change when $\rho$ is tilted to $\rho+it[A,B]$, and Hayashi's bound at the tilted states gives one (Proposition~\ref{prop:tilt}). On the other hand, points of rank two in the equality set show that no inequality $D\ge\Btr+c(\rho)T$ with $c>0$ holds for $d\ge4$ and any $\rho\ne\frac1dI$ of rank at least two (Corollary~\ref{cor:no-weight}), whereas for $d=3$
\[
D\ \ge\ \Btr+\frac{\lambda_1+\lambda_2}{\lambda_3}\,T+\delta^2,
\]
with the best constant for $\rank\rho\ge2$, $\lambda_1\le\lambda_2\le\lambda_3$ being the eigenvalues of $\rho$ (Theorem~\ref{thm:d3}).

\emph{3. A weight in every dimension.} With $\kappa=\lambda_1\lambda_2/(\lambda_{d-1}\lambda_d)$ (set to $0$ for pure states), formed from the eigenvalues of $\rho$ on all of $\mathbb C^d$, and with $e_2^{\max}$, $e_2^{\min}$ the larger and the smaller of $e_2(H_+)$ and $e_2(H_-)$, we prove for all $d$ and all states
\[
\delta\tr\abs H\ \ge\ 2\bigl(\kappa\,e_2^{\max}-e_2^{\min}\bigr),\qquad\text{hence}\qquad D\ \ge\ \Btr+2\bigl(\kappa\,e_2^{\max}-e_2^{\min}\bigr)+\delta^2
\]
(Theorem~\ref{thm:C1} and Corollary~\ref{cor:C1}); this bound does not involve $T_{PQ}$. The weighted term gives a positive contribution exactly when $\kappa\,e_2^{\max}>e_2^{\min}$, and it may be replaced by its positive part, since $\delta\tr\abs H\ge0$; for non-faithful states $\kappa=0$ and it contributes nothing. The two halves have different proofs, and their best weights can differ (Remark~\ref{rem:C1-sharp}). On the side of the larger Jordan trace, $\kappa$ comes from the spectrum of $\wedge^2\rho$ and cannot be increased for $d\ge4$ and $\rank\rho\ge2$ (Theorem~\ref{thm:FCD} and Remark~\ref{rem:C1-sharp}). On the side of the smaller Jordan trace, an eigenvalue comparison of the tails of the spectra of $H_+$ and $H_-$ (Lemma~\ref{lem:tails}) and a majorisation argument (Lemma~\ref{lem:seq}) give the weight $\lambda_1/\lambda_d$, which is at least $\kappa$ for $d\ge3$: if $\rho$ is faithful and $a\le b$, then $\frac{\lambda_1}{\lambda_d}e_2(H_+)-e_2(H_-)\le\delta a$, with the best constant when $\lambda_1<\lambda_{d-1}$ (Theorem~\ref{thm:FWT} and Remark~\ref{rem:C1-sharp}). If the inertia $(n_+,n_-)$ of $H$ satisfies $\min(n_+,n_-)\le1$, then moreover $\kappa T\le\delta\min(a,b)$ (Corollary~\ref{cor:FCA}).

\emph{4. Commutant duality.} The bound $\Btr$ is $\bigl(\frac14\norm{\phi_Z|_{M'}}\bigr)^2$ for a single functional $\phi_Z$; this standard-form reading of Hayashi's term is known from the work of Ozawa and Okamura--Ozawa \cite{Ozawa14,OkamuraOzawa}. The restriction of the same functional to $M$ gives
\[
D\ \ge\ \Bv=\tfrac14\norm{\hat A\rho\hat B-\hat B\rho\hat A}_1^2 ,
\]
with equality, for $D>0$, exactly when $\vr Z^2\vr=0$ (and for every pure state), and with $\Bv=\Btr$ for the tracial state; for every faithful non-tracial $\rho$ in dimension at least three both $\Bv>\Btr$ and $\Bv<\Btr$ occur (Proposition~\ref{prop:dual}). Thus ``both sides'' has two meanings: above and below Hayashi's bound, and the algebra versus its commutant. For faithful $\rho$ we construct two interpolations between these bounds. In the first, $\Btr$ and $\Bv$ correspond respectively to the endpoints $\alpha=\frac12$ and $\alpha=0$ of a family $\frac14N_\alpha^2$ obtained by moving the vectors with $\Delta_\rho^{\alpha}$: we show $D\ge D_\alpha\ge\frac14\max(N_\alpha,N_{1/2-\alpha})^2$, where $D_\alpha$ is the determinant of the matrix obtained by subtracting the Wigner--Yanase--Dyson skew-information matrix from the covariance matrix, and give an example in dimension four with $\Btr=\Bv=0$ and $N_\alpha>0$ for $0<\alpha<\frac12$ (Proposition~\ref{prop:Nalpha} and Example~\ref{ex:Nalpha}). The second keeps the ceiling $D$: every splitting $p(t)+p(1/t)=1$ of the covariance between $M$ and $M'$ gives $D\ge\frac14\max(\mathcal N_p,\mathcal N_{1-p})^2$, with $\Bv$ and $\Btr$ at the two ends of a segment whose midpoint can exceed both (Proposition~\ref{prop:splitting} and Example~\ref{ex:splitting}). The symmetric split $p=\frac12$ extends to arbitrary states. There the two vectors become self-adjoint matrices $h_A,h_B$, and Theorem~\ref{thm:W1} applies to them: for every state, $D\ge\frac14N_{\mathrm{am}}^2+2T_{\mathrm{am}}+\delta_{\mathrm{am}}^2$, with the quantities of Corollary~\ref{cor:tracial} formed from $h_A,h_B$ and with the best coefficient $2$ for every faithful $\rho$ in dimension at least three (Theorem~\ref{thm:symmetric}); for $\rho=\frac1dI$ this is Corollary~\ref{cor:tracial}.

\emph{5. A variational principle and equal power sums.} For faithful $\rho$ and traceless anti-Hermitian $C$, the smallest value $F_\rho(C)$ of $D$ over pairs with $[A,B]=C$ satisfies
\[
\sqrt{F_\rho(C)}=\min\bigl\{\tfrac12\tr\rho(X+Y):\ X,Y\ge0,\ X-Y=iC,\ X\ \text{and}\ Y\ \text{unitarily equivalent}\bigr\}
\]
(Proposition~\ref{prop:variational}). Without the condition of unitary equivalence the minimum is the square root of Hayashi's bound, $N(C)=\frac12\tr\abs{\vr C\vr}$, which gives a criterion for $F_\rho(C)=N(C)^2$; with the condition replaced by $\tr X^2=\tr Y^2$ it is a value $N^{(2)}(C)$ (with $N^{(1)}=N$) that equals the bound by tilted states of Proposition~\ref{prop:tilt} (Proposition~\ref{prop:level2}). The two-fermion corrections of items 1--3, in the forms that depend only on $C$ (Corollaries~\ref{cor:tracial-refined}, \ref{cor:C1}, \ref{cor:FCA} and Theorem~\ref{thm:d3}), already hold for the relaxation $N^{(2)}$: each of the six inequalities of Theorem~\ref{thm:dominance} holds, under its stated hypotheses, with $N^{(2)}(C)-N(C)$ in place of $\delta$, and $N^{(2)}(C)\le\sqrt{F_\rho(C)}$. Where a correction has a sharpness family, its best constant is also the best constant for $N^{(2)}-N$ and for $\sqrt{F_\rho}-N$ (Remark~\ref{rem:bestconst}). For faithful $\rho$ the eigenvalue inequality of Remark~\ref{rem:symmetric-spectrum} extends with the weight $\lambda_1/\lambda_d$ (Proposition~\ref{prop:WG}); this bound is not of the above kind and can exceed $N^{(2)}(C)$. Finally, the natural non-tracial analogue of $T$ admits a quadratic bound, and for $d\ge4$ and $\rho\ne\frac1dI$ no linear one (Proposition~\ref{prop:Tnat}).

\subsection*{Relation to other work}
The present paper grew out of the tracial uncertainty relation in \cite[Corollary~7.3]{SuzukiP39}; Remark~\ref{rem:P39} compares the two. The companion paper \cite{SuzukiIII} concerns the lower side of $\Btr$: there Hayashi's term is written as $(\tr\abs H)^2=\tr H^2+2\max_W\tr\bigl(W\,\wedge^2H\bigr)$, the maximum over self-adjoint contractions $W$ on $\wedge^2\mathbb C^d$ being attained at $W=\wedge^2(\operatorname{sgn}H)$, and lower bounds for $\Btr$ are obtained from particular choices of $W$. The present paper treats the side above $\Btr$. For faithful states, the characterisation of equality in Lemma~\ref{lem:Hayashi-equality} and the statements on rank and inertia in Proposition~\ref{prop:layers}(1),(2) also appear, in an equivalent form, in a manuscript of the author in preparation \cite{SuzukiP17}, as does the remark on \cite[p.~333]{Hayashi} that follows Lemma~\ref{lem:Hayashi-equality}. There the necessity of the condition is derived from the equality case of a determinant inequality for a pair of operators; for a positive determinant that inequality is equivalent, after passing to a balanced frame, to the elementary inequality $L(P,Q)\ge0$ of Lemma~\ref{lem:blocks} with its equality case $PQ=0$. The proofs given here do not depend on \cite{SuzukiP17}, and Lemma~\ref{lem:Hayashi-equality} holds for arbitrary states. The ingredients of our proofs are standard: the Helstrom overlap \cite{Helstrom67}, \cite[Lemma~3.2]{Hayashi}, $e_2=\tr\wedge^2$ \cite{Bhatia}, Cauchy interlacing \cite[Corollary~III.1.5]{Bhatia} and majorisation \cite{Bhatia}. Inequalities of a different type relate trace distance to other overlaps \cite{PowersStormer,FuchsvdGraaf,ACMBMAV} or bound the variation of exterior powers in operator norm \cite{BhatiaFriedland}; we have not found Theorem~\ref{thm:W1} in the literature we checked.

The commutator term of Hayashi's bound has a known expression in the standard form: Ozawa \cite{Ozawa14} introduced $D_{AB}=\frac12\tr\abs{\vr[A,B]\vr}$ through the canonical purification of $\rho$, with the self-adjoint unitary of the polar decomposition placed on the ancilla \cite[(20)--(23)]{Ozawa14}, that is, in the commutant, and Okamura and Ozawa \cite{OkamuraOzawa} wrote $D_{AB}$, for a $\sigma$-finite von Neumann algebra in standard form, as half the norm of a functional in which the commutator is moved to $M'$ by the modular conjugation. Thus $\Btr=D_{AB}^2$, and Proposition~\ref{prop:restrictions}(2) is this known expression in our notation. What we add in Section~\ref{sec:dual} is the comparison with the restriction of the same functional to $M$; the bound $\Bv$ itself is the mirror image of Ozawa's construction and we do not claim it as new. Equality conditions for the Robertson and Schr\"odinger relations in mixed states are studied in \cite{LiNakahara}. For faithful $\rho$, \cite[Corollary~A and its proof]{SuzukiI} gives $\Btr\ge\frac14\abs{\tr\rho[A,B]}^2+h\tr(\rho[A,B]^{\ast}[A,B])$ with $h=\lambda_1\lambda_2/(\lambda_1+\lambda_2)$ (the resulting lower bound for $D$ is due to Kimura, Mayumi, Ohno, Lee and Chru\'sci\'nski \cite{KMO25}; see also Corollary~\ref{cor:comparison}); since $D\le\tr(\rho\hat A^2)\tr(\rho\hat B^2)$, the case of self-adjoint $A,B$ of the weighted B\"ottcher--Wenzel inequality $\tr(\rho[A,B]^{\ast}[A,B])\le\frac{\lambda_1+\lambda_2}{\lambda_1\lambda_2}\tr(\rho A^{\ast}A)\tr(\rho B^{\ast}B)$ conjectured by Mayumi, Kimura, Ohno and Chru\'sci\'nski \cite{MKOC24} and proved in \cite{SuzukiP18} (see also \cite{Shikunov}) is thus implied by Hayashi's relation, with the same constant.

For $\rho=\frac1dI$ the minimum of $D$ over pairs with a prescribed commutator $[A,B]=C$ equals $\gamma_d(C)^2/d^2$, where $\gamma_d(C)=\min\{\norm A_2\norm B_2:\ A,B\ \text{self-adjoint},\ [A,B]=C\}$ is the inverse commutator cost: $D\le\Var(A)\Var(B)\le\norm A_2^2\norm B_2^2/d^2$ for every pair, and in a balanced frame (which exists if $D>0$, in particular if $C\ne0$), which does not change $[A,B]$ or $D$, both are equalities. This cost is studied, through the same complexification $A+iB$ as our balanced frame, in the AI-assisted and non-refereed e-prints \cite{Eriksson0034,Eriksson0031,Eriksson0049}, which give closed formulas for $d=3,4,5$ and a Horn linear program in general. The following tracial facts are known from these and other e-prints of the same author. The variational principle behind the Horn program \cite[Lemma~2.1 and Theorem~2.2]{Eriksson0031} is the case $\rho=\frac1dI$ of Proposition~\ref{prop:variational}. Equality $\gamma_d(C)=\frac12\norm C_1$ holds exactly when the spectrum of $iC$ is symmetric about $0$: this is \cite[Theorem~1.1(i)]{ErikssonRank} for every $d$ (see also \cite[Theorem~5.1]{Eriksson0035}, where it appears as the equality case of an isoperimetric inequality, and \cite{Eriksson0049} for $d=5$), and Proposition~\ref{prop:variational} and Remark~\ref{rem:symmetric-spectrum} recover it. The largest value of $\gamma_d(C)/(\frac12\norm C_1)$ over $C\ne0$ is $\frac d2$ \cite[Theorem~1.1 and Corollary~1.2]{ErikssonRank}; for $d=5$ this ratio $\frac52$ is already in \cite{Eriksson0049}.

In this language Corollary~\ref{cor:tracial} is equivalent to the closed-form bound $\gamma_d(C)\ge\frac12\norm C_1+2\abs{e_2((iC)_+)-e_2((iC)_-)}/\norm C_1$ for $C\ne0$ in every dimension. This is not the strongest bound known for $\rho=\frac1dI$: the maximum of the linear forms in the eigenvalues of $iC$ given by \cite[Theorem~1]{ErikssonMn}, applied to $iC$ and $-iC$, is always at least as large, also when compared with the refined form in Corollary~\ref{cor:tracial-refined} (see the comparison in Section~\ref{sec:remarks}). Our bound is a single expression in $e_2$, and it comes from Theorem~\ref{thm:W1}, which is not restricted to the tracial state. What we add to the results above is the extension of the variational principle and of the equality criterion to general faithful $\rho$ (Proposition~\ref{prop:variational}), and the comparison of the explicit corrections with the relaxation $N^{(2)}$ (Theorem~\ref{thm:dominance}).

\section{Preliminaries}\label{sec:prelim}

\subsection*{Notation}
Throughout, $d\ge2$, $\rho$ is a density matrix on $\mathbb C^d$, not necessarily faithful, and $\lambda_1\le\dots\le\lambda_d$ are its eigenvalues on all of $\mathbb C^d$, repeated according to multiplicity and including zeros; $\vr=\rho^{1/2}$. For a Hermitian matrix $X$, by contrast, $\lambda^{\downarrow}_j(X)$ denotes its $j$th largest eigenvalue, counting multiplicities, and we write $(n_+,n_-)$ for the numbers of its positive and of its negative eigenvalues, counted with multiplicity; this pair is called the inertia of $X$, and the nullity is not listed. For an algebra $M$ of operators, $M'$ always denotes its commutant. The state is called faithful if $\lambda_1>0$. We put
\[
\kappa=\kappa(\rho)=\frac{\lambda_1\lambda_2}{\lambda_{d-1}\lambda_d}\quad(\lambda_{d-1}>0),\qquad \kappa=0\quad(\lambda_{d-1}=0,\ \text{i.e.}\ \rank\rho\le1).
\]
Thus $0\le\kappa\le1$, $\kappa=0$ whenever $\rho$ is not faithful, and $\kappa=1$ for $d=2$ and faithful $\rho$. For a self-adjoint $X$ we write $X=X_+-X_-$ for its Jordan decomposition and
\[
e_2(X)=\sum_{i<j}x_ix_j=\tfrac12\bigl((\tr X)^2-\tr X^2\bigr),
\]
where $x_1,\dots,x_d$ are the eigenvalues of $X$. Recall that $e_2(X)=\tr\wedge^2X$, the trace of $X$ on the two-fermion space $\wedge^2\mathbb C^d$. On positive matrices $e_2$ is monotone: $0\le X\le Y$ implies $e_2(X)\le e_2(Y)$, by monotonicity of eigenvalues.

For self-adjoint $A,B$ put $\hat A=A-(\tr\rho A)I$, $\hat B=B-(\tr\rho B)I$, $\Var(A)=\tr\rho\hat A^2$, $\Cov(A,B)=\frac12\tr\rho(\hat A\hat B+\hat B\hat A)$, and let
\[
g=\begin{pmatrix}\Var(A)&\Cov(A,B)\\ \Cov(A,B)&\Var(B)\end{pmatrix},\qquad D(A,B)=\det g=\Var(A)\Var(B)-\Cov(A,B)^2 ,
\]
and we write $D=D(A,B)$.
Let $H=i\vr[A,B]\vr$ (a self-adjoint matrix) and
\[
\Btr=\tfrac14\bigl(\tr\abs H\bigr)^2,\qquad a=\tr H_+,\quad b=\tr H_-,\qquad T_s=e_2(H_+)-e_2(H_-),\quad T=\abs{T_s}.
\]
Hayashi's trace-norm uncertainty relation \cite[Exercise~7.15, (7.39)]{Hayashi} is $D\ge\Btr$. We write $\delta=\sqrt D-\sqrt{\Btr}\ge0$. Since $2\sqrt{\Btr}=a+b$,
\begin{equation}\label{eq:product}
D-\Btr=\delta\,(\delta+a+b).
\end{equation}
The Robertson term is $\frac14\abs{\tr\rho[A,B]}^2=\frac14(a-b)^2$.

\subsection*{The balanced frame}
For $S\in GL_2(\mathbb R)$ put $(A_S,B_S)=(\hat A,\hat B)S$. The covariance matrix of $(A_S,B_S)$ is $S^{\top}gS$, with determinant $D_S=(\det S)^2D$, and $[A_S,B_S]=\det S\,[A,B]$, so $H_S:=i\vr[A_S,B_S]\vr=\det S\,H$. In particular $D$, $H$, $\Btr$, $a$, $b$, $T_s$ do not change if $S\in SL_2(\mathbb R)$, that is, if $\det S=1$.

\begin{definition}\label{def:balanced}
Assume $D>0$ and let $S\in SL_2(\mathbb R)$. The frame $(A_S,B_S)$ is \emph{balanced} if $\Var(A_S)=\Var(B_S)$ and $\Cov(A_S,B_S)=0$. Its complexification is $Z=A_S+iB_S$.
\end{definition}

For every $S\in SL_2(\mathbb R)$ and $Z=A_S+iB_S$, since $A_S,B_S$ are centred, $\tr\rho Z=0$ and $\tr\rho Z^2=\Var(A_S)-\Var(B_S)+2i\Cov(A_S,B_S)$; thus, among these frames, the balanced ones are exactly those with $\tr\rho Z^2=0$, and then $\Var(A_S)=\Var(B_S)=\sqrt D$. In a balanced frame the vectors $Z\vr$ and $Z^{\ast}\vr$ are orthogonal in the Hilbert--Schmidt space, since $\ip{Z^{\ast}\vr}{Z\vr}=\tr\rho Z^2$, and their squared lengths add up to $4\sqrt D$.

\begin{lemma}\label{lem:balanced}
Assume $D>0$. A balanced frame exists, and it is unique up to $Z\mapsto e^{i\theta}Z$.
\end{lemma}

\begin{proof}
$S_0=D^{1/4}g^{-1/2}$ satisfies $S_0^{\top}gS_0=D^{1/2}I$ and $\det S_0=1$. If $S\in SL_2(\mathbb R)$ gives another balanced frame and $O=S_0^{-1}S$, then $\sqrt D\,O^{\top}O=S^{\top}gS=\sqrt D\,I$ and $\det O=1$, so $O\in SO(2)$. A rotation by $\theta$ sends $Z$ to $e^{i\theta}Z$.
\end{proof}

If $D=0$, then $\hat A,\hat B$ are linearly dependent modulo the kernel of the form $X\mapsto\tr\rho X^2$, so $\vr[A,B]\vr=0$, and $H$, $\Btr$, $a$, $b$, $T_s$ and $\delta$ vanish; in this case we put $P=Q=0$ and $T_{PQ}=0$, and we assume $D>0$ from now on.

\subsection*{\texorpdfstring{The pair $P,Q$}{The pair P, Q}}
Fix a balanced frame $(A_S,B_S)$, with $Z=A_S+iB_S$, and put
\[
P=\vr Z^{\ast}Z\vr,\qquad Q=\vr ZZ^{\ast}\vr,\qquad \Delta=P-Q .
\]
Both $P$ and $Q$ are positive, and by Lemma~\ref{lem:balanced} they do not depend on the choice of the balanced frame, because $(e^{i\theta}Z)^{\ast}(e^{i\theta}Z)=Z^{\ast}Z$. Moreover:
\begin{enumerate}
\item $Z^{\ast}Z+ZZ^{\ast}=2(A_S^2+B_S^2)$, so $\tr(P+Q)=4\sqrt D$;
\item $[Z^{\ast},Z]=2i[A_S,B_S]=2i[A,B]$, so $\Delta=2H$, $\tr \Delta_+=2a$, $\tr \Delta_-=2b$ and $\tr\abs{\Delta}=4\sqrt{\Btr}$.
\end{enumerate}
Starting from a balanced frame, an orthogonal change of frame with determinant $-1$ replaces $Z$ by $Z^{\ast}$ up to a phase; this exchanges $P$ and $Q$, $a$ and $b$, and changes the signs of $H$, $T_s$ and $T_{PQ}$. All statements below are invariant under this exchange.

\begin{definition}\label{def:TPQ}
The \emph{two-fermion Robertson term} is $T_{PQ}=\frac14\bigl(e_2(P)-e_2(Q)\bigr)$.
\end{definition}

Since $e_2(P)=\tr\bigl(\wedge^2\rho\cdot\wedge^2(Z^{\ast}Z)\bigr)$ and $\wedge^2$ is multiplicative,
\[
T_{PQ}=\tfrac14\tr\bigl(\wedge^2\rho\,[(\wedge^2Z)^{\ast},\wedge^2Z]\bigr),
\]
the expectation of a commutator in the unnormalised two-fermion state $\wedge^2\rho$; the Robertson term is the square of the analogous one-particle quantity $\frac14\tr(P-Q)=\frac14\tr\bigl(\rho\,[Z^{\ast},Z]\bigr)$. The definition of $T_{PQ}$ uses that the frame is balanced: the same expression formed in a non-balanced frame with $\det S=1$ can take different values. It nevertheless has a frame-free expression. Let $\mathcal M=\sum_{i,j=1}^2(g^{-1})_{ij}\hat A_i\hat A_j$ with $\hat A_1=\hat A$, $\hat A_2=\hat B$.

\begin{lemma}\label{lem:TPQ-invariant}
$T_{PQ}=\frac12\sqrt D\bigl(2\tr H-\tr(H\vr\mathcal M\vr)\bigr)$.
\end{lemma}

\begin{proof}
For $S=S_0O$ one has $SS^{\top}=\sqrt D\,g^{-1}$, hence $A_S^2+B_S^2=\sqrt D\,\mathcal M$ and $P+Q=2\sqrt D\,\vr\mathcal M\vr$. For arbitrary matrices, $e_2(P)-e_2(Q)=\frac12\bigl(\tr \Delta\,\tr(P+Q)-\tr \Delta(P+Q)\bigr)$, because $\tr(P^2-Q^2)=\tr\,(P-Q)(P+Q)$ by cyclicity. Insert $\Delta=2H$ and $\tr(P+Q)=4\sqrt D$.
\end{proof}

The operator $\mathcal M$ cannot be dispensed with: $T_{PQ}$ is not determined by $\rho$, $H$ and $g$. For $\rho=\operatorname{diag}(\frac16,\frac13,\frac12)$ let $Z_1=\sqrt{5/3}\,(E_{12}+E_{23})+\sqrt{2/3}\,E_{31}$ and $Z_2=E_{21}+E_{32}+\sqrt2\,E_{13}$. Both are balanced, with $[Z_i^{\ast},Z_i]=\operatorname{diag}(-1,0,1)$ and $g=\frac23I$, but $T_{PQ}=\frac5{108}$ and $\frac1{36}$, respectively.

\subsection*{The Helstrom overlap}
For positive $P,Q$ let
\[
L(P,Q)=\tfrac12\bigl(\tr(P+Q)-\norm{P-Q}_1\bigr),
\]
which is the minimal error $\min_{0\le E\le I}\bigl(\tr P(I-E)+\tr QE\bigr)$ of discriminating $P$ from $Q$ \cite{Helstrom67}, \cite[Lemma~3.2]{Hayashi}; for density matrices ($\tr P=\tr Q=1$) and equal prior probabilities, the Helstrom error probability is $\frac12L(P,Q)$. In the balanced frame, the identities for $\tr(P+Q)$ and $\tr\abs\Delta$ above give
\begin{equation}\label{eq:L=2delta}
L(P,Q)=2\delta .
\end{equation}
Thus Hayashi's inequality $D\ge\Btr$ is the statement $L(P,Q)\ge0$, i.e.\ the triangle inequality $\norm{P-Q}_1\le\tr P+\tr Q$, read in the balanced frame.

\begin{lemma}\label{lem:blocks}
Let $P,Q\in M_d(\mathbb C)$ be positive, $\Delta=P-Q$, let $\Theta_+,\Theta_-,\Theta_0$ be the spectral projections of $\Delta$ onto its positive, negative and zero eigenspaces, and $R=\frac12(P+Q-\abs\Delta)$. Then $R=P-\Delta_+=Q-\Delta_-$,
\[
\Theta_+R\Theta_+=\Theta_+Q\Theta_+,\qquad \Theta_-R\Theta_-=\Theta_-P\Theta_-,\qquad \Theta_0R\Theta_0=\Theta_0Q\Theta_0=\Theta_0P\Theta_0,
\]
and, with $Q_{++}=\Theta_+Q\Theta_+$, $P_{--}=\Theta_-P\Theta_-$ and $Q_{00}=\Theta_0Q\Theta_0$,
\begin{equation}\label{eq:L-blocks}
L(P,Q)=\tr R=\tr Q_{++}+\tr P_{--}+\tr Q_{00}.
\end{equation}
In particular $L(P,Q)\ge0$, with equality if and only if $PQ=0$.
\end{lemma}

\begin{proof}
Since $\Delta=\Delta_+-\Delta_-$ and $\abs\Delta=\Delta_++\Delta_-$, $R=P-\Delta_+=Q-\Delta_-$, and $\tr R=L(P,Q)$. The projections commute with $\Delta$ and $\Delta_\pm$, $\Delta_-\Theta_+=0$, $\Delta_+\Theta_-=0$ and $\Delta_\pm\Theta_0=0$; this gives the three block identities (the last one also uses $\Theta_0\Delta\Theta_0=0$). As $\Theta_++\Theta_-+\Theta_0=I$, $\tr R$ is the sum of the traces of the three diagonal blocks. If $PQ=0$, then $\abs{P-Q}=P+Q$ and $L=0$. Conversely, if $L=0$, the three positive blocks vanish, so $Q^{1/2}\Theta_+=Q^{1/2}\Theta_0=0$ and $P^{1/2}\Theta_-=P^{1/2}\Theta_0=0$; hence $Q=\Theta_-Q\Theta_-$, $P=\Theta_+P\Theta_+$ and $PQ=0$.
\end{proof}

For $\rho=\frac1dI$, \eqref{eq:L=2delta} and \eqref{eq:L-blocks}, minimised over the pairs with a given commutator, give \cite[Theorem~2.2]{ErikssonRank}.

\begin{lemma}\label{lem:Hayashi-equality}
Let $D>0$. Then $D=\Btr$ if and only if $Z\rho Z=0$ for one (equivalently every) balanced $Z$.
\end{lemma}

\begin{proof}
By \eqref{eq:L=2delta} and Lemma~\ref{lem:blocks}, $D=\Btr$ if and only if $PQ=0$. For positive $P,Q$, $PQ=0$ if and only if $\tr PQ=\norm{P^{1/2}Q^{1/2}}_2^2=0$, and by cyclicity $\tr PQ=\tr(Z\rho Z)(Z\rho Z)^{\ast}=\norm{Z\rho Z}_2^2$.
\end{proof}

Hayashi \cite[p.~333]{Hayashi} states that equality in his inequality (7.28) for centred observables forces $(\hat A+i\hat B)\vr=0$ or $(\hat A-i\hat B)\vr=0$ (in our notation). This condition is sufficient for equality, but not necessary: for faithful $\rho$ it forces $\hat A=\hat B=0$, whereas $Z\rho Z=0$ has the non-zero solutions $Z=vu^{\ast}$ with $\ip u{\rho v}=0$, for which $\Cov(A,B)=0$ and (7.28) is an equality as well. Lemma~\ref{lem:Hayashi-equality} gives the exact condition. For $d=2$ equality always holds (\cite[Exercise~7.16]{Hayashi}; see also \cite[Lemma~5]{Nagaoka91}): by the Cayley--Hamilton theorem, $\tr\rho Z^2=\tr Z\,\tr\rho Z-\det Z=-\det Z$ for a centred $Z$, so a balanced $Z$ has rank at most one, $Z=vu^{\ast}$, and $\ip u{\rho v}=\tr\rho Z=0$ gives $Z\rho Z=0$.

\subsection*{A variational principle}
Let $\mathcal V$ be the real space of traceless anti-Hermitian $d\times d$ matrices. For faithful $\rho$ and $C\in\mathcal V$ we form $H=i\vr C\vr$, and $a,b,T_s,T$ and the inertia from it, and put
\[
F_\rho(C)=\inf\{D(A,B):\ A,B\ \text{self-adjoint},\ [A,B]=C\},\qquad N(C)=\tfrac12\tr\abs{\vr C\vr},
\]
so that $\Btr=N([A,B])^2$ and Hayashi's relation reads $N\le\sqrt{F_\rho}$. Every $C\in\mathcal V$ is a commutator (see the proof below).

\begin{proposition}\label{prop:variational}
Let $\rho$ be faithful, $C\in\mathcal V$ and $G=iC$. Then
\begin{equation}\tag{V}\label{eq:variational}
\sqrt{F_\rho(C)}=\min\bigl\{\tfrac12\tr\rho(X+Y):\ X,Y\ge0,\ X-Y=G,\ Y=VXV^{\ast}\ \text{for a unitary}\ V\bigr\}.
\end{equation}
Without the condition $Y=VXV^{\ast}$ the minimum equals $N(C)$, and it is attained at $X_0=\vr^{-1}H_+\vr^{-1}$, $Y_0=\vr^{-1}H_-\vr^{-1}$, where $H=\vr G\vr$. Moreover $F_\rho(C)=N(C)^2$ if and only if $X_0$ and $Y_0$ are unitarily equivalent.
\end{proposition}

\begin{proof}
If $A,B$ are self-adjoint with $[A,B]=C$ and $D(A,B)>0$, pass to a balanced frame (Definition~\ref{def:balanced}); this does not change $[A,B]$ or $D$. Then $X=\frac12Z^{\ast}Z$ and $Y=\frac12ZZ^{\ast}$ are unitarily equivalent, $X-Y=\frac12[Z^{\ast},Z]=i[A,B]=G$ and $\frac12\tr\rho(X+Y)=\frac14\tr(P+Q)=\sqrt D$. If $D(A,B)=0$, then $\vr C\vr=0$, so $C=0$, and $X=Y=0$ has cost $0$. Hence the right side of \eqref{eq:variational} is at most $\sqrt{F_\rho(C)}$. Conversely, let $X,Y\ge0$, $X-Y=G$, $Y=VXV^{\ast}$, and put $Z=V(2X)^{1/2}$, $A=\frac12(Z+Z^{\ast})$, $B=\frac1{2i}(Z-Z^{\ast})$. Then $Z^{\ast}Z=2X$, $ZZ^{\ast}=2Y$ and $2i[A,B]=Z^{\ast}Z-ZZ^{\ast}=2G$, so $[A,B]=C$; since $\Var(A)\le\tr\rho A^2$ and $A^2+B^2=\frac12(Z^{\ast}Z+ZZ^{\ast})=X+Y$,
\[
\sqrt{D(A,B)}\le\sqrt{\Var(A)\Var(B)}\le\tfrac12\bigl(\Var(A)+\Var(B)\bigr)\le\tfrac12\tr\rho(X+Y).
\]
Thus the two sides of \eqref{eq:variational} agree as infima. The set of feasible $(X,Y)$ is not empty: if $h_1\ge\dots\ge h_d$ are the eigenvalues of $G$, with orthonormal eigenvectors $f_1,\dots,f_d$, the partial sums $s_j=h_1+\dots+h_j$ are non-negative and $s_d=0$, and $Z=\sum_{j<d}\sqrt{2s_j}\,f_{j+1}f_j^{\ast}$ satisfies $\frac12(Z^{\ast}Z-ZZ^{\ast})=\sum_j(s_j-s_{j-1})f_jf_j^{\ast}=G$ ($s_0=0$), so $(\frac12Z^{\ast}Z,\frac12ZZ^{\ast})$ is feasible; in particular $C$ is a commutator. The feasible set is closed, because the unitary group is compact, and $\frac12\tr\rho(X+Y)\ge\frac12\lambda_1\tr(X+Y)$; so the infimum is attained.

Without the condition $Y=VXV^{\ast}$, for $X,Y\ge0$ with $X-Y=G$ the matrices $\vr X\vr,\vr Y\vr$ are positive with difference $H$, so $\frac12\tr\rho(X+Y)=\frac12\tr(\vr X\vr+\vr Y\vr)\ge\frac12\norm H_1=N(C)$, with equality at $(X_0,Y_0)$. If $X_0$ and $Y_0$ are unitarily equivalent, $(X_0,Y_0)$ is feasible in \eqref{eq:variational} and $\sqrt{F_\rho(C)}\le N(C)$; with Hayashi's relation, $F_\rho(C)=N(C)^2$. Conversely, if $F_\rho(C)=N(C)^2$, let $(X,Y)$ attain the minimum in \eqref{eq:variational}. Then $P_0=\vr X\vr$ and $Q_0=\vr Y\vr$ are positive, $P_0-Q_0=H$ and $L(P_0,Q_0)=\frac12\tr(P_0+Q_0)-\frac12\norm H_1=0$, so $P_0Q_0=0$ by Lemma~\ref{lem:blocks}. Positive matrices with $P_0Q_0=0$ and $P_0-Q_0=H$ are $H_+$ and $H_-$, by uniqueness of the Jordan decomposition; hence $X=X_0$ and $Y=Y_0$, which are unitarily equivalent.
\end{proof}

For $\rho=\frac1dI$, $X_0=(iC)_+$ and $Y_0=(iC)_-$, and the criterion says that $F_\rho(C)=N(C)^2$ exactly when the spectrum of $iC$ is symmetric about $0$, because self-adjoint matrices are unitarily equivalent exactly when they have the same eigenvalues with multiplicities; this tracial criterion is known \cite[Theorem~1.1(i)]{ErikssonRank}, and Remark~\ref{rem:symmetric-spectrum} gives a quantitative form. In this tracial case \eqref{eq:variational} is the variational principle behind the Horn linear program of \cite[Lemma~2.1 and Theorem~2.2]{Eriksson0031}.

\section{The two-fermion correction in every dimension}\label{sec:W}

\subsection*{A matrix inequality}
For positive $P,Q\in M_d(\mathbb C)$ let $\Delta=P-Q$, let $\Theta_+,\Theta_-,\Theta_0$ be the spectral projections of $\Delta$ onto its positive, negative and zero eigenspaces, and put
\[
\tau_+=\tr \Delta_+,\qquad\tau_-=\tr \Delta_-,\qquad
\Xi(P,Q)=\bigl[e_2(\Delta_+)-e_2(\Delta_-)\bigr]-\bigl[e_2(P)-e_2(Q)\bigr].
\]

\begin{theorem}\label{thm:W1}
For all positive $P,Q\in M_d(\mathbb C)$,
\[
-L(P,Q)\,\tau_+\ \le\ \Xi(P,Q)\ \le\ L(P,Q)\,\tau_- .
\]
More precisely, with $t=\tr\Delta$ and the largest eigenvalues $\norm{\Delta_\pm}$ of $\Delta_\pm$,
\[
-L(P,Q)\bigl(t+\norm{\Delta_-}\bigr)\ \le\ \Xi(P,Q)\ \le\ L(P,Q)\bigl(\norm{\Delta_+}-t\bigr),
\]
where $t+\norm{\Delta_-}\le\tau_+$ and $\norm{\Delta_+}-t\le\tau_-$. In particular $\abs{\Xi(P,Q)}\le L(P,Q)\max(\tau_+,\tau_-)$. The constant $1$ is attained on the left: for $P=\operatorname{diag}(1,\eta)$, $Q=\operatorname{diag}(0,\eta)$ with $\eta>0$ one has $\Xi=-\eta$, $L=\eta$ and $\tau_+=1$; exchanging $P$ and $Q$ gives equality on the right.
\end{theorem}

\begin{proof}
Put $R=\frac12\bigl(P+Q-\abs\Delta\bigr)$ and $t=\tr\Delta=\tau_+-\tau_-$. Since $P-Q=\Delta_+-\Delta_-$ and $\abs\Delta=\Delta_++\Delta_-$, we have $R=P-\Delta_+=Q-\Delta_-$.

\emph{Step 1.} Since $\Delta_+\Delta_-=0$, $\Delta\abs{\Delta}=\Delta_+^2-\Delta_-^2$, and $(\tr \Delta_+)^2-(\tr \Delta_-)^2=\tr\Delta\,\tr\abs\Delta$; hence $e_2(\Delta_+)-e_2(\Delta_-)=\frac12(\tr\Delta\tr\abs\Delta-\tr\Delta\abs\Delta)$. Similarly $(\tr P)^2-(\tr Q)^2=\tr\Delta\tr(P+Q)$ and $\tr P^2-\tr Q^2=\tr\Delta(P+Q)$ by cyclicity, so $e_2(P)-e_2(Q)=\frac12(\tr\Delta\tr(P+Q)-\tr\Delta(P+Q))$. Subtracting,
\begin{equation}\label{eq:X-trace}
\Xi=\tr\Delta R-\tr\Delta\,\tr R.
\end{equation}
Neither positivity nor commutativity of $P,Q$ has been used.

\emph{Step 2.} By Lemma~\ref{lem:blocks}, the diagonal blocks of $R$ are the positive matrices $Q_{++}$, $P_{--}$, $Q_{00}$, and $\tr R=L$ by \eqref{eq:L-blocks}. The off-diagonal blocks of $R$ need not vanish, and $R$ itself need not be positive, but they do not enter below: $\tr\Delta R=\tr(\Delta_+Q_{++})-\tr(\Delta_-P_{--})$ because $\Delta$ is block diagonal.

\emph{Step 3.} Inserting Step 2 into \eqref{eq:X-trace},
\begin{equation}\label{eq:X-blocks}
\Xi=\tr\bigl((\Delta_+-t\Theta_+)Q_{++}\bigr)+\tr\bigl((-\Delta_--t\Theta_-)P_{--}\bigr)-t\,\tr Q_{00} .
\end{equation}

\emph{Step 4.} An eigenvalue $\mu$ of $\Delta_+$ on $\ran\Theta_+$ satisfies $0<\mu\le\norm{\Delta_+}$, so $\mu-t\in(-t,\norm{\Delta_+}-t]$; an eigenvalue $\nu$ of $\Delta_-$ on $\ran\Theta_-$ satisfies $0<\nu\le\norm{\Delta_-}$, so $-\nu-t\in[-t-\norm{\Delta_-},-t)$. Thus the three operators $\Delta_+-t\Theta_+$ on $\ran\Theta_+$, $-\Delta_--t\Theta_-$ on $\ran\Theta_-$ and $-t$ on $\ran\Theta_0$ have spectra in $[-t-\norm{\Delta_-},\norm{\Delta_+}-t]$, an interval contained in $[-\tau_+,\tau_-]$ because $\norm{\Delta_\pm}\le\tau_\pm$ and $t=\tau_+-\tau_-$.

\emph{Step 5.} For self-adjoint $W$ with spectrum in $[c_1,c_2]$ and positive $Y$, $c_1\tr Y\le\tr WY\le c_2\tr Y$. Applying this to the three terms of \eqref{eq:X-blocks} and using Step 4 and \eqref{eq:L-blocks}, $-(t+\norm{\Delta_-})L\le\Xi\le(\norm{\Delta_+}-t)L$, and hence $-\tau_+L\le\Xi\le\tau_-L$.

For the example, $\Delta=\operatorname{diag}(1,0)$, so $e_2(\Delta_\pm)=0$ and $\Xi=-(e_2(P)-e_2(Q))=-\eta$, while $\tr(P+Q)=1+2\eta$ and $\norm\Delta_1=1$ give $L=\eta$, and $\tau_+=1$.
\end{proof}

In the example the overlap sits entirely on $\ker\Delta$, and Step 5 is an equality on the block $Q_{00}$. If $\ker\Delta=\{0\}$ is required, $P=\operatorname{diag}(1,\varepsilon+\eta)$ and $Q=\operatorname{diag}(0,\eta)$ give $L\tau_+/\abs \Xi=1+\varepsilon$.

\subsection*{The uncertainty form}

\begin{theorem}\label{thm:W2}
Let $\rho$ be any state on $\mathbb C^d$ and $A,B$ self-adjoint. Then
\begin{equation}\label{eq:W2-strong}
-\delta\,a\ \le\ T_s-T_{PQ}\ \le\ \delta\,b ,
\end{equation}
in particular $\abs{T_s-T_{PQ}}\le\delta\max(a,b)$, and consequently
\begin{equation}\label{eq:W2-weak}
D\ \ge\ \Btr+k_{ab}\abs{T_s-T_{PQ}}+\delta^2,\qquad k_{ab}=\frac{a+b}{\max(a,b)}\in[1,2]
\end{equation}
(we put $k_{ab}=2$ when $H=0$). Equivalently, for $H\ne0$, $\sqrt D\ge\frac12\tr\abs H+y$ with $y=\abs{T_s-T_{PQ}}/\max(a,b)$, that is, $D\ge\Btr+k_{ab}\abs{T_s-T_{PQ}}+y^2$. If $\rho$ is faithful, then $k_{ab}\ge1+\lambda_1/\lambda_d$, so that $D\ge\Btr+(1+\frac{\lambda_1}{\lambda_d})\abs{T_s-T_{PQ}}+\delta^2$. For $d\ge3$ the constant $1$ in \eqref{eq:W2-strong} cannot be improved (Propositions~\ref{prop:W2-sharp} and \ref{prop:W2-equality}, whose examples extend to $\mathbb C^d$ in an eigenbasis of $\rho$).
\end{theorem}

\begin{proof}
If $D=0$, then $H=0$ and all terms vanish (Section~\ref{sec:prelim}); for $D>0$ the quantity $T_{PQ}$ is formed in a balanced frame. Apply Theorem~\ref{thm:W1} to the pair $P,Q$ of the balanced frame. By Section~\ref{sec:prelim}, $\Delta=2H$, so $\Delta_\pm=2H_\pm$, $\tau_+=2a$, $\tau_-=2b$, $e_2(\Delta_\pm)=4e_2(H_\pm)$ and $\Xi=4T_s-4T_{PQ}$; by \eqref{eq:L=2delta}, $L=2\delta$. Theorem~\ref{thm:W1} reads $-4\delta a\le4(T_s-T_{PQ})\le4\delta b$. For \eqref{eq:W2-weak} use \eqref{eq:product}: $D-\Btr-\delta^2=\delta(a+b)=k_{ab}\,\delta\max(a,b)$; if $\max(a,b)=0$, then $H=0$, $P=Q$ and both sides vanish. If $\rho$ is faithful, then $\tr\rho^{-1}H=i\tr[A,B]=0$, so $\tr\rho^{-1}H_+=\tr\rho^{-1}H_-$; since $\lambda_d^{-1}\le\rho^{-1}\le\lambda_1^{-1}$, this gives $a/\lambda_d\le b/\lambda_1$ and $b/\lambda_d\le a/\lambda_1$, i.e.\ $\max(a,b)\le\frac{\lambda_d}{\lambda_1}\min(a,b)$, which is $k_{ab}\ge1+\lambda_1/\lambda_d$.
\end{proof}

The refined form of Theorem~\ref{thm:W1}, with $\Delta=2H$, sharpens \eqref{eq:W2-strong} to
\[
-\delta\bigl(a-b+\norm{H_-}\bigr)\ \le\ T_s-T_{PQ}\ \le\ \delta\bigl(b-a+\norm{H_+}\bigr),
\]
where $\norm{H_\pm}$ are the largest eigenvalues of $H_\pm$, so that $a-b+\norm{H_-}\le a$ and $b-a+\norm{H_+}\le b$.

The coefficient $k_{ab}=2-\abs{a-b}/\max(a,b)$ equals $2$ when the Robertson term vanishes. It equals $1$ exactly when $H\ne0$ is semidefinite, which by the last part of Theorem~\ref{thm:W2} can happen only for non-faithful $\rho$.

\begin{proposition}\label{prop:W2-sharp}
Let $\rho=\operatorname{diag}(\rho_1,\rho_2,\rho_3)$ with $\rho_1,\rho_2>0$, let $0<\varepsilon<1$, and put $Z=E_{12}+\varepsilon E_{23}$, $A=\frac12(Z+Z^{\ast})$, $B=\frac1{2i}(Z-Z^{\ast})$. Then $Z$ is balanced and, if $\rho_3\varepsilon^2<\rho_1$,
\[
\frac{\delta\,b}{T_s-T_{PQ}}=\frac{\rho_1}{\rho_1-\rho_3\varepsilon^2}\longrightarrow1\qquad(\varepsilon\to0).
\]
If moreover $\rho_1\ge\rho_2$, then $\max(a,b)/b\to1$, so the same limit holds for $\delta\max(a,b)/\abs{T_s-T_{PQ}}$ and, by \eqref{eq:product}, for $(D-\Btr-\delta^2)/(k_{ab}\abs{T_s-T_{PQ}})$. For $\rho_3=0$ the ratio equals $1$ for every $0<\varepsilon<1$: the right inequality of \eqref{eq:W2-strong} is then an equality at a non-faithful state with indefinite $H$, and if $\rho_1\ge\rho_2$, also \eqref{eq:W2-weak} is an equality, with $k_{ab}=1+\rho_2(1-\varepsilon^2)/\rho_1>1$.
\end{proposition}

\begin{proof}
$\tr\rho Z=0$ and $Z^2=\varepsilon E_{13}$, so $\tr\rho Z^2=0$. One computes $P=\operatorname{diag}(0,\rho_2,\varepsilon^2\rho_3)$, $Q=\operatorname{diag}(\rho_1,\varepsilon^2\rho_2,0)$, $\Delta=\operatorname{diag}(-\rho_1,\rho_2(1-\varepsilon^2),\rho_3\varepsilon^2)$, $\delta=\frac12\varepsilon^2\rho_2$, $a=\frac12(\rho_2(1-\varepsilon^2)+\rho_3\varepsilon^2)$, $b=\frac12\rho_1$, and $4(T_s-T_{PQ})=\rho_2\varepsilon^2(\rho_1-\rho_3\varepsilon^2)$.
\end{proof}

\begin{proposition}\label{prop:W2-equality}
\begin{enumerate}
\item Let $\rho=\operatorname{diag}(r_1,r_2,0)$ with $r_1,r_2>0$ and $Z=E_{21}+E_{32}$. Then $Z$ is balanced, $\delta=\frac12r_2>0$, $a=\frac12r_1$, $b=0$, and $T_s-T_{PQ}=-\frac14r_1r_2=-\delta a$; thus the left inequality of \eqref{eq:W2-strong} and the inequality $\abs{T_s-T_{PQ}}\le\delta\max(a,b)$ are equalities.
\item Let $\rho$ be faithful and $D>0$. One of the two inequalities in \eqref{eq:W2-strong} is an equality if and only if $\delta=0$ or $H=0$.
\end{enumerate}
\end{proposition}

\begin{proof}
(1) $\tr\rho Z=0$, and $Z^2=E_{31}$ gives $\tr\rho Z^2=0$. Since $Z^{\ast}Z=E_{11}+E_{22}$ and $ZZ^{\ast}=E_{22}+E_{33}$, $P=\operatorname{diag}(r_1,r_2,0)$, $Q=\operatorname{diag}(0,r_2,0)$ and $\Delta=\operatorname{diag}(r_1,0,0)$. Hence $4\sqrt D=r_1+2r_2$, $4\sqrt{\Btr}=r_1$, $\delta=\frac12r_2$, $a=\frac12r_1$, $b=0$, $e_2(\Delta_\pm)=0$, $e_2(P)=r_1r_2$, $e_2(Q)=0$, so $T_s=0$ and $T_{PQ}=\frac14r_1r_2$.

(2) If $\delta=0$, then $L=0$ and $T_s-T_{PQ}=0$ by \eqref{eq:W2-strong}; if $H=0$, all terms vanish. Conversely, work in the balanced frame, with the notation of the proof of Theorem~\ref{thm:W1}; it suffices to treat the right inequality $\Xi=L\tau_-$, the left one following by exchanging $Z$ and $Z^{\ast}$. By Steps 4 and 5, $\Xi=L\tau_-$ forces each of the three terms of \eqref{eq:X-blocks} to attain the upper bound $\tau_-$ times the trace of its block. The weight on $P_{--}$ has spectrum in $[-\tau_+,\tau_--\tau_+)$, hence below $\tau_-$, so $P_{--}=0$; the weight on $Q_{00}$ is $\tau_--\tau_+$. If $\tau_+=0$, then $\Delta\le0$; since $\tr\rho^{-1}\Delta=\tr[Z^{\ast},Z]=0$ and $\rho^{-1}>0$, $\Delta=0$, i.e.\ $H=0$. Let $\tau_+>0$. Then $\tr Q_{00}=0$, and $Q_{++}$ is supported in the eigenspace of $\Delta_+$ for the eigenvalue $\tau_+$. If $\rank \Delta_+\ge2$, every eigenvalue of $\Delta_+$ is $<\tau_+$, so $Q_{++}=0$ and $L=0$ by \eqref{eq:L-blocks}, i.e.\ $\delta=0$. If $\rank \Delta_+=1$, then $P\Theta_-=0$ and $P\Theta_0=0$ (from $P_{--}=0$ and $\Theta_0P\Theta_0=Q_{00}=0$), so $\rank P\le1$; as $\vr$ is invertible, $\rank Z=\rank P\le1$ and $\rank Q\le1$. For $P,Q$ of rank at most one, $\Delta=P-Q$ has at most one positive and at most one negative eigenvalue, so $\Delta_\pm$ have rank at most one, so all four $e_2$ vanish and $\Xi=0$; hence $L\tau_-=0$. If $\tau_-=0$, then $\Delta\ge0$ and, as before, $\Delta=0$. Otherwise $L=0$, i.e.\ $\delta=0$.
\end{proof}

In Proposition~\ref{prop:W2-equality}(1), $H$ is semidefinite and $k_{ab}=1$, so \eqref{eq:W2-weak} is an equality as well.

\subsection*{The tracial state}
For $\rho=\frac1dI$, $Z^{\ast}Z$ and $ZZ^{\ast}$ are unitarily equivalent, so $T_{PQ}=0$; and $\tr H=\frac id\tr[A,B]=0$, so $a=b$ and $k_{ab}=2$.

\begin{corollary}\label{cor:tracial}
For $\rho=\frac1dI$,
\[
D\ \ge\ \Btr+2T+\delta^2 .
\]
For $d\ge3$ the coefficient $2$ is best possible, with or without the term $\delta^2$.
\end{corollary}

\begin{proof}
The inequality is \eqref{eq:W2-weak}. For sharpness take $\rho=\frac13I$ and $Z=E_{12}+\varepsilon E_{23}$; then $(D-\Btr)/T=(2+\varepsilon^2)/(1-\varepsilon^2)$ and $(D-\Btr-\delta^2)/T=2/(1-\varepsilon^2)$, and both tend to $2$. Embedding the same $Z$ in $\mathbb C^d$ multiplies $D$, $\Btr$ and $T$ by the same factor $(3/d)^2$.
\end{proof}

\begin{remark}\label{rem:P39}
In the notation $G=i[A,B]$ (Hermitian, as in Section~\ref{sec:remarks}), Corollary~\ref{cor:tracial} reads $d^2D\ge\frac14\norm G_1^2+2\abs{e_2(G_+)-e_2(G_-)}+d^2\delta^2$. The tracial uncertainty relation of \cite[Corollary~7.3]{SuzukiP39} reads
\[
d^2D\ \ge\ \tfrac14\norm G_1^2+\abs{e_2(G_+)-e_2(G_-)}+2\norm{A_\perp\bullet\hat B}_2^2,
\]
where $X\bullet Y=\frac12(XY+YX)$ is the Jordan product and $A_\perp=\hat A-\frac{\tr(\hat A\hat B)}{\tr\hat B^2}\hat B$ ($A_\perp=\hat A$ if $\hat B=0$); it is proved there from the main theorems of that paper. By trading the Jordan-product term for a spectral one, it is also shown there, after Corollary~7.3, that $d^2D\ge\frac14\norm G_1^2+\abs{\tr(G\abs G)}$, with the best constant for $d\ge3$. Since $\abs{\tr(G\abs G)}=2\abs{e_2(G_+)-e_2(G_-)}$, this is the inequality $D\ge\Btr+2T$ with its best coefficient. Corollary~\ref{cor:tracial} obtains it directly from Theorem~\ref{thm:W1}, with the additional term $\delta^2$. The two refinements cannot be combined: for $d=3$,
\[
A=\begin{pmatrix}2&-1&2\\-1&-1&1\\2&1&1\end{pmatrix},\qquad B=\begin{pmatrix}0&2-i&1+i\\2+i&1&2-i\\1-i&2+i&-1\end{pmatrix},
\]
one has $d^2D=\frac{1288}3\approx429.3$, $2\norm{A_\perp\bullet\hat B}_2^2=\frac{532}9$, and $\frac14\norm G_1^2+2\abs{e_2(G_+)-e_2(G_-)}+2\norm{A_\perp\bullet\hat B}_2^2\approx452.0$.

Both terms are values of the polar form $\frac12\tr(X^{\#}Y)=\frac12(\tr X\tr Y-\tr XY)$ of $e_2$, where $X^{\#}=(\tr X)I-X$: by Step~1 of the proof of Theorem~\ref{thm:W1}, $T_s=\frac12\tr(H^{\#}\abs H)$, which is $-\frac1{2d^2}\tr(G\abs G)$ for $\rho=\frac1dI$, and by \eqref{eq:X-trace} with $\Delta=2H$, $T_s-T_{PQ}=-\frac12\tr(H^{\#}R)$ with $R$ as in Lemma~\ref{lem:blocks}. In \cite{SuzukiP39} this polar form is bounded below on positive matrices by a reversed Cauchy--Schwarz inequality for a Lorentz form, which is not available here, since $R$ need not be positive.
\end{remark}

\begin{corollary}\label{cor:tracial-refined}
Let $\rho=\frac1dI$, and let $\mu_1$ be the largest eigenvalue of that Jordan part of $H$ whose $e_2$ is the larger one (either part if the two values of $e_2$ agree). Then, with $T/\mu_1=0$ when $T=0$,
\[
\delta\ \ge\ \frac T{\mu_1},\qquad\text{equivalently}\qquad \sqrt D\ \ge\ \tfrac12\tr\abs H+\frac T{\mu_1}.
\]
Since $a=b$, $\mu_1\le a=\frac12\tr\abs H$, and this implies Corollary~\ref{cor:tracial}.
\end{corollary}

\begin{proof}
If $D=0$, then $H=0$ and $T=0$. Otherwise, in the balanced frame $T_{PQ}=0$ and $a=b$, and the refined form of \eqref{eq:W2-strong} above reads $-\delta\norm{H_-}\le T_s\le\delta\norm{H_+}$. If $T_s\ge0$, then $T=T_s\le\delta\norm{H_+}$ and $H_+$ has the larger $e_2$; if $T_s<0$, then $T=-T_s\le\delta\norm{H_-}$. By \eqref{eq:product}, $\delta\ge T/a$ gives $D-\Btr-\delta^2=2a\delta\ge2T$.
\end{proof}

For $iC=\operatorname{diag}(1,\dots,1,-(d-1))$, the family after Proposition~\ref{prop:tilt} below with $F_\rho(C)=\frac{(d-1)^2}4$, one has $\frac12\tr\abs H=\frac{d-1}d$, $T=\frac{(d-1)(d-2)}{2d^2}$ and $\mu_1=\frac1d$, so the bound of Corollary~\ref{cor:tracial-refined} equals $\frac{d-1}2=\sqrt{F_\rho(C)}$.

\section{The equality set and its layers}\label{sec:layers}

In this section $\rho$ is faithful unless stated otherwise. By Lemma~\ref{lem:Hayashi-equality}, the equality set of Hayashi's inequality consists of the pairs whose balanced $Z$ satisfies $Z\rho Z=0$. Conversely, if $Z\ne0$ satisfies $Z\rho Z=0$, then $\tr\rho Z^2=\tr Z\rho Z=0$, and $\tr\rho Z=0$ as well (see the proof of Proposition~\ref{prop:layers}); so $A=\frac12(Z+Z^{\ast})$, $B=\frac1{2i}(Z-Z^{\ast})$ is a centred pair with $\Var(A)=\Var(B)=\frac14\tr\rho(Z^{\ast}Z+ZZ^{\ast})>0$ and $\Cov(A,B)=0$, that is, a balanced pair with $D>0$, in the equality set. We therefore parametrise the equality set by
\[
\mathcal E_r=\{Z\in M_d(\mathbb C):\ Z\rho Z=0,\ \rank Z=r\},\qquad r\ge1 .
\]
Write $\widetilde Z=\vr Z\vr$; then $Z\rho Z=0$ is the same as $\widetilde Z^2=0$.

\begin{proposition}\label{prop:layers}
Let $Z\in\mathcal E_r$. Then:
\begin{enumerate}
\item $2r\le d$, and $\tr\rho Z=0$;
\item $PQ=0$, so $\Delta_+=P$ and $\Delta_-=Q$, both of rank $r$; the inertia of $H$ is $(r,r)$, and its nullity is $d-2r$;
\item $\delta=0$ and $T_s=T_{PQ}$;
\item if $r=1$, then $T=0$.
\end{enumerate}
\end{proposition}

\begin{proof}
Let $U=(\ker Z)^{\perp}$ and $V=\ran Z$, both of dimension $r$. The condition $Z\rho Z=0$ says $\rho V\subseteq\ker Z=U^{\perp}$, i.e.\ $V\perp\rho U$; equivalently $\ran\widetilde Z\subseteq\ker\widetilde Z$, whence $2r\le d$. For an orthonormal basis $u_1,\dots,u_r$ of $U$, $\tr\rho Z=\sum_i\ip{u_i}{\rho Zu_i}=\sum_i\ip{\rho u_i}{Zu_i}=0$. Since $\tr PQ=\norm{Z\rho Z}_2^2$ (as in the proof of Lemma~\ref{lem:Hayashi-equality}), $PQ=0$, so $\abs{P-Q}=P+Q$ and $\Delta_+=P$, $\Delta_-=Q$; their ranks are $\rank Z\vr=\rank Z^{\ast}\vr=r$. Then $\delta=0$ by \eqref{eq:L=2delta}, and $e_2(\Delta_\pm)=4e_2(H_\pm)$ gives $T_s=\frac14(e_2(P)-e_2(Q))=T_{PQ}$. If $r=1$, $P$ and $Q$ have rank one, so $e_2(P)=e_2(Q)=0$.
\end{proof}

Since $\delta=0$ on the equality set, both inequalities in \eqref{eq:W2-strong} are equalities there ($0=0$), and the whole quantity $T$ is carried by $T_{PQ}$. In dimension $3$ only the layer $r=1$ exists, and $T=0$ on the equality set; from $d=4$ on the layer $r=2$ appears.

Since $\rho$ is invertible, $Z\rho Z=0$ if and only if $(Z\rho)^2=0$, and $\rank Z\rho=\rank Z$. Hence $\mathcal E_r=\mathcal O_r\rho^{-1}=\{Y\rho^{-1}:Y\in\mathcal O_r\}$, where $\mathcal O_r=\{Y\in M_d(\mathbb C):Y^2=0,\ \rank Y=r\}$ is the nilpotent orbit of Jordan type $(2^r,1^{d-2r})$; its complex dimension is $d^2-(d-r)^2-r^2=2r(d-r)$, the centraliser of such a $Y$ having dimension $(d-r)^2+r^2$. Each layer is thus the image of a square-zero nilpotent orbit under right multiplication by $\rho^{-1}$.

\begin{remark}\label{rem:nonfaithful-layers}
For non-faithful $\rho$ the inertia of $H$ on the equality set is $(\rank Z\vr,\rank Z^{\ast}\vr)$ and need not be balanced: for $d=4$, $\rho=\operatorname{diag}(\frac12,\frac12,0,0)$ and $Z=E_{31}+E_{42}$ one has $Z\rho Z=0$, $Z^2=0$, $P=\rho$ and $Q=0$, so $H=\frac12\rho$ is semidefinite, $D=\Btr=\frac1{16}$ and $T=\frac1{16}$. In dimension three, however, $T=0$ on the equality set for every state: otherwise $\rank P\ge2$ or $\rank Q\ge2$. If $\rank P\ge2$, then $\rho$ is not faithful by Proposition~\ref{prop:layers}, so $\rank P=\rank\rho=2$, $P$ is invertible on $\ran\rho$ and $PQ=0$ forces $Q=0$, i.e.\ $Z^{\ast}\vr=0$; then $\ran Z\subseteq\ker\rho$ and $\rank Z\le1$, a contradiction; the case $\rank Q\ge2$ is symmetric.
\end{remark}

\subsection*{\texorpdfstring{The layer $r=2$}{The layer r = 2}}
For $Z\in\mathcal E_2$ with singular values $s_1,s_2$ and $U,V$ as above, write $\rho_U$ for the compression of $\rho$ to $U$.

\begin{proposition}\label{prop:r2}
For $Z\in\mathcal E_2$,
\[
e_2(P)=(s_1s_2)^2\det\rho_U,\qquad e_2(Q)=(s_1s_2)^2\det\rho_V,\qquad T=\tfrac14(s_1s_2)^2\abs{\det\rho_U-\det\rho_V}.
\]
Moreover $\lambda_1\lambda_2\le\det\rho_U,\det\rho_V\le\lambda_{d-1}\lambda_d$, so that
\[
\min\{e_2(P),e_2(Q)\}\ \ge\ \kappa\,\max\{e_2(P),e_2(Q)\},
\]
with $\kappa$ as in Section~\ref{sec:prelim}, and with equality for $Z=c_1E_{d-1,1}+c_2E_{d,2}$ ($c_1,c_2\in\mathbb C$, $c_1c_2\ne0$) in an eigenbasis of $\rho$.
\end{proposition}

\begin{proof}
Write $Z=s_1v_1u_1^{\ast}+s_2v_2u_2^{\ast}$ with orthonormal $u_i\in U$, $v_i\in V$. The non-zero spectrum of $P=\vr Z^{\ast}Z\vr$ is that of $Z\rho Z^{\ast}=\sum_{i,j}s_is_j\ip{u_i}{\rho u_j}v_iv_j^{\ast}$, whose $e_2$ is $(s_1s_2)^2\det\rho_U$; similarly for $Q$ with $Z^{\ast}\rho Z$. The formula for $T$ follows from Proposition~\ref{prop:layers}(3). By Cauchy interlacing the eigenvalues $\mu_1\le\mu_2$ of $\rho_U$ satisfy $\lambda_1\le\mu_1\le\lambda_{d-1}$ and $\lambda_2\le\mu_2\le\lambda_d$. For the family, $U=\operatorname{span}(e_1,e_2)$ and $V=\operatorname{span}(e_{d-1},e_d)$; it lies in $\mathcal E_2$ when $d\ge4$.
\end{proof}

\begin{corollary}\label{cor:no-weight}
Let $d\ge4$ and let $\rho\ne\frac1dI$ have rank at least two. Then for $Z=c_1E_{d-1,1}+c_2E_{d,2}$ with $c_1c_2\ne0$, in an eigenbasis of $\rho$, one has $D=\Btr>0$ and $T=\frac14\abs{c_1c_2}^2(\lambda_{d-1}\lambda_d-\lambda_1\lambda_2)>0$. Hence there is no $c>0$ with $D\ge\Btr+cT$ for all $A,B$. For pure states $T$ vanishes identically.
\end{corollary}

\begin{proof}
Here $Z^2=0$ and $\tr\rho Z=0$, so $Z$ is balanced, and
\[
P=\operatorname{diag}(\abs{c_1}^2\lambda_1,\abs{c_2}^2\lambda_2,0,\dots,0),\qquad Q=\operatorname{diag}(0,\dots,0,\abs{c_1}^2\lambda_{d-1},\abs{c_2}^2\lambda_d)
\]
have disjoint supports; $D>0$ as $\lambda_d>0$, and Lemma~\ref{lem:Hayashi-equality} applies without faithfulness; as $PQ=0$, $\Delta_+=P$ and $\Delta_-=Q$, so $T=\frac14\abs{e_2(P)-e_2(Q)}$, which is the formula for $T$. For a pure state $\rank H\le1$. Since $\lambda_{d-1}>0$, the equality $\lambda_1\lambda_2=\lambda_{d-1}\lambda_d$ with $\lambda_1\le\lambda_{d-1}$, $\lambda_2\le\lambda_d$ forces $\lambda_1=\lambda_{d-1}$ and $\lambda_2=\lambda_d$, hence $\rho=\frac1dI$.
\end{proof}

\subsection*{Dimension four}
For $d=4$ and $Z\in\mathcal E_2$ the plane $V$ is determined by $U$: $V=\rho^{-1}U^{\perp}$. The layer $\mathcal E_2$ is thus a bundle over the Grassmannian $\mathrm{Gr}(2,4)$, which the Pl\"ucker embedding identifies with the Klein quadric $\{[u]\in\mathbb P(\wedge^2\mathbb C^4):u\wedge u=0\}$, with fibre the invertible maps $U\to V$. Let $\Lambda=\wedge^2\rho$.

\begin{proposition}\label{thm:klein}
Let $d=4$, $Z\in\mathcal E_2$, and let $u$ be a Pl\"ucker vector of $U$. Then
\[
\det\rho_U=\frac{\ip u{\Lambda u}}{\ip uu},\qquad \det\rho_V=\det\rho\,\frac{\ip u{\Lambda u}}{\ip u{\Lambda^2u}},
\]
and therefore
\[
4T=(s_1s_2)^2\,\frac{\ip u{\Lambda u}\,\abs{\ip u{(\Lambda^2-\det\rho)u}}}{\ip uu\,\ip u{\Lambda^2u}} .
\]
In particular $T$ vanishes on all of $\mathcal E_2$ if and only if $\ip u{(\Lambda^2-(\det\rho)I)u}=0$ for every decomposable vector $u$, which happens only for $\rho=\frac14I$.
\end{proposition}

\begin{proof}
The first formula is the Cauchy--Binet formula for the $2\times2$ minors. For the second, let $w_1,w_2$ be an orthonormal basis of $U^{\perp}$; then $\rho^{-1}w_1,\rho^{-1}w_2$ span $V$, and
\[
\det\rho_V=\frac{\det\bigl(\ip{\rho^{-1}w_i}{w_j}\bigr)}{\det\bigl(\ip{\rho^{-1}w_i}{\rho^{-1}w_j}\bigr)}=\frac{\det(\rho^{-1})_{U^{\perp}}}{\det(\rho^{-2})_{U^{\perp}}}.
\]
By Jacobi's complementary-minor identity ($\det(X^{-1})_{W^{\perp}}=\det X_W/\det X$ for invertible $X$ and a subspace $W$), $\det(\rho^{-k})_{U^{\perp}}=\det(\rho^k)_U/\det\rho^k$ for $k=1,2$, and $\det(\rho^2)_U=\ip u{\Lambda^2u}/\ip uu$. Substituting gives the second formula, and Proposition~\ref{prop:r2} gives $T$. Taking $u=e_i\wedge e_j$ in an eigenbasis forces $(\lambda_i\lambda_j)^2=\det\rho$ for all $i<j$, so all $\lambda_i$ are equal.
\end{proof}

This has a basis-free form in terms of the Hodge star. Fix a unit vector $e_{1234}\in\wedge^4\mathbb C^4$, define the symmetric bilinear form $\Omega$ on $\wedge^2\mathbb C^4$ by $u\wedge w=\Omega(u,w)\,e_{1234}$, and let $\Upsilon$ be the antilinear map with $\ip{\Upsilon u}w=\Omega(u,w)$; in the basis $e_i\wedge e_j$ it is the Hodge star followed by complex conjugation of coordinates, hence an antiunitary involution, and depends on the basis only through the phase of $e_{1234}$. Since $\Lambda u\wedge\Lambda w=\det\rho\cdot u\wedge w$ and $\Lambda$ is self-adjoint,
\[
\Upsilon\Lambda=\det\rho\cdot\Lambda^{-1}\Upsilon,
\]
so $\Lambda$ commutes with $\Upsilon$ if and only if $\Lambda^2=\det\rho$. Thus $T$ on the layer $\mathcal E_2$ measures the failure of $\wedge^2\rho$ to commute with the Hodge star. The vector $\Upsilon u$ is a Pl\"ucker vector of $U^{\perp}$, and Jacobi's identity used in the proof is the displayed identity applied to it.

\subsection*{The first layer and quadratic bounds}
The layer $\mathcal E_1$ is large enough to show that Hayashi's bound cannot be improved by any function of the commutator that is convex. Let $\rho$ be faithful, and let $\mathcal V$, $F_\rho$ and $N$ be as in Section~\ref{sec:prelim}, so that $\Btr=N([A,B])^2$ and Hayashi's relation reads $N\le\sqrt{F_\rho}$. Since $\vr$ is invertible, $N$ is a norm on $\mathcal V$.

\begin{proposition}\label{prop:envelope}
Let $\rho$ be faithful. Then $N$ is the largest sublinear function on $\mathcal V$ that is bounded above by $\sqrt{F_\rho}$. Moreover, $N^2$ is the largest real-valued convex function on $\mathcal V$ bounded above by $F_\rho$. In particular, if $\mathfrak q$ is a positive semidefinite real quadratic form on $\mathcal V$ with $D(A,B)\ge\mathfrak q([A,B])$ for all self-adjoint $A,B$, then $\mathfrak q(C)\le N(C)^2$ for all $C\in\mathcal V$; and $N(C)^2$ is the supremum of $\mathfrak q(C)$ over these forms, attained by a form of rank one.
\end{proposition}

\begin{proof}
Let $s$ be a convex function on $\mathcal V$ with $s\le\sqrt{F_\rho}$; every sublinear function is convex. For $C=0$, $s(0)\le\sqrt{F_\rho(0)}=0=N(0)$. Let $C\in\mathcal V$, $C\ne0$. The map $C\mapsto H=i\vr C\vr$ identifies $\mathcal V$ with the Hermitian $H$ satisfying $\tr(\rho^{-1}H)=0$, and $\norm H_1=2N(C)$. Put $c_x=\ip x{\rho^{-1}x}$ and write $H=i\vr C\vr=\sum_i\alpha_ip_ip_i^{\ast}-\sum_j\beta_jq_jq_j^{\ast}$ with $\alpha_i,\beta_j>0$ and orthonormal $p_1,p_2,\dots,q_1,q_2,\dots$. Since $\tr(\rho^{-1}H)=i\tr C=0$, $\varsigma=\sum_i\alpha_ic_{p_i}=\sum_j\beta_jc_{q_j}>0$. With $m_{ij}=\alpha_ic_{p_i}\beta_jc_{q_j}/\varsigma$ one has $\sum_jm_{ij}=\alpha_ic_{p_i}$ and $\sum_im_{ij}=\beta_jc_{q_j}$, hence
\[
H=\sum_{i,j}H_{ij},\qquad H_{ij}=m_{ij}\Bigl(\frac{p_ip_i^{\ast}}{c_{p_i}}-\frac{q_jq_j^{\ast}}{c_{q_j}}\Bigr),\qquad \sum_{i,j}\norm{H_{ij}}_1=\sum_{i,j}m_{ij}\Bigl(\frac1{c_{p_i}}+\frac1{c_{q_j}}\Bigr)=\norm H_1 .
\]
Normalising the summands, $i\vr C\vr/(2N(C))=\sum_kt_kH_k$ with $t_k\ge0$, $\sum_kt_k=1$ and $H_k=\alpha pp^{\ast}-\beta qq^{\ast}$, where $p\perp q$ are unit vectors, $\alpha,\beta>0$, $\alpha+\beta=1$ and $\alpha c_p=\beta c_q$ (every extreme point of $\{H=H^{\ast}:\norm H_1\le1,\ \tr(\rho^{-1}H)=0\}$ has this form \cite[Lemma~2.5]{SuzukiI}). Putting $C_k=-i\vr^{-1}H_k\vr^{-1}$, we get $C=\sum_kt_kX_k$ with $X_k=2N(C)C_k$, and $N(C_k)=\frac12$. Replacing $A$ by $\mu A$ shows $F_\rho(\mu X)=\mu^2F_\rho(X)$ for real $\mu\ne0$, so Jensen's inequality gives
\[
s(C)\ \le\ \sum_kt_k\,s(X_k)\ \le\ \sum_kt_k\sqrt{F_\rho(X_k)}\ =\ 2N(C)\sum_kt_k\sqrt{F_\rho(C_k)} .
\]
It therefore suffices to show $F_\rho(C_k)\le\frac14$. In Proposition~\ref{prop:variational} for $C_k$, where $H=\vr(iC_k)\vr=H_k$, with $u=\vr^{-1}p$ and $v=\vr^{-1}q$, one has $X_0=\alpha uu^{\ast}$ and $Y_0=\beta vv^{\ast}$, which are positive of rank one with the same trace $\alpha c_p=\beta c_q$, hence unitarily equivalent. So $F_\rho(C_k)=N(C_k)^2=\frac14$, and $s\le N$. Since $N$ is itself sublinear, $N$ is also the largest convex function below $\sqrt{F_\rho}$.
In the same decomposition, $F_\rho(X_k)=N(C)^2$ for every $k$.
Thus every convex $\psi\le F_\rho$ satisfies
$\psi(C)\le\sum_k t_k \psi(X_k)\le N(C)^2$, also trivially at zero.
Conversely, $N^2$ is convex and $N^2\le F_\rho$.

If $\mathfrak q$ is as in the statement, then $\sqrt{\mathfrak q}$ is a seminorm on $\mathcal V$ and $\sqrt{\mathfrak q}\le\sqrt{F_\rho}$, so $\mathfrak q\le N^2$ by the first part. Conversely, given $C$, choose a real linear functional $\ell\ne0$ on $\mathcal V$ with $\ell(C)=N(C)$ and $\abs{\ell}\le N$ (Hahn--Banach; for $C=0$ take $\ell$ norming any non-zero point); then $\mathfrak q=\ell^2$ is a positive semidefinite form of rank one with $\mathfrak q([A,B])\le N([A,B])^2=\Btr\le D$ and $\mathfrak q(C)=N(C)^2$.
\end{proof}

\begin{remark}[Quasiconvex envelope]\label{rem:quasiconvex}
A real-valued function on $\mathcal V$ is called quasiconvex if all its sublevel sets are convex; every convex function is quasiconvex. For an arbitrary state $\rho$, faithful or not, define $F_\rho(C)$ for $C\in\mathcal V$ by the same infimum as in Section~\ref{sec:prelim}, and put $N_\rho(C)=\frac12\norm{\rho^{1/2}C\rho^{1/2}}_1$. Then $N_\rho^2$ is the largest quasiconvex function on $\mathcal V$ bounded above by $F_\rho$; since $N_\rho^2$ is convex, it is also the largest convex one. No continuity or homogeneity of the competing functions is assumed, and for non-faithful $\rho$ we do not claim that the infimum $F_\rho(C)$ is attained.

Indeed, $N_\rho^2$ is convex, and $N_\rho^2\le F_\rho$ is Hayashi's relation, which holds for every state. Let $\psi\le F_\rho$ be quasiconvex. First let $\rho$ be faithful. For $C\ne0$ the convex decomposition $C=\sum_kt_kX_k$ in the proof of Proposition~\ref{prop:envelope} has $F_\rho(X_k)=N_\rho(C)^2$ for every $k$. Hence every $X_k$ lies in the convex set $\{\psi\le N_\rho(C)^2\}$, and so does $C$; that is, $\psi(C)\le N_\rho(C)^2$. For $C=0$, $\psi(0)\le F_\rho(0)=0$.

For general $\rho$ let $\tau=\frac1dI$ and $\sigma=(1-\varepsilon)\rho+\varepsilon\tau$ with $0<\varepsilon<1$, which is faithful. For a fixed pair $A,B$ let $g_\nu$ be the real covariance matrix, as in Section~\ref{sec:prelim}, and $m_\nu\in\mathbb R^2$ the column of the means $\tr\nu A$, $\tr\nu B$ in the state $\nu$. Expanding the second moments,
\[
g_\sigma=(1-\varepsilon)g_\rho+\varepsilon g_\tau+\varepsilon(1-\varepsilon)(m_\rho-m_\tau)(m_\rho-m_\tau)^{\top}\ \ge\ (1-\varepsilon)g_\rho .
\]
The determinant is monotone on positive semidefinite matrices, so $\det g_\sigma\ge(1-\varepsilon)^2\det g_\rho\ge(1-\varepsilon)^2F_\rho([A,B])$, and the infimum over the pairs with $[A,B]=C$ gives $F_\sigma(C)\ge(1-\varepsilon)^2F_\rho(C)$. Thus $(1-\varepsilon)^2\psi$ is a quasiconvex function bounded above by $F_\sigma$, and the faithful case gives $(1-\varepsilon)^2\psi(C)\le N_\sigma(C)^2$. As $\varepsilon\downarrow0$, $N_\sigma(C)\to N_\rho(C)$ by continuity of the square root and of the trace norm, and the claim follows. Only this one-sided estimate is used, not the convergence of $F_\sigma$ to $F_\rho$.
\end{remark}

\begin{corollary}\label{cor:comparison}
Let $\rho$ be faithful, with two smallest eigenvalues $\lambda_1\le\lambda_2$, counted with multiplicity, and let $w$ be one of the functions
\[
w_{\mathrm K}(C)=\Bigl(\frac{\lambda_1\lambda_2}{\lambda_1+\lambda_2}\tr(\rho C^{\ast}C)\Bigr)^{1/2},\qquad
w_p(C)=\bigl(4^{-1/p}\lambda_1\lambda_2\bigr)^{1/2}\norm C_p\quad(1\le p\le\infty)
\]
on $\mathcal V$, where $\norm{\cdot}_p$ is the Schatten norm, $\norm{\cdot}_\infty$ the operator norm and $1/\infty=0$. Then
\[
\bigl(\tfrac14\abs{\tr\rho C}^2+w(C)^2\bigr)^{1/2}\ \le\ N(C)=\tfrac12\tr\abs{\vr C\vr}\qquad(C\in\mathcal V).
\]
\end{corollary}

\begin{proof}
For all self-adjoint $A,B$ one has $\Var(A)\Var(B)\ge\frac14\abs{\tr\rho[A,B]}^2+\Cov(A,B)^2+w([A,B])^2$: for $w=w_{\mathrm K}$ this is the relation of Kimura, Mayumi, Ohno, Lee and Chru\'sci\'nski \cite{KMO25} (equation (4) of arXiv:2504.20404v5), and for $w=w_p$ it is \cite[Theorem~2]{YKMK26}, due to Yamashita, Koshihara, Mayumi and Kimura. Let $s(C)$ be the left side of the asserted inequality. Subtracting $\Cov(A,B)^2$ gives $D(A,B)\ge s([A,B])^2$. Every $C\in\mathcal V$ is a commutator of self-adjoint matrices, so the infimum over all pairs with $[A,B]=C$ gives $s\le\sqrt{F_\rho}$ on $\mathcal V$. The functions $\frac12\abs{\tr\rho C}$ and $w(C)$ are seminorms on $\mathcal V$, and $s(C)$ is the Euclidean norm of the vector in $\mathbb R^2$ which they form. This norm is monotone on vectors with non-negative entries and satisfies the triangle inequality, so $s$ is sublinear. Proposition~\ref{prop:envelope} gives $s\le N$.
\end{proof}

Thus, for a faithful state, each of these lower bounds for $\Var(A)\Var(B)$ is at most $\Cov(A,B)^2+\Btr$, the one given by Hayashi's relation, which is called the Nagaoka--Hayashi relation in \cite{YKMK26}. For $w=w_{\mathrm K}$ the inequality is already contained in \cite[Corollary~A and its proof]{SuzukiI} (see Section~\ref{sec:intro}). In \cite[Section~3.2]{YKMK26} Hayashi's bound and the bounds with $w_{\mathrm K}$ and with $w_p$ for $p=1$ are compared for one state and two one-parameter families of pairs in dimension three. All three coincide at one end of each family; elsewhere Hayashi's bound is the largest of the three, while the order of the other two depends on the family. A general analysis of the relations among these bounds is announced there for a separate paper in preparation (reference [22] in version~1). We state the corollary as an example of the maximality in Proposition~\ref{prop:envelope}, which applies to every lower bound for $D$ by a convex function of the commutator, and we make no claim of priority for the comparison itself. Pointwise dominance is compatible with optimality of the coefficients within the respective families, as established in \cite{KMO25,YKMK26}: that optimality concerns the coefficient of a bound of fixed form.

By Proposition~\ref{prop:envelope}, for faithful states, a positive semidefinite quadratic lower bound for $D$ in terms of the commutator is the same as a positive semidefinite quadratic form below $\Btr$, and such forms are the subject of the companion paper \cite{SuzukiIII}; and, by Remark~\ref{rem:quasiconvex}, for every state a lower bound for $D$ by commutator data alone that exceeds $\Btr$ somewhere cannot be quasiconvex in the commutator. The bounds of Sections~\ref{sec:d3}--\ref{sec:FCA}, whose corrections are formed from second elementary symmetric functions of the Jordan parts of $H$, are therefore not quasiconvex whenever they exceed $\Btr$ somewhere. For faithful $\rho$, the function $F_\rho$ itself coincides with $\Btr$ on the rays through the points $C_k$ used in the proof of Proposition~\ref{prop:envelope}, and exceeds it at every $C$ at which the inertia of $H$ is unbalanced, since then $X_0$ and $Y_0$ of Proposition~\ref{prop:variational} have different ranks (compare Proposition~\ref{prop:layers}).

The placement $\vr C\vr$ in Hayashi's term cannot be replaced by another member of the Heinz family. Let $d=2$, $\rho=\operatorname{diag}(\lambda_1,\lambda_2)$ with $0<\lambda_1<\lambda_2$, $A=\bigl(\begin{smallmatrix}0&-i\\ i&0\end{smallmatrix}\bigr)$ and $B=\operatorname{diag}(1,-1)$, so that $C=[A,B]=2i\bigl(\begin{smallmatrix}0&1\\ 1&0\end{smallmatrix}\bigr)$. For $0\le s\le1$ both $\frac12\tr\abs{\rho^sC\rho^{1-s}}$ and $\frac14\tr\abs{\rho^sC\rho^{1-s}+\rho^{1-s}C\rho^s}$ equal $\lambda_1^s\lambda_2^{1-s}+\lambda_1^{1-s}\lambda_2^s$, which for $s\ne\frac12$ exceeds $2\sqrt{\lambda_1\lambda_2}=\frac12\tr\abs{\vr C\vr}=\sqrt D$, the last equality because $D=\Btr$ for $d=2$ (Section~\ref{sec:prelim}). Thus for $s\ne\frac12$ neither $\frac12\tr\abs{\rho^sC\rho^{1-s}}$ nor its symmetrisation is a lower bound for $\sqrt D$.

\begin{remark}\label{rem:symmetric-spectrum}
For $\rho=\frac1dI$ and $C\in\mathcal V$, $C\ne0$, one has $F_\rho(C)=N(C)^2$ if and only if the spectrum of $iC$, with multiplicities, is symmetric about $0$ (\cite[Theorem~1.1(i)]{ErikssonRank}; Proposition~\ref{prop:variational}). Quantitatively, let $x_1\ge\dots\ge x_d$ and $y_1\ge\dots\ge y_d$ be the eigenvalues of $(iC)_+$ and $(iC)_-$. A pair with $[A,B]=C$ may be centred and balanced without changing $C$ or $D$; then $P=\frac1dZ^{\ast}Z$ and $Q=\frac1dZZ^{\ast}$ have the same eigenvalues $p_1\ge\dots\ge p_d\ge0$, and $\Delta=P-Q=\frac{2i}dC$ satisfies $\Delta\le P$ and $-\Delta\le Q$, so $p_j\ge\frac2d\max(x_j,y_j)$ by monotonicity of eigenvalues. Hence
\[
\sqrt D=\tfrac14\tr(P+Q)\ \ge\ \frac1d\sum_j\max(x_j,y_j)\ =\ N(C)+\frac1{2d}\sum_j\abs{x_j-y_j}
\]
for every such pair. For $\rho=\frac1dI$ this inequality is \cite[(21)]{ErikssonCeil}, with the same proof; Proposition~\ref{prop:WG} extends it to faithful states.
\end{remark}

\begin{proposition}\label{prop:tilt}
Let $\rho$ be a state, $A,B$ self-adjoint, $C=[A,B]$, and $\rho_t=\rho+itC$ for real $t$. Then the covariance matrix of $(A,B)$ in the state $\rho_t$ equals $g$ whenever $\rho_t\ge0$, and consequently
\[
\sqrt D\ \ge\ \sup\bigl\{\tfrac12\tr\abs{\rho_t^{1/2}C\rho_t^{1/2}}:\ t\in\mathbb R,\ \rho_t\ge0\bigr\}.
\]
For a fixed faithful $\rho$ the right side depends only on $C$, not on the pair $A,B$, and is therefore a lower bound for $\sqrt{F_\rho(C)}$.
\end{proposition}

\begin{proof}
Since $iC$ is self-adjoint and $\tr C=0$, $\rho_t$ is a state whenever $\rho_t\ge0$. For real $r,s$, not both zero, put $X=rA+sB$ and $Y=-sA+rB$; then $[X,Y]=(r^2+s^2)C$, so $(r^2+s^2)\tr(Cf(X))=\tr(Y[f(X),X])=0$ for every function $f$ on the spectrum of $X$. Hence every real linear combination of $A$ and $B$ has the same distribution in $\rho_t$ as in $\rho$; in particular $A$, $B$ and $A+B$ have the same means and variances, so $g$ and $D$ are the same. Hayashi's relation for the state $\rho_t$ gives $\sqrt D\ge\frac12\tr\abs{\rho_t^{1/2}C\rho_t^{1/2}}$, and we take the supremum over $t$.
\end{proof}

For $\rho=\frac1dI$ and $iC=\operatorname{diag}(1,\dots,1,-(d-1))$ one has $\rho_t=\frac1dI+t\,iC\ge0$ exactly for $-\frac1d\le t\le\frac1{d(d-1)}$, and the quantity $\frac12\tr\abs{\rho_t^{1/2}C\rho_t^{1/2}}$ inside the supremum is $(d-1)\bigl(\frac1d-\frac{d-2}2\,t\bigr)$; so the supremum is attained at the pure state $\rho_{-1/d}=e_de_d^{\ast}$ and equals $\frac{d-1}2$, whereas $N(C)=\frac{d-1}d$, and $F_\rho(C)\ge\frac{(d-1)^2}4$. The pair formed from $Z=\sum_{j=1}^{d-1}\sqrt{2j}\,E_{j+1,j}$, which is centred and balanced ($\tr Z=\tr Z^2=0$) with $[Z^{\ast},Z]=2iC$ and $\frac14\tr(P+Q)=\frac{d-1}2$, has $D=\frac{(d-1)^2}4$, so $F_\rho(C)=\frac{(d-1)^2}4=\frac{d^2}4N(C)^2$ (this value is known: by \cite[Theorem~1.1 and Corollary~1.2]{ErikssonRank}, $\frac d2$ is the largest value of $\sqrt{F_\rho(C)}/N(C)$ for $\rho=\frac1dI$, attained exactly on the nonzero multiples of this spectrum; the lower bound there comes from Horn inequalities, here from tilted states); for $d=3$ this is $iC=\operatorname{diag}(1,1,-2)$ with $F_\rho(C)=1$. Since the bound of Proposition~\ref{prop:tilt} is at most $\sqrt{F_\rho}$ and exceeds $N$ at this $C$, for $\rho=\frac1dI$ and $d\ge3$ it is not sublinear in $C$ by Proposition~\ref{prop:envelope}, and its square is not quasiconvex by Remark~\ref{rem:quasiconvex}. At $\rho=\frac1dI$, where $\Btr=\frac1{4d^2}\norm C_1^2$, the largest unitarily invariant quadratic form in $C$ below $\Btr$ is $\frac1{2d^2}\norm C_2^2$. Indeed, every such form is a multiple of $\norm C_2^2$, because the adjoint representation on $\mathcal V=\mathfrak{su}(d)$ is irreducible; and since $\tr(iC)_+=\tr(iC)_-=\frac12\norm C_1$, one has $\norm C_2^2\le2(\frac12\norm C_1)^2=\frac12\norm C_1^2$, with equality when $iC$ has the eigenvalues $1,-1,0,\dots,0$. At the above $C$ this form equals $\frac{d-1}{2d}=\frac2{d(d-1)}F_\rho(C)$, whereas $\Btr=\frac4{d^2}F_\rho(C)$. By the Cauchy--Schwarz inequality $\norm C_1^2\le d\norm C_2^2$, the form is at least $\frac2d\Btr$, with equality for $C\ne0$ exactly when the eigenvalues of $iC$ have the same absolute value, that is, when $d$ is even and $C\propto i(E-\frac12I)$ with $E$ a projection of rank $\frac d2$. The spectrum of this $iC$ is symmetric about $0$, so $F_\rho(C)=\Btr$ there by Remark~\ref{rem:symmetric-spectrum}. With Proposition~\ref{prop:envelope}, a unitarily invariant quadratic form in $[A,B]$ bounding $D$ from below at $\rho=\frac1dI$ is thus, for even $d$, at most $\frac2d$ times the least $D$ at such a commutator $C\propto i(E-\frac12I)$.

The bound of Proposition~\ref{prop:tilt} is not an equality in general. Take $\rho=\frac14I$ and $iC=\operatorname{diag}(3,1,-2,-2)$. Then one has $\rho_t\ge0$ exactly for $-\frac1{12}\le t\le\frac18$, and the quantity inside the supremum is $1+t$, so the supremum is $\frac98$. On the other hand, the eigenvalues of $(iC)_+$ and $(iC)_-$ are $(3,1,0,0)$ and $(2,2,0,0)$, so the inequality in Remark~\ref{rem:symmetric-spectrum} gives $\sqrt{F_\rho(C)}\ge\frac14(3+2)=\frac54$. By Proposition~\ref{prop:level2} below, $\frac98$ is the value of the relaxation of \eqref{eq:variational} in which unitary equivalence is replaced by $\tr X^2=\tr Y^2$. The gap is not a matter of convexity: by the argument of Remark~\ref{rem:symmetric-spectrum}, every feasible pair of \eqref{eq:variational} satisfies $\lambda^{\downarrow}_j(X)=\lambda^{\downarrow}_j(Y)\ge\max(x_j,y_j)$, with $x_j,y_j$ the eigenvalues of $(iC)_\pm$, hence the linear constraint $\tr X\ge\sum_j\max(x_j,y_j)$, which already gives $\frac12\tr\rho(X+Y)=\frac14\tr X\ge\frac54$ here (as $\tr X=\tr Y$).

\subsection*{The relaxation by equal power sums}

\begin{proposition}\label{prop:level2}
Let $\rho$ be faithful, $C\in\mathcal V$ and $G=iC$, and put
\[
N^{(2)}(C)=\min\bigl\{\tfrac12\tr\rho(X+Y):\ X,Y\ge0,\ X-Y=G,\ \tr X^2=\tr Y^2\bigr\}.
\]
Then $N(C)\le N^{(2)}(C)\le\sqrt{F_\rho(C)}$. With $\rho_t=\rho+tG$, as in Proposition~\ref{prop:tilt},
\[
N^{(2)}(C)=\max\bigl\{\tfrac12\tr\abs{\rho_t^{1/2}C\rho_t^{1/2}}:\ t\in\mathbb R,\ \rho_t\ge0\bigr\},
\]
and $t\mapsto\frac12\tr\abs{\rho_t^{1/2}C\rho_t^{1/2}}$ is concave on the interval $\{t:\rho_t\ge0\}$.
\end{proposition}

\begin{proof}
If $C=0$, all quantities vanish; let $C\ne0$, and write $\norm G$ for the operator norm. For $S=X+Y$ one has $\tr X^2-\tr Y^2=\tr\bigl((X-Y)(X+Y)\bigr)=\tr(GS)$, and $X=\frac12(S+G)$, $Y=\frac12(S-G)$ are positive if and only if $S\ge G$ and $S\ge-G$. Hence $N^{(2)}(C)=v(0)$, where
\[
v(c)=\inf\bigl\{\tfrac12\tr\rho S:\ S\ge\pm G,\ \tr(GS)=c\bigr\}\qquad(c\in\mathbb R).
\]
Unitarily equivalent $X,Y$ have $\tr X^2=\tr Y^2$, so the feasible pairs of \eqref{eq:variational} are feasible here; thus the set is not empty and $N^{(2)}(C)\le\sqrt{F_\rho(C)}$. It is closed, and $\frac12\tr\rho S\ge\frac12\lambda_1\tr S$ with $S\ge0$ on it, so the infimum is attained. Dropping the condition $\tr X^2=\tr Y^2$ gives $N(C)$ by Proposition~\ref{prop:variational}, so $N(C)\le N^{(2)}(C)$.

Let $\rho_t\ge0$ and $\sigma=\rho_t^{1/2}$. If $S\ge\pm G$, then $\frac12\sigma(S+G)\sigma$ and $\frac12\sigma(S-G)\sigma$ are positive with difference $\sigma G\sigma$, so $\tr(\rho_tS)=\tr(\sigma S\sigma)\ge\tr\abs{\sigma G\sigma}$ by Lemma~\ref{lem:blocks}. For $\varepsilon>0$ put $\sigma_\varepsilon=(\rho_t+\varepsilon I)^{1/2}$ and $S_\varepsilon=\sigma_\varepsilon^{-1}\abs{\sigma_\varepsilon G\sigma_\varepsilon}\sigma_\varepsilon^{-1}$; then $S_\varepsilon\ge\pm G$ and $\tr(\rho_tS_\varepsilon)\le\tr\bigl((\rho_t+\varepsilon I)S_\varepsilon\bigr)=\tr\abs{\sigma_\varepsilon G\sigma_\varepsilon}\to\tr\abs{\sigma G\sigma}$. Since $\abs{\sigma G\sigma}=\abs{\sigma C\sigma}$, we obtain, for every $t$ with $\rho_t\ge0$,
\begin{equation}\tag{V$'$}\label{eq:tilt-inf}
\varphi(t):=\tfrac12\tr\abs{\rho_t^{1/2}C\rho_t^{1/2}}=\inf\bigl\{\tfrac12\tr(\rho_tS):\ S\ge\pm G\bigr\}.
\end{equation}
As an infimum of affine functions of $t$, $\varphi$ is concave. If $S\ge\pm G$ and $\tr(GS)=0$, then $\tr\rho S=\tr\rho_tS$, so $\frac12\tr\rho S\ge\varphi(t)$ by \eqref{eq:tilt-inf}; hence $N^{(2)}(C)\ge\varphi(t)$.

Conversely, $v$ is convex on $\mathbb R$, because a convex combination of feasible $S$ for $c_1$ and $c_2$ is feasible for the same combination of $c_1,c_2$. It is finite: $v\ge0$, and for $\alpha=c/\tr G^2$ the matrix $S=(1+\abs\alpha)\norm G\,I+\alpha G$ satisfies $S\ge\pm G$ and, since $\tr G=0$, $\tr(GS)=c$. Hence $v$ has a subgradient at $0$: there is $\eta\in\mathbb R$ with $v(c)\ge v(0)+\eta c$ for all $c$. For $S\ge\pm G$ this gives $\frac12\tr\rho S\ge v(\tr GS)\ge v(0)+\eta\tr(GS)$, that is, $\frac12\tr(\rho_tS)\ge v(0)$ with $t=-2\eta$. Then $\rho_t\ge0$: otherwise $\ip w{\rho_tw}<0$ for some $w$, and $S=\norm G\,I+\mu ww^{\ast}$ satisfies $S\ge\pm G$ for all $\mu\ge0$, while $\frac12\tr(\rho_tS)\to-\infty$ as $\mu\to\infty$. By \eqref{eq:tilt-inf}, $\varphi(t)\ge v(0)=N^{(2)}(C)$. With the previous paragraph, $N^{(2)}(C)=\varphi(t)$ is the maximum.
\end{proof}

\subsection*{General faithful states}
Remark~\ref{rem:symmetric-spectrum} extends to faithful states with the weight $\kappa_1=\lambda_1/\lambda_d$.

\begin{proposition}\label{prop:WG}
Let $\rho$ be faithful, $A,B$ self-adjoint, $\kappa_1=\lambda_1/\lambda_d$, and let $x_1\ge\dots\ge x_d$ and $y_1\ge\dots\ge y_d$ be the eigenvalues of $H_+$ and $H_-$. Then
\[
\delta\ \ge\ \max\Bigl(\sum_j(\kappa_1x_j-y_j)_+,\ \sum_j(\kappa_1y_j-x_j)_+\Bigr).
\]
For $\rho=\frac1dI$ this is the inequality of Remark~\ref{rem:symmetric-spectrum}.
\end{proposition}

\begin{proof}
If $D=0$, then $H=0$. Otherwise let $Z$ be balanced, $X=\frac12Z^{\ast}Z$, $Y=\frac12ZZ^{\ast}$, $P_0=\vr X\vr=\frac12P$ and $Q_0=\vr Y\vr=\frac12Q$. Then $P_0-Q_0=H$ and $L(P_0,Q_0)=\frac12L(P,Q)=\delta$ by \eqref{eq:L=2delta}. As $P_0\ge H$ and $P_0\ge0$, monotonicity of eigenvalues gives $\lambda^{\downarrow}_j(P_0)\ge x_j$, and likewise $\lambda^{\downarrow}_j(Q_0)\ge y_j$. The eigenvalues of $Q_0=\vr Y\vr$ are those of $Y^{1/2}\rho Y^{1/2}$, and $\lambda_1Y\le Y^{1/2}\rho Y^{1/2}\le\lambda_dY$; with the same for $P_0$ and $X$, and since $X$ and $Y$ are unitarily equivalent,
\[
\lambda^{\downarrow}_j(Q_0)\ \ge\ \lambda_1\lambda^{\downarrow}_j(Y)=\lambda_1\lambda^{\downarrow}_j(X)\ \ge\ \kappa_1\lambda^{\downarrow}_j(P_0)\ \ge\ \kappa_1x_j .
\]
By Lemma~\ref{lem:blocks}, $\delta=L(P_0,Q_0)=\tr Q_0-\tr H_-\ge\sum_j\max(\kappa_1x_j,y_j)-\sum_jy_j=\sum_j(\kappa_1x_j-y_j)_+$. Exchanging $P_0$ and $Q_0$ gives the other bound. For $\rho=\frac1dI$, $\kappa_1=1$, $\sum_jx_j=\sum_jy_j$ and $H=\frac idC$, so the bound is $\frac12\sum_j\abs{x_j-y_j}$, which is the gain over $N(C)$ in Remark~\ref{rem:symmetric-spectrum}.
\end{proof}

For $\rho=\frac14I$ and $iC=\operatorname{diag}(3,1,-2,-2)$ Proposition~\ref{prop:WG} gives $\delta\ge\frac14$ and Corollary~\ref{cor:tracial-refined} gives $\delta\ge\frac18$, while for $iC=\operatorname{diag}(1,1,1,-3)$ they give $\frac12$ and $\frac34$; neither implies the other. In the first example $N^{(2)}(C)-N(C)=\frac98-1=\frac18$, so the bound $\delta\ge\frac14$ of Proposition~\ref{prop:WG} does not hold with $N^{(2)}(C)-N(C)$ in place of $\delta$, whereas the bound $\frac18$ of Corollary~\ref{cor:tracial-refined} does, by Theorem~\ref{thm:dominance}(6), here with equality.

\subsection*{A quadratic bound}
For $\rho=\frac1dI$ the term $T$ enters Corollary~\ref{cor:tracial} linearly. Its natural analogue $T^{\natural}$ for faithful $\rho$ obeys a quadratic bound in every dimension, and for $d\ge4$ and $\rho\ne\frac1dI$ no linear one.

\begin{lemma}\label{lem:overlap}
Let $P,Q$ be positive, $\Delta=P-Q$ and $R=\frac12(P+Q-\abs\Delta)$. Then $\norm R_1^2\le L(P,Q)\bigl(L(P,Q)+\norm\Delta_1\bigr)$.
\end{lemma}

\begin{proof}
Let $V$ be a self-adjoint unitary with $\tr(VR)=\norm R_1$, and $U=\Theta_+-\Theta_-$ with the spectral projections $\Theta_\pm$ of $\Delta$, so that $\Delta U=U\Delta=\abs\Delta$. For $r>0$ put $M=(2r)^{-1}I-rV$; then $M^2=\bigl((4r^2)^{-1}+r^2\bigr)I-V$ and $M\Delta M=(4r^2)^{-1}\Delta-\frac12(V\Delta+\Delta V)+r^2V\Delta V$. Since $MPM$ and $MQM$ are positive with difference $M\Delta M$, Lemma~\ref{lem:blocks} gives
\begin{align*}
\tr\bigl(M^2(P+Q)\bigr)\ &\ge\ \tr\abs{M\Delta M}\ \ge\ \tr(M\Delta MU)=(4r^2)^{-1}\norm\Delta_1-\tr(V\abs\Delta)+r^2\tr(V\Delta VU)\\
&\ge\ \tr(M^2\abs\Delta)-2r^2\norm\Delta_1 ,
\end{align*}
using $\tr\bigl((V\Delta+\Delta V)U\bigr)=2\tr(V\abs\Delta)$, $\abs{\tr(V\Delta VU)}\le\norm\Delta_1$ and $\tr(M^2\abs\Delta)=\bigl((4r^2)^{-1}+r^2\bigr)\norm\Delta_1-\tr(V\abs\Delta)$. As $2R=P+Q-\abs\Delta$ and $\tr R=L$, this reads $2\bigl((4r^2)^{-1}+r^2\bigr)L-2\norm R_1\ge-2r^2\norm\Delta_1$, i.e.
\[
\norm R_1\ \le\ \frac L{4r^2}+r^2\bigl(L+\norm\Delta_1\bigr)\qquad(r>0).
\]
If $L=0$, let $r\to0$. Otherwise $r^2=\frac12\sqrt{L/(L+\norm\Delta_1)}$ gives $\norm R_1\le\sqrt{L(L+\norm\Delta_1)}$.
\end{proof}

\begin{proposition}\label{prop:Tnat}
Let $\rho$ be faithful, $A,B$ self-adjoint, $\Psi=\rho^{-1}H\rho^{-1}$, and
\[
T^{\natural}=e_2\bigl(\vr^{-1}H_+\vr^{-1}\bigr)-e_2\bigl(\vr^{-1}H_-\vr^{-1}\bigr).
\]
\begin{enumerate}
\item For $Z=A+iB$ (not necessarily balanced), $P=\vr Z^{\ast}Z\vr$, $Q=\vr ZZ^{\ast}\vr$ and $R=\frac12(P+Q-\abs{P-Q})$ one has $T^{\natural}=\frac12\tr(\Psi R)$. In particular $T^{\natural}=0$ whenever $D=\Btr$.
\item If $H\ne0$, then $D-\Btr\ge(T^{\natural}/\norm\Psi)^2$, with the operator norm $\norm\Psi$.
\item For $\rho=\frac1dI$, $T^{\natural}=d^2T_s$, so $D-\Btr\ge\frac2{d^2}\abs{T^{\natural}}$ by Corollary~\ref{cor:tracial}. If $d\ge4$ and $\rho\ne\frac1dI$, there is no $c>0$ with $D-\Btr\ge c\abs{T^{\natural}}$ for all self-adjoint $A,B$.
\end{enumerate}
\end{proposition}

\begin{proof}
(1) Put $U_\pm=\vr^{-1}H_\pm\vr^{-1}$. Since $\tr(U_+-U_-)=\tr\rho^{-1}H=i\tr[A,B]=0$,
\[
T^{\natural}=\tfrac12\bigl(\tr U_-^2-\tr U_+^2\bigr)=-\tfrac12\tr\bigl((U_+-U_-)(U_++U_-)\bigr)=-\tfrac12\tr\bigl(\Psi\abs H\bigr).
\]
Since $Z^{\ast}Z-ZZ^{\ast}=2i[A,B]$, $P-Q=2H$ and $R=\frac12(P+Q)-\abs H$; moreover $\vr^{-1}H\vr^{-1}=i[A,B]=\frac12(Z^{\ast}Z-ZZ^{\ast})$, so
\[
\tr\bigl(\Psi(P+Q)\bigr)=\tr\bigl(\vr^{-1}H\vr^{-1}(Z^{\ast}Z+ZZ^{\ast})\bigr)=\tfrac12\bigl(\tr(Z^{\ast}Z)^2-\tr(ZZ^{\ast})^2\bigr)=0 .
\]
Hence $\frac12\tr(\Psi R)=-\frac12\tr(\Psi\abs H)=T^{\natural}$. The identity holds for every pair with the same commutator; if $D=\Btr>0$, apply it in a balanced frame, where $PQ=0$ by Lemma~\ref{lem:Hayashi-equality}, so $\abs{P-Q}=P+Q$ and $R=0$; if $D=0$, then $H=0$.

(2) In a balanced frame $L(P,Q)=2\delta$ and $\norm{P-Q}_1=2\tr\abs H$, so Lemma~\ref{lem:overlap} and \eqref{eq:product} give $\norm R_1^2\le2\delta(2\delta+2\tr\abs H)=4(D-\Btr)$, while $\abs{T^{\natural}}\le\frac12\norm\Psi\norm R_1$ by (1).

(3) For $\rho=\frac1dI$, $U_\pm=d\,H_\pm$. Now let $d\ge4$ and $\rho\ne\frac1dI$, and choose orthonormal eigenvectors $e,e',f,f'$ of $\rho$ with eigenvalues $\lambda,\lambda',\lambda_f,\lambda_{f'}$, where $\lambda\ne\lambda'$. Let $\mathcal S$ be their span. Operators below vanish on $\mathcal S^{\perp}$, and on $\mathcal S$ we write them as $4\times4$ matrices in the orthonormal basis $\bigl((e+e')/\sqrt2,\,f,\,(e-e')/\sqrt2,\,f'\bigr)$. In this basis $\rho^{-1}|_{\mathcal S}=\Sigma$ has the entries $\Sigma_{11}=\Sigma_{33}=s$, $\Sigma_{22}=u$, $\Sigma_{44}=v$, $\Sigma_{13}=\Sigma_{31}=r$ and $0$ elsewhere, where $s=\frac12(\lambda^{-1}+\lambda'^{-1})$, $r=\frac12(\lambda^{-1}-\lambda'^{-1})\ne0$, $u=\lambda_f^{-1}$ and $v=\lambda_{f'}^{-1}$. The family below starts in the equality set ($R_0=0$), and its direction sees the off-diagonal entry $r$ of $\rho^{-1}$, which makes $T^{\natural}$ linear in $t$ while $D-\Btr$ is quadratic. Fix $h>0$ with $h^2u\ne v$ and put, for real $t$,
\[
\widetilde Z_t=tE_{12}+hE_{32}+E_{41},\quad Z_t=\vr^{-1}\widetilde Z_t\vr^{-1},\quad A_t=\tfrac12(Z_t+Z_t^{\ast}),\quad B_t=\tfrac1{2i}(Z_t-Z_t^{\ast}),
\]
and $P_t=\vr Z_t^{\ast}Z_t\vr=\widetilde Z_t^{\ast}\Sigma\widetilde Z_t$, $Q_t=\widetilde Z_t\Sigma\widetilde Z_t^{\ast}$, $\Delta_t=P_t-Q_t$ and $R_t=\frac12(P_t+Q_t-\abs{\Delta_t})$. Then $P_0=\operatorname{diag}(v,h^2s,0,0)$ and $Q_0=\operatorname{diag}(0,0,h^2u,s)$, so $\Delta_t$ is invertible on $\mathcal S$ for small $\abs t$, $R_t$ is real-analytic in $t$, since $\abs{\Delta_t}=(\Delta_t^2)^{1/2}$, and $R_0=0$.

(a) As in the proof of Proposition~\ref{prop:variational}, $\sqrt{D}\le\frac12\bigl(\Var(A_t)+\Var(B_t)\bigr)\le\frac14\tr(P_t+Q_t)$ for the pair $(A_t,B_t)$, and $\sqrt{\Btr}=\frac14\norm{P_t-Q_t}_1$; hence $2\delta\le\tr R_t=L(P_t,Q_t)$. The real-analytic function $t\mapsto\tr R_t$ is non-negative and vanishes at $0$, so its linear term vanishes and $\tr R_t=O(t^2)$; thus $D-\Btr=\delta(\delta+\tr\abs H)=O(t^2)$ by \eqref{eq:product}.

(b) By (1), with $\Psi_t=\frac12\rho^{-1}\Delta_t\rho^{-1}$, $T^{\natural}=\frac12\tr(\Psi_tR_t)=\frac t2\tr(\Psi_0R'_0)+O(t^2)$, where $P'_0$, $Q'_0$ and $R'_0$ denote derivatives in $t$ at $t=0$. Differentiating $(P_t-R_t)(Q_t-R_t)=(\Delta_t)_+(\Delta_t)_-=0$ at $0$ and using $P'_0=2hr\,E_{22}$, so that $P'_0Q_0=0$, gives $P_0R'_0+R'_0Q_0=P_0Q'_0$, where $Q'_0=E_{12}\Sigma\widetilde Z_0^{\ast}+\widetilde Z_0\Sigma E_{21}=hu(E_{13}+E_{31})$. With the diagonal entries $p_i$ of $P_0$ and $q_j$ of $Q_0$, this reads $(p_i+q_j)(R'_0)_{ij}=(P_0Q'_0)_{ij}$; the only non-zero entry on the right is the $(1,3)$-entry $vhu$, and $p_i+q_j>0$ unless $i\in\{3,4\}$ and $j\in\{1,2\}$. As $R'_0$ is self-adjoint, $R'_0=\frac{vhu}{v+h^2u}(E_{13}+E_{31})$. On the other hand $\Psi_0=\frac12\Sigma \Delta_0\Sigma$ has the $(1,3)$-entry $\frac12sr(v-h^2u)\ne0$. Hence $\tr(\Psi_0R'_0)\ne0$, $T^{\natural}\ne0$ for small $t\ne0$, and $(D-\Btr)/\abs{T^{\natural}}=O(\abs t)$ as $t\to0$.
\end{proof}

\section{The inertia dichotomy and dimension three}\label{sec:d3}

Theorem~\ref{thm:W2} subtracts $T_{PQ}$. If one asks instead for a bound $D\ge\Btr+cT$ with a weight $c=c(\rho)$ and without $T_{PQ}$, the answer depends on the inertia $(n_+,n_-)$ of $H$ (Section~\ref{sec:prelim}). Since $\rank H\le\rank\rho$, and $e_2$ of a positive matrix of rank at most one vanishes, $T=0$ in each of the following cases: $d=2$ (for faithful $\rho$ because $H$ is then zero or indefinite, see below); $\rank\rho\le1$; $\rank\rho=2$ and $H$ indefinite. In particular all statements about $T$ are empty for $d=2$ and for pure states. If $\rho$ is faithful and $H\ne0$, then $n_+,n_-\ge1$, because $\tr\rho^{-1}H=i\tr[A,B]=0$. The dichotomy below concerns faithful states: by Remark~\ref{rem:nonfaithful-layers}, for non-faithful $\rho$ the class $\min(n_+,n_-)\le1$ also contains points with $D=\Btr$ and $T>0$.

\subsection*{\texorpdfstring{The class $\min(n_+,n_-)\ge2$}{Both inertia counts at least two}}
For faithful $\rho$, the points of Corollary~\ref{cor:no-weight} have inertia $(2,2)$. Hence, for $d\ge4$ and faithful $\rho\ne\frac1dI$,
\[
\inf\Bigl\{\frac{D-\Btr}{T}:\ \min(n_+,n_-)\ge2,\ T>0\Bigr\}=0 .
\]

\subsection*{\texorpdfstring{The class $\min(n_+,n_-)\le1$}{An inertia count at most one}}
In this class $e_2$ of one Jordan part of $H$ vanishes, so $T=\max\{e_2(H_+),e_2(H_-)\}$.

\begin{proposition}\label{prop:upper}
Let $\rho$ be faithful, $d\ge3$, and let $c^{\ast}_{\le1}(\rho)$ be the infimum of $(D-\Btr)/T$ over pairs with $\min(n_+,n_-)\le1$ and $T>0$. Then
\[
c^{\ast}_{\le1}(\rho)\ \le\ \frac{\lambda_1+\lambda_2}{\lambda_d}.
\]
\end{proposition}

\begin{proof}
In an eigenbasis with $\rho e_l=\lambda_le_l$, take $Z=E_{12}+\varepsilon E_{2d}$. As in Proposition~\ref{prop:W2-sharp}, $Z$ is balanced, $\Delta=\operatorname{diag}(-\lambda_1,\lambda_2(1-\varepsilon^2),0,\dots,0,\lambda_d\varepsilon^2)$ has inertia $(2,1)$, and
\[
\frac{D-\Btr}{T}=\frac{\lambda_1+\lambda_2+\varepsilon^2\lambda_d}{(1-\varepsilon^2)\lambda_d}\longrightarrow\frac{\lambda_1+\lambda_2}{\lambda_d}.\qedhere
\]
\end{proof}

The lower bound $c^{\ast}_{\le1}(\rho)\ge2\kappa$ follows from Corollary~\ref{cor:C1} below, because the smaller $e_2$ term vanishes in this class and $\delta\tr\abs H\le D-\Btr$ by \eqref{eq:product}; Section~\ref{sec:FCA} strengthens it in this class (Corollary~\ref{cor:FCA}). In dimension $3$ every pair with $T>0$ lies in this class, and the upper bound of Proposition~\ref{prop:upper} is the best constant (Theorem~\ref{thm:d3}).

\subsection*{The best constant in dimension three}

\begin{theorem}\label{thm:d3}
Let $d=3$, let $\rho$ be a state with eigenvalues $\lambda_1\le\lambda_2\le\lambda_3$, and $c=(\lambda_1+\lambda_2)/\lambda_3$. Then for all self-adjoint $A,B$,
\begin{equation}\label{eq:d3-strong}
\delta\,\tr\abs H\ \ge\ c\,T,
\end{equation}
equivalently $D\ge\Btr+cT+\delta^2$. In particular $D\ge\Btr+cT$, and the inequality is strict whenever $T>0$. If $\rank\rho\ge2$, the constant $c$ is best possible, both in \eqref{eq:d3-strong} and in $D\ge\Btr+cT$.
\end{theorem}

The idea of the proof is as follows. Let $\rho$ be faithful and suppose that $\Delta=2H$ has two positive eigenvalues $\theta_1,\theta_2$ and one negative eigenvalue, so that $4T=\theta_1\theta_2$. We transfer the positive spectral plane of $\Delta$ to a plane on which $[Z^{\ast},Z]$ has a positive compression $\Delta_\Pi$, and write $\theta_1\theta_2$ as a product of two determinants of $2\times2$ matrices, one of them $\det\Delta_\Pi$. It then remains to bound the product $L(P,Q)\tr\abs\Delta$ from below. The factor $\tr\abs\Delta$ is the trace of $\Delta_\Pi$ against a weight, which Lemma~\ref{lem:weight} estimates and which produces the constant $c$; the factor $L(P,Q)$ dominates the trace of the compression of $ZZ^{\ast}$ against another weight, and, after the first estimate, Lemma~\ref{lem:K} bounds the product of the two traces from below by a multiple of $\det\Delta_\Pi$.

Both lemmas concern $2\times2$ matrices. For a $2\times2$ matrix $Y$ let $\adj Y=(\tr Y)I-Y$; it is linear in $Y$ and $Y\adj Y=\det Y$.

\begin{lemma}\label{lem:weight}
Let $\rho>0$ on $\mathbb C^3$ with eigenvalues $\lambda_1\le\lambda_2\le\lambda_3$, $c=(\lambda_1+\lambda_2)/\lambda_3$, $n$ a unit vector, $u=\vr n$, $v=\vr^{-1}n$, $m=v/\norm v$, $\Pi=I-mm^{\ast}$, $\mu=\ip n{\rho^{-1}n}^{-1}$, $w=\Pi u$, and let $\Gamma$ be the restriction of $\rho-uu^{\ast}$ to $\ran\Pi$. Then $\Gamma>0$ on $\ran\Pi$, $\Pi\rho\Pi=\Gamma+ww^{\ast}$, and
\[
\Pi\rho\Pi+\mu\Pi\ \ge\ c\,\adj(\Pi\rho\Pi)\ \ge\ c\,\adj\Gamma=c\det\Gamma\cdot\Gamma^{-1}\qquad\text{on }\ran\Pi .
\]
\end{lemma}

\begin{proof}
$(\rho-uu^{\ast})m\propto\vr(I-nn^{\ast})n=0$, so $\rho-uu^{\ast}=\vr(I-nn^{\ast})\vr$ lives on $\ran\Pi$ and has rank $2$; also $\ip m{\rho m}=\norm v^{-2}=\mu$ and $\ip mu=\norm v^{-1}$, which gives $\Pi\rho\Pi=\Gamma+ww^{\ast}$. Since $\adj(ww^{\ast})=\norm w^2-ww^{\ast}\ge0$, $\adj\Gamma\le\adj(\Pi\rho\Pi)$. Let $\nu_1\ge\nu_2$ be the eigenvalues of $\Pi\rho\Pi$ on $\ran\Pi$. The smallest eigenvalue of $\Pi\rho\Pi+\mu-c\adj(\Pi\rho\Pi)$ is $\nu_2+\mu-c\nu_1$. Now $\mu+\nu_1+\nu_2=\tr\rho$ and $\nu_1\le\lambda_3$ (a compression does not increase the largest eigenvalue), so $\nu_2+\mu=\tr\rho-\nu_1\ge\lambda_1+\lambda_2=c\lambda_3\ge c\nu_1$.
\end{proof}

\begin{lemma}\label{lem:K}
Let $Y\ge0$, $N>0$, $\Gamma>0$ be $2\times2$ matrices with $\lambda_{\min}(Y+N)\le\tr Y$. Then $\tr(\Gamma Y)\,\tr(\Gamma^{-1}N)\ge\det N$.
\end{lemma}

\begin{proof}
Put $F=\adj N>0$, so that $N=\det N\cdot F^{-1}$; we must show $\tr(\Gamma Y)\tr(\Gamma^{-1}F^{-1})\ge1$. By the Cauchy--Schwarz inequality $\norm{UV}_1\le\norm U_2\norm V_2$ with $U=Y^{1/2}\Gamma^{1/2}$, $V=\Gamma^{-1/2}F^{-1/2}$, the left side is at least $\norm{Y^{1/2}F^{-1/2}}_1^2\ge\lambda_{\max}(F^{-1/2}YF^{-1/2})$. If this were $<1$, then $Y<F=(\tr N)I-N$, i.e.\ $Y+N<(\tr N)I$, so $\lambda_{\max}(Y+N)<\tr(Y+N)-\tr Y$ and $\tr Y<\lambda_{\min}(Y+N)$, a contradiction.
\end{proof}

The hypothesis cannot be dropped: $Y=0$ violates the conclusion.

\begin{proof}[Proof of Theorem~\ref{thm:d3}]
\emph{Reductions.} Assume first that $\rho$ is faithful. If $D=0$ there is nothing to prove. Pass to a balanced frame, so that $P,Q\ge0$, $\Delta=P-Q=2H=\vr X\vr$ with $X=[Z^{\ast},Z]$, $\tr(P+Q)=4\sqrt D$ and $\tr\abs\Delta=4\sqrt{\Btr}$. If $T=0$ the claim is $\delta\ge0$, which is Hayashi's inequality. Let $T>0$. Since $\tr\rho^{-1}\Delta=\tr X=0$ and $\rho^{-1}>0$, $\Delta$ has eigenvalues of both signs; as $T>0$ requires two eigenvalues of the same sign, the inertia is $(2,1)$ or $(1,2)$. Replacing $Z$ by $Z^{\ast}$ if necessary, the eigenvalues of $\Delta$ are $\theta_1\ge\theta_2>0>-\theta_3$, and $T=\frac14\theta_1\theta_2$. Let $n$ be the unit eigenvector for $-\theta_3$ (unique up to phase), $\Theta=I-nn^{\ast}$, and use the notation of Lemma~\ref{lem:weight}.

\emph{Step 1.} Splitting traces along $n$ and $\Theta$, $L(P,Q)=\ip n{Pn}+\tr\Theta Q$, and $L=L(P,Q)=2\delta$ by \eqref{eq:L=2delta}; $4(D-\Btr)=L^2+L\tr\abs\Delta$.

\emph{Step 2.} Let $A_\Pi=\Pi Z^{\ast}Z\Pi$, $B_\Pi=\Pi ZZ^{\ast}\Pi$, $\Delta_\Pi=A_\Pi-B_\Pi=\Pi X\Pi$. The map $\mathsf F=\vr|_{\ran\Theta}:\ran\Theta\to\ran\Pi$ is bijective (since $\ip{\vr\theta}{\vr^{-1}n}=\ip\theta n$), $\Theta\Delta\Theta=\mathsf F^{\ast}\Delta_\Pi\mathsf F$ and $\Gamma=\mathsf F\mathsf F^{\ast}$, as $\vr\Theta\vr=\rho-uu^{\ast}$. Hence $\Delta_\Pi>0$, $\theta_1\theta_2=\det\Gamma\det \Delta_\Pi$, and
\[
L=\norm{Zu}^2+\tr\bigl((\rho-uu^{\ast})ZZ^{\ast}\bigr)\ \ge\ \tr(\Gamma B_\Pi).
\]

\emph{Step 3.} Insert $\Delta=\Theta\Delta\Theta-\theta_3nn^{\ast}$ into $\tr\rho^{-1}\Delta=0$. Since $\ip n{\rho^{-1}n}=\mu^{-1}$ and $\mathsf F\Theta\rho^{-1}\Theta\mathsf F^{\ast}=\Pi+\mu^{-1}ww^{\ast}$, we get $\theta_3=\tr\bigl((\mu\Pi+ww^{\ast})\Delta_\Pi\bigr)$. Indeed $\vr\Theta\rho^{-1}\Theta\vr=(I-uv^{\ast})(I-vu^{\ast})$ vanishes on $m$ because $\ip uv=1$, and as $\Pi v=0$ its compression to $\ran\Pi$ is $\Pi+\norm v^2ww^{\ast}$, with $\norm v^2=\mu^{-1}$. As $\theta_1+\theta_2=\tr\Theta\Delta\Theta=\tr(\Gamma \Delta_\Pi)$ and $\Gamma+ww^{\ast}=\Pi\rho\Pi$ (Lemma~\ref{lem:weight}), we obtain
\[
\tr\abs\Delta=\theta_1+\theta_2+\theta_3=\tr\bigl((\Pi\rho\Pi+\mu\Pi)\Delta_\Pi\bigr).
\]

\emph{Step 4.} By Lemma~\ref{lem:weight} and $\Delta_\Pi\ge0$, $\tr\abs\Delta\ge c\det\Gamma\,\tr(\Gamma^{-1}\Delta_\Pi)$.

\emph{Step 5.} Let $M=\Pi Z\Pi$ and $r=\Pi Z^{\ast}m$. Then $A_\Pi=M^{\ast}M+rr^{\ast}$ and $B_\Pi\ge MM^{\ast}$. The perturbation $A_\Pi-M^{\ast}M=\Pi Z^{\ast}(I-\Pi)Z\Pi$ has rank at most $\rank(I-\Pi)=1<2=\dim\ran\Pi$, so there is a unit $e\in\ran\Pi$ orthogonal to $r$, and $\lambda_{\min}(A_\Pi)\le\ip e{A_\Pi e}=\norm{Me}^2\le\tr MM^{\ast}\le\tr B_\Pi$. Lemma~\ref{lem:K} with $Y=B_\Pi$, $N=\Delta_\Pi$ gives $\tr(\Gamma B_\Pi)\tr(\Gamma^{-1}\Delta_\Pi)\ge\det \Delta_\Pi$.

\emph{Step 6.} Multiplying the non-negative inequalities of Steps 2 and 4 and using Step 5,
\[
L\tr\abs\Delta\ \ge\ c\det\Gamma\det \Delta_\Pi=c\,\theta_1\theta_2=4cT .
\]
With $L=2\delta$ and $\tr\abs\Delta=2\tr\abs H$ this is \eqref{eq:d3-strong}; then $D-\Btr=\delta^2+\delta\tr\abs H\ge\delta^2+cT$ by \eqref{eq:product}.

\emph{Non-faithful states.} Both sides of \eqref{eq:d3-strong} are continuous in $\rho$ (with $c=\lambda_2/\lambda_3$ when $\lambda_1=0$), so \eqref{eq:d3-strong} holds for all states. If $T>0$ and $\lambda_2>0$, then $c>0$ forces $\delta>0$, and $D-\Btr=\delta^2+\delta\tr\abs H>cT$. If $\lambda_2=0$, then $\rho$ is pure, $H$ has rank at most one and $T=0$.

\emph{Optimality.} Take $\rho=\operatorname{diag}(\rho_1,\rho_2,\rho_3)$ with $\rho_1=\lambda_1$, $\rho_2=\lambda_2>0$, $\rho_3=\lambda_3$, and $Z=E_{12}+\varepsilon E_{23}$, $0<\varepsilon<1$. By the computation in Proposition~\ref{prop:W2-sharp} (which does not use $\rho_1>0$),
\[
\frac{D-\Btr}{T}=\frac{\rho_1+\rho_2+\varepsilon^2\rho_3}{(1-\varepsilon^2)\rho_3},\qquad \frac{\delta\tr\abs H}{T}=\frac{\rho_1+\rho_2+\varepsilon^2(\rho_3-\rho_2)}{(1-\varepsilon^2)\rho_3},
\]
and both tend to $c$.
\end{proof}

\begin{remark}
Dimension three enters at three places: the inertia $(2,1)$ in the reductions; the $2\times2$ algebra in Lemma~\ref{lem:weight}, Lemma~\ref{lem:K} and Step 2 ($e_2=\det$, linearity of $\adj$); and the rank count in Step 5, which needs the negative side to be one-dimensional. For faithful $\rho$ and the family of Corollary~\ref{cor:no-weight} with $d=4$, and with $\Pi$ the projection onto $(\vr^{-1}\ran\Theta_-)^{\perp}$, where $\Theta_-$ is now the two-dimensional negative spectral projection of $\Delta$, the perturbation $\Pi Z^{\ast}(I-\Pi)Z\Pi$ has rank $2$, $B_\Pi=0$, and the hypothesis of Lemma~\ref{lem:K} fails. For $\rho=\frac13I$ the theorem gives $D\ge\Btr+2T+\delta^2$, which is also Corollary~\ref{cor:tracial}.
\end{remark}

\section{A weight in every dimension}\label{sec:improved}
In this section $\rho$ is an arbitrary state, not necessarily faithful, $\kappa=\kappa(\rho)$ is as in Section~\ref{sec:prelim} (eigenvalues on all of $\mathbb C^d$), and $Z\in M_d(\mathbb C)$ is arbitrary, not necessarily balanced. Put $P=\vr Z^{\ast}Z\vr$, $Q=\vr ZZ^{\ast}\vr$, $\Delta=P-Q$, $\tau_\pm=\tr \Delta_\pm$, $L=L(P,Q)$ and
\[
p=e_2(P),\qquad q=e_2(Q),\qquad x=e_2(\Delta_+),\qquad y=e_2(\Delta_-).
\]
Let $n_\pm$ be the numbers of positive and of negative eigenvalues of $\Delta$, let $\mu_1\ge\dots\ge\mu_{n_+}>0$ be the eigenvalues of $\Delta_+$ on $\ran\Theta_+$ and $\nu_1\ge\dots\ge\nu_{n_-}>0$ those of $\Delta_-$ on $\ran\Theta_-$, and write their tails as
\[
\mu_{>k}=\sum_{i>k}\mu_i,\qquad \nu_{>k}=\sum_{j>k}\nu_j\qquad(k\ge0),
\]
so that $\mu_{>0}=\tau_+$, $\nu_{>0}=\tau_-$, $\mu_{>k}=0$ for $k\ge n_+$, $\nu_{>k}=0$ for $k\ge n_-$, $x=\sum_{k\ge1}\mu_k\mu_{>k}$ and $y=\sum_{k\ge1}\nu_k\nu_{>k}$. The aim of this section is the inequality $\max(\kappa x-y,\kappa y-x)\le\frac12L(\tau_++\tau_-)$ (Theorem~\ref{thm:C1}); its two halves are Theorem~\ref{thm:FCD}, via Lemma~\ref{lem:A}, and Theorem~\ref{thm:FWT}, via Lemmas~\ref{lem:tails} and \ref{lem:seq}.

\begin{lemma}\label{lem:A}
$\kappa\,p\le q$ and $\kappa\,q\le p$.
\end{lemma}

\begin{proof}
Since $e_2(Y)=\tr\wedge^2Y$ and $\wedge^2$ is multiplicative, $p=\tr\bigl(\wedge^2\vr\,\wedge^2(Z^{\ast}Z)\,\wedge^2\vr\bigr)=\tr\bigl(\wedge^2\rho\cdot\wedge^2(Z^{\ast}Z)\bigr)$, and likewise $q=\tr\bigl(\wedge^2\rho\cdot\wedge^2(ZZ^{\ast})\bigr)$. The eigenvalues of $\wedge^2\rho$ are $\lambda_i\lambda_j$ ($i<j$), so $\lambda_1\lambda_2\le\wedge^2\rho\le\lambda_{d-1}\lambda_d$. The matrices $\wedge^2(Z^{\ast}Z)$ and $\wedge^2(ZZ^{\ast})$ are positive and have the same trace $s$, the second elementary symmetric function of the squared singular values of $Z$. Hence $\lambda_1\lambda_2s\le p,q\le\lambda_{d-1}\lambda_ds$. If $\lambda_{d-1}=0$, then $\kappa=0$ and there is nothing to prove; otherwise $q\ge\lambda_1\lambda_2s=\kappa\lambda_{d-1}\lambda_ds\ge\kappa p$, and symmetrically $p\ge\kappa q$.
\end{proof}

For every $d\ge3$ and $\lambda_{d-1}>0$ one of the two inequalities can be an equality with $p,q$ not both zero: in an eigenbasis of $\rho$, $Z=E_{12}+E_{23}$ gives $p=\lambda_2\lambda_3$ and $q=\lambda_1\lambda_2=\kappa p$ when $d=3$, and the family of Corollary~\ref{cor:no-weight} gives $p=\kappa q$ when $d\ge4$; Proposition~\ref{prop:r2} is the case $Z\in\mathcal E_2$.

\begin{remark}\label{rem:kappa-convention}
The convention that $\lambda_1,\dots,\lambda_d$ are the eigenvalues on all of $\mathbb C^d$ is essential. For $d=3$, $\rho=\operatorname{diag}(0,\frac12,\frac12)$ and $Z=E_{12}+E_{23}$ one has $P=\operatorname{diag}(0,\frac12,\frac12)$, $Q=\operatorname{diag}(0,\frac12,0)$, $p=\frac14$ and $q=0$. Here $\kappa=0$, whereas the same expression formed with the eigenvalues of $\rho$ on its support would be $1$, and $q\ge p$ fails. The reason is that $P$ and $Q$ depend only on $s(\rho)Z^{\ast}Zs(\rho)$ and $s(\rho)ZZ^{\ast}s(\rho)$, $s(\rho)$ being the support projection of $\rho$, and these two compressions need not have the same $e_2$.
\end{remark}

\begin{lemma}\label{lem:identity}
For arbitrary positive $P,Q$ let $R=P-\Delta_+=Q-\Delta_-$, as in the proof of Theorem~\ref{thm:W1}. Then $\tr R=L$,
\[
q-y=L\tau_--\tr(\Delta_-P)+e_2(R),\qquad p-x=L\tau_+-\tr(\Delta_+Q)+e_2(R),
\]
and $e_2(R)\le\frac12L^2$.
\end{lemma}

\begin{proof}
$\tr R=\tr P-\tau_+=\tr Q-\tau_-$, so $\tr R=\frac12(\tr P+\tr Q-\tau_+-\tau_-)=L$. For self-adjoint $Y_1,Y_2$, $e_2(Y_1+Y_2)=e_2(Y_1)+e_2(Y_2)+\tr Y_1\tr Y_2-\tr(Y_1Y_2)$. Applied to $Q=R+\Delta_-$ this gives $q=e_2(R)+y+L\tau_--\tr(R\Delta_-)$, and $\tr(R\Delta_-)=\tr((P-\Delta_+)\Delta_-)=\tr(P\Delta_-)$ because $\Delta_+\Delta_-=0$. Applied to $P=R+\Delta_+$ it gives $p=e_2(R)+x+L\tau_+-\tr(R\Delta_+)$ with $\tr(R\Delta_+)=\tr((Q-\Delta_-)\Delta_+)=\tr(Q\Delta_+)$. Finally $e_2(R)=\frac12\bigl(L^2-\tr R^2\bigr)\le\frac12L^2$, since $R$ is self-adjoint.
\end{proof}

\subsection*{The side of the larger Jordan trace}

\begin{theorem}\label{thm:FCD}
For every state $\rho$ and every $Z\in M_d(\mathbb C)$,
\[
\kappa x-y\ \le\ L\max\bigl(\tau_-,\tfrac12(1-\kappa)\tau_+\bigr),\qquad \kappa y-x\ \le\ L\max\bigl(\tau_+,\tfrac12(1-\kappa)\tau_-\bigr).
\]
In particular $\max(\kappa x-y,\kappa y-x)\le L\max(\tau_+,\tau_-)$, and $\kappa x-y\le\frac12L(\tau_++\tau_-)$ whenever $\tau_-\le\tau_+$.
\end{theorem}

\begin{proof}
\emph{Step 1.} If $\Delta_+=0$, then $x=0$ and $\kappa x-y\le0$; let $\Delta_+\ne0$, so that $\mu_1$ is the largest eigenvalue of $\Delta_+$ and $\tau_+=\mu_1+\mu_{>1}$. By Lemma~\ref{lem:A}, $q-\kappa p\ge0$, so by Lemma~\ref{lem:identity}
\[
\kappa x-y\ \le\ (q-y)-\kappa(p-x)\ =\ L\tau_--\kappa L\tau_++\kappa\tr(\Delta_+Q)-\tr(\Delta_-P)+(1-\kappa)\,e_2(R).
\]
With the blocks of \eqref{eq:L-blocks}, $\tr(\Delta_+Q)=\tr(\Delta_+Q_{++})\le\mu_1\tr Q_{++}\le\mu_1L$ and also $\tr(\Delta_-P)=\tr(\Delta_-P_{--})\ge0$; moreover $(1-\kappa)e_2(R)\le\frac12(1-\kappa)L^2$ by Lemma~\ref{lem:identity}, since $0\le\kappa\le1$. Hence
\begin{equation}\label{eq:FCB}
\kappa x-y\ \le\ L\bigl(\tau_--\kappa\mu_{>1}+\tfrac12(1-\kappa)L\bigr).
\end{equation}

\emph{Step 2.} $x=\mu_1\mu_{>1}+e_2(\mu_2,\mu_3,\dots)\le\mu_1\mu_{>1}+\frac12\mu_{>1}^2\le\mu_{>1}\tau_+$.

\emph{Step 3.} If $\frac12(1-\kappa)L\le\kappa\mu_{>1}$, then \eqref{eq:FCB} gives $\kappa x-y\le L\tau_-$. Otherwise $\kappa\mu_{>1}<\frac12(1-\kappa)L$, and Step 2 gives $\kappa x-y\le\kappa x\le\kappa\mu_{>1}\tau_+\le\frac12(1-\kappa)L\tau_+$. This proves the first inequality. Replacing $Z$ by $Z^{\ast}$ exchanges $P$ and $Q$, $\Delta_+$ and $\Delta_-$, $x$ and $y$, $\tau_+$ and $\tau_-$, and leaves $L$ unchanged; this gives the second. For the last two statements note that $\frac12(1-\kappa)\tau_\pm\le\tau_\pm$ and that, if $\tau_-\le\tau_+$, both $\tau_-$ and $\frac12(1-\kappa)\tau_+$ are at most $\frac12(\tau_++\tau_-)$.
\end{proof}

Theorem~\ref{thm:FCD} is sharp in the following cases. For $d\ge4$ and $\lambda_{d-1}>0$, on the family of Corollary~\ref{cor:no-weight}, its second inequality is the equality $0=0$ (Remark~\ref{rem:C1-sharp}). For $d=3$, faithful $\rho$ and $Z=E_{12}+\varepsilon E_{23}$ with $\varepsilon>0$ sufficiently small, in an eigenbasis with $(\rho_1,\rho_2,\rho_3)=(\lambda_1,\lambda_2,\lambda_3)$, the proof of Proposition~\ref{prop:W2-sharp} gives $\kappa x-y=\lambda_1\lambda_2\varepsilon^2(1-\varepsilon^2)$ and $L\tau_-=\lambda_1\lambda_2\varepsilon^2$, with ratio $1-\varepsilon^2\to1$, and the maximum in the first inequality equals $\tau_-$ for such $\varepsilon$ if $\lambda_1>\frac12(1-\kappa)\lambda_2$, for instance if $\lambda_1=\lambda_2$.

\subsection*{The side of the smaller Jordan trace}
In this subsection $\rho$ is faithful, and we put
\[
\kappa_1=\frac{\lambda_1}{\lambda_d}.
\]
For $d\ge3$ we have $\kappa\le\kappa_1$, because $\lambda_2\le\lambda_{d-1}$. (For $d=2$, $\kappa=1$ is larger than $\kappa_1$ unless $\rho=\frac12I$; but for $d=2$ and faithful $\rho$ one has $x=y=0$, see the proof of Theorem~\ref{thm:C1}.)

\begin{lemma}\label{lem:tails}
Let $\rho$ be faithful. For every $k\ge0$,
\[
\kappa_1\,\mu_{>k}\ \le\ \nu_{>k}+L\qquad\text{and}\qquad \kappa_1\,\nu_{>k}\ \le\ \mu_{>k}+L .
\]
\end{lemma}

\begin{proof}
Extend $(\mu_i)$ and $(\nu_j)$ by zeros to length $d$, and let $p_1\ge\dots\ge p_d$ and $q_1\ge\dots\ge q_d$ be the eigenvalues of $P$ and $Q$. Since $P\ge\Delta$, $P\ge0$, $Q\ge-\Delta$ and $Q\ge0$, monotonicity of eigenvalues gives $p_j\ge\mu_j$ and $q_j\ge\nu_j$. The eigenvalues of $P=\vr Z^{\ast}Z\vr$ are those of $\abs Z\rho\abs Z$, and $\lambda_1Z^{\ast}Z\le\abs Z\rho\abs Z\le\lambda_dZ^{\ast}Z$; likewise for $Q$ and $ZZ^{\ast}$. Let $\sigma_1\ge\dots\ge\sigma_d$ be the common eigenvalues of $Z^{\ast}Z$ and $ZZ^{\ast}$. Then $\lambda_1\sigma_j\le p_j,q_j\le\lambda_d\sigma_j$, so $q_j\ge\lambda_1\sigma_j\ge\kappa_1p_j\ge\kappa_1\mu_j$. Hence, using $q_j\ge\nu_j$ for all $j$ and $\sum_j(q_j-\nu_j)=\tr Q-\tau_-=\tr R=L$ (Lemma~\ref{lem:blocks}),
\[
\kappa_1\mu_{>k}-\nu_{>k}\ \le\ \sum_{j>k}(q_j-\nu_j)\ \le\ \sum_j(q_j-\nu_j)\ =\ L .
\]
Replacing $Z$ by $Z^{\ast}$ exchanges $P$ and $Q$, the $\mu_i$ and the $\nu_j$, and leaves $L$ unchanged; this gives the second inequality.
\end{proof}

For $k=0$ the lemma reads $\kappa_1\tau_+\le\tau_-+L$ and $\kappa_1\tau_-\le\tau_++L$. For $k=1$ and $n_-=1$ it reads $\kappa_1\mu_{>1}\le L$; this is used in Section~\ref{sec:FCA}.

The next lemma concerns finite non-increasing sequences of positive numbers, with the tails $\mu_{>j}$, $\nu_{>j}$ defined as above and $e_2(\mu)=\sum_{i<i'}\mu_i\mu_{i'}=\sum_{j\ge1}\mu_j\mu_{>j}$.

\begin{lemma}\label{lem:seq}
Let $\mu_1\ge\dots\ge\mu_n>0$ and $\nu_1\ge\dots\ge\nu_m>0$ $(n,m\ge0)$ with $\alpha=\sum_i\mu_i\le\beta=\sum_j\nu_j$, let $0<c\le1$ and $\ell\ge0$, and assume that
\[
c\,\mu_{>j}\ \le\ \nu_{>j}+\ell\qquad\text{for all }j\ge1 .
\]
Then $c\,e_2(\mu)-e_2(\nu)\le\ell\alpha$.
\end{lemma}

\begin{proof}
Pad both sequences with zeros. Put $g_0=\beta$ and $g_j=(c\mu_{>j}-\ell)_+$ for $j\ge1$. For $j\ge1$ the hypothesis gives $g_j\le\nu_{>j}$, and $g_j\le c\mu_{>j}\le\mu_{>j}$. Thus $g_1\le\beta$, and $(g_j)_{j\ge0}$ is non-increasing and vanishes for $j\ge\max(1,n)$. Hence $z_j=g_{j-1}-g_j\ge0$ ($j\ge1$) defines a finite vector $z$ with $\sum_{i\le j}z_i=\beta-g_j$ and $\sum_{i>j}z_i=g_j$, so that $e_2(z)=\sum_{j\ge1}z_jg_j$. Since $\beta-g_j\ge\beta-\nu_{>j}$, the sum of the $j$ largest entries of $z$ is at least the sum of the $j$ largest $\nu_i$, and both vectors have sum $\beta$; hence $\nu\prec z$, and $e_2(\nu)\ge e_2(z)$, because $e_2(v)=\frac12\bigl(\beta^2-\sum_iv_i^2\bigr)$ is Schur concave on vectors with sum $\beta$ \cite{Bhatia}. Since $\beta-g_j\ge\alpha-\mu_{>j}=\sum_{i\le j}\mu_i$, the partial sums $S_j=\sum_{i\le j}(z_i-\mu_i)$ are non-negative, and summation by parts against the non-increasing $g_j\ge0$ gives $\sum_{j\ge1}(z_j-\mu_j)g_j=\sum_{j\ge1}(g_j-g_{j+1})S_j\ge0$. Finally $g_j\ge c\mu_{>j}-\ell$. Hence
\[
e_2(\nu)\ \ge\ e_2(z)=\sum_{j\ge1}z_jg_j\ \ge\ \sum_{j\ge1}\mu_jg_j\ \ge\ \sum_{j\ge1}\mu_j\bigl(c\mu_{>j}-\ell\bigr)=c\,e_2(\mu)-\ell\alpha .
\]
\end{proof}

\begin{theorem}\label{thm:FWT}
Let $\rho$ be faithful and $\kappa_1=\lambda_1/\lambda_d$. If $\tau_+\le\tau_-$, then $\kappa_1x-y\le L\tau_+$; if $\tau_-\le\tau_+$, then $\kappa_1y-x\le L\tau_-$.
\end{theorem}

\begin{proof}
Let $\tau_+\le\tau_-$. By Lemma~\ref{lem:tails}, the eigenvalues $\mu_i$ of $\Delta_+$ and $\nu_j$ of $\Delta_-$ satisfy the hypothesis of Lemma~\ref{lem:seq} with $c=\kappa_1\in(0,1]$ and $\ell=L$, and $\alpha=\tau_+\le\beta=\tau_-$. Lemma~\ref{lem:seq} gives $\kappa_1x-y\le L\tau_+$. The second statement follows by exchanging $Z$ and $Z^{\ast}$.
\end{proof}

\subsection*{The inequality in every dimension}

\begin{theorem}\label{thm:C1}
For every state $\rho$ on $\mathbb C^d$ and every $Z\in M_d(\mathbb C)$,
\[
\max(\kappa x-y,\ \kappa y-x)\ \le\ \tfrac12L(\tau_++\tau_-).
\]
More precisely, if $\tau_+\le\tau_-$, then $\kappa x-y\le L\tau_+$ and $\kappa y-x\le L\max\bigl(\tau_+,\frac12(1-\kappa)\tau_-\bigr)$, and symmetrically if $\tau_-\le\tau_+$.
\end{theorem}

\begin{proof}
If $\rho$ is not faithful, then $\lambda_1=0$, $\kappa=0$, and the left sides are $-y\le0$ and $-x\le0$. Let $\rho$ be faithful. If $d=2$, then $\tr\rho^{-1}\Delta=\tr[Z^{\ast},Z]=0$ and $\rho^{-1}>0$ force $\Delta=0$ or $n_+=n_-=1$, so $x=y=0$. Let $d\ge3$, so that $\kappa\le\kappa_1$, and by symmetry let $\tau_+\le\tau_-$. By Theorem~\ref{thm:FWT} and $x\ge0$, $\kappa x-y\le\kappa_1x-y\le L\tau_+$. The second inequality of Theorem~\ref{thm:FCD} gives $\kappa y-x\le L\max(\tau_+,\frac12(1-\kappa)\tau_-)$. Both right sides are at most $\frac12L(\tau_++\tau_-)$, because $\tau_+\le\frac12(\tau_++\tau_-)$ and $\frac12(1-\kappa)\tau_-\le\frac12\tau_-$.
\end{proof}

\begin{corollary}\label{cor:C1}
Let $\rho$ be any state on $\mathbb C^d$ and $A,B$ self-adjoint, and write $e_2^{\max}$ and $e_2^{\min}$ for the larger and the smaller of $e_2(H_+)$ and $e_2(H_-)$. Then
\[
\delta\tr\abs H\ \ge\ 2\bigl(\kappa\,e_2^{\max}-e_2^{\min}\bigr),\qquad\text{hence}\qquad D\ \ge\ \Btr+2\bigl(\kappa\,e_2^{\max}-e_2^{\min}\bigr)+\delta^2 .
\]
Moreover:
\begin{enumerate}
\item if $\rho$ is faithful and $a\le b$, then $\frac{\lambda_1}{\lambda_d}\,e_2(H_+)-e_2(H_-)\le\delta a$, and the same with $+$ and $-$, and $a$ and $b$, exchanged;
\item $\kappa\,e_2(H_+)-e_2(H_-)\le\delta\max\bigl(b,\frac12(1-\kappa)a\bigr)$, and the same with $+$ and $-$, and $a$ and $b$, exchanged.
\end{enumerate}
\end{corollary}

\begin{proof}
If $D=0$, then $H=0$ and all terms vanish (Section~\ref{sec:prelim}). Let $D>0$ and use a balanced $Z$ (Definition~\ref{def:balanced}). By Section~\ref{sec:prelim}, $\Delta=2H$, so $\tau_+=2a$, $\tau_-=2b$, $x=4e_2(H_+)$, $y=4e_2(H_-)$, and $L=2\delta$ by \eqref{eq:L=2delta}. Since $(\kappa x-y)-(\kappa y-x)=(1+\kappa)(x-y)$, $\max(\kappa x-y,\kappa y-x)=4(\kappa e_2^{\max}-e_2^{\min})$, and Theorem~\ref{thm:C1} gives $4(\kappa e_2^{\max}-e_2^{\min})\le\frac12\cdot2\delta\cdot2(a+b)$, which is the first inequality because $a+b=\tr\abs H$. The second follows by \eqref{eq:product}. Dividing Theorem~\ref{thm:FWT} and Theorem~\ref{thm:FCD} by $4$ gives (1) and (2).
\end{proof}

The weighted term in Corollary~\ref{cor:C1} improves on $D\ge\Btr+\delta^2$ exactly when $\kappa\,e_2^{\max}>e_2^{\min}$. Since $\delta\tr\abs H\ge0$, the difference $\kappa\,e_2^{\max}-e_2^{\min}$ may be replaced by its positive part in both inequalities; for non-faithful $\rho$, $\kappa=0$ and the term gives no improvement.

The balanced frame is used only for $L=2\delta$: for a frame $(A_S,B_S)$ with $S\in SL_2(\mathbb R)$ that is not balanced, and $Z=A_S+iB_S$, $\tr(P+Q)=2(\Var(A_S)+\Var(B_S))\ge4\sqrt D$, so $L\ge2\delta$ and Theorem~\ref{thm:C1} gives a weaker inequality. For $\rho=\frac1dI$ one has $\kappa=1$, $T_{PQ}=0$ and $a=b$, and Corollary~\ref{cor:C1} is the inequality $\delta\tr\abs H\ge2T$ contained in Theorem~\ref{thm:W2}. In the class $\min(n_+,n_-)\le1$ one has $e_2^{\min}=0$, and Corollary~\ref{cor:C1} gives $D\ge\Btr+2\kappa T+\delta^2$; written as $\kappa e_2^{\max}-e_2^{\min}\le\delta\cdot\frac12\tr\abs H$, this is improved in Section~\ref{sec:FCA}, where the factor $\frac12\tr\abs H$ is replaced by $\min(a,b)$ in this class. For faithful $\rho$ both weights are reciprocal condition numbers: $\kappa=1/\operatorname{cond}(\wedge^2\rho)$ and $\kappa_1=\lambda_1/\lambda_d=1/\operatorname{cond}(\rho)$.

\begin{remark}\label{rem:C1-sharp}
The two weights cannot be increased on their sides.
\begin{enumerate}
\item \emph{The larger Jordan trace.} Let $d\ge4$, $\lambda_{d-1}>0$, faithful or not, and let $Z=E_{d-1,1}+E_{d,2}$ in an eigenbasis of $\rho$ (Corollary~\ref{cor:no-weight}). Then $Z$ is balanced, $L=0$, $\Delta_+=P=\operatorname{diag}(\lambda_1,\lambda_2,0,\dots,0)$ and $\Delta_-=Q=\operatorname{diag}(0,\dots,0,\lambda_{d-1},\lambda_d)$, so $\tau_-\ge\tau_+$, $y=\lambda_{d-1}\lambda_d>0$ and $x=\lambda_1\lambda_2=\kappa y$. Thus $\kappa y-x=0$, and in the inequality $\kappa y-x\le L\max(\tau_+,\frac12(1-\kappa)\tau_-)$ of Theorem~\ref{thm:C1}, as in Corollary~\ref{cor:C1}, the weight $\kappa$ cannot be replaced by a larger number. For $d=3$ the best constant in $\delta\tr\abs H\ge c\,T$ is given by Theorem~\ref{thm:d3}.
\item \emph{The smaller Jordan trace.} Let $\rho$ be faithful, $d\ge3$ and $\lambda_1<\lambda_{d-1}$. In an eigenbasis with $\rho e_l=\lambda_le_l$ take $Z=E_{d-1,1}+\varepsilon E_{1,d}$. As in the proof of Proposition~\ref{prop:W2-sharp}, $Z$ is balanced and $\Delta$ has the entries $-\lambda_{d-1}$, $\lambda_1(1-\varepsilon^2)$, $\lambda_d\varepsilon^2$ at the places $d-1$, $1$, $d$ and $0$ elsewhere; so $y=0$, $x=\lambda_1\lambda_d\varepsilon^2(1-\varepsilon^2)$, $L=\lambda_1\varepsilon^2$, $\tau_+=\lambda_1(1-\varepsilon^2)+\lambda_d\varepsilon^2$ and $\tau_-=\lambda_{d-1}$. For small $\varepsilon$, $\tau_+\le\tau_-$, and $c\,x-y\le L\tau_+$ holds if and only if
\[
c\ \le\ \frac{\lambda_1(1-\varepsilon^2)+\lambda_d\varepsilon^2}{\lambda_d(1-\varepsilon^2)}\ \longrightarrow\ \frac{\lambda_1}{\lambda_d}\qquad(\varepsilon\to0).
\]
Hence $\kappa_1$ in Theorem~\ref{thm:FWT}, and $\lambda_1/\lambda_d$ in Corollary~\ref{cor:C1}(1), cannot be replaced by a larger number.
\end{enumerate}
Since $\kappa=\kappa_1\lambda_2/\lambda_{d-1}$, by (1) and (2) the best weights on the two sides are different whenever $d\ge4$, $\lambda_{d-1}>\lambda_2\ge\lambda_1>0$.
\end{remark}

\section{Inertia at most one}\label{sec:FCA}

If $\min(n_+,n_-)\le1$, one of $x,y$ vanishes, and Theorem~\ref{thm:C1} bounds $\kappa$ times the other one by $\frac12L(\tau_++\tau_-)$. In this section we replace $\frac12(\tau_++\tau_-)$ by $\min(\tau_+,\tau_-)$. On the side of the smaller Jordan trace this is contained in Theorem~\ref{thm:FWT}; the new point is the side of the larger Jordan trace, where a rank-one argument replaces Lemma~\ref{lem:tails}.

\subsection*{Dimension three: a bound by the smaller Jordan trace}
In this section, unless stated otherwise, $\rho$ is faithful, $Z\in M_d(\mathbb C)$ is arbitrary, and we keep the notation $P,Q,\Delta,\tau_\pm,L,x,y$ of Section~\ref{sec:improved}, with $n_\pm$ the numbers of positive and negative eigenvalues of $\Delta$. Put
\[
\tau=\tr\rho^{-1}\Delta_+ .
\]
Since $\tr\rho^{-1}\Delta=\tr\,[Z^{\ast},Z]=0$, also $\tau=\tr\rho^{-1}\Delta_-$, and $\rho^{-1}\le\lambda_1^{-1}$ gives
\begin{equation}\label{eq:tau-min}
\lambda_1\tau\ \le\ \min(\tau_+,\tau_-).
\end{equation}

Assume that $n_-=1$. Let $n$ be a unit eigenvector of $\Delta$ for its negative eigenvalue and $\Theta=I-nn^{\ast}$, so that $\Theta\Delta\Theta=\Delta_+$. With the definitions of Lemma~\ref{lem:weight}, read in $\mathbb C^d$, put $u=\vr n$, $m=\vr^{-1}n/\norm{\vr^{-1}n}$, $\Pi=I-mm^{\ast}$ and $\mathcal K=\ran\Pi$, and let $\Gamma$ be the restriction of $\rho-uu^{\ast}=\vr\Theta\vr$ to $\mathcal K$, with eigenvalues $\gamma_1\ge\gamma_2\ge\dots\ge\gamma_{d-1}$. As in Step 2 of the proof of Theorem~\ref{thm:d3}, $\mathsf F=\vr|_{\ran\Theta}:\ran\Theta\to\mathcal K$ is bijective (since $\ip{\vr\theta}{\vr^{-1}n}=\ip\theta n$), $\Gamma=\mathsf F\mathsf F^{\ast}>0$, and $\Delta_+=\mathsf F^{\ast}\Delta_\Pi\mathsf F$, where $X=[Z^{\ast},Z]$ and $\Delta_\Pi$, $A_\Pi$, $B_\Pi$ are the compressions of $X$, $Z^{\ast}Z$, $ZZ^{\ast}$ to $\mathcal K$; in particular $\Delta_\Pi=A_\Pi-B_\Pi\ge0$. Finally let $M=\Pi Z\Pi$, $k=\Pi Zm$ and $r=\Pi Z^{\ast}m$, regarded on $\mathcal K$. Since $I-\Pi=mm^{\ast}$,
\begin{equation}\label{eq:AB-split}
A_\Pi=M^{\ast}M+rr^{\ast},\qquad B_\Pi=MM^{\ast}+kk^{\ast}.
\end{equation}

\begin{proposition}\label{prop:S1}
Let $\rho$ be faithful, $d\ge3$, $Z\in M_d(\mathbb C)$ and $n_-=1$. If $r=0$, then $x=0$. If $r\ne0$ and $f=r/\norm r$, then
\[
x\ \le\ \gamma_1\gamma_2\,\ip f{\Gamma^{-1}f}\,L\,\tau .
\]
\end{proposition}

\begin{proof}
\emph{Step 1.} The non-zero eigenvalues of $\Delta_+=\mathsf F^{\ast}\Delta_\Pi\mathsf F$ are those of $\Delta_\Pi^{1/2}\Gamma \Delta_\Pi^{1/2}$, so $x=\tr(\wedge^2\Gamma\cdot\wedge^2\Delta_\Pi)\le\gamma_1\gamma_2\,e_2(\Delta_\Pi)$, because $\wedge^2\Delta_\Pi\ge0$ and $\wedge^2\Gamma\le\gamma_1\gamma_2$.

\emph{Step 2.} If $r=0$, then by \eqref{eq:AB-split} $\tr \Delta_\Pi=\tr M^{\ast}M-\tr MM^{\ast}-\norm k^2\le0$, so $\Delta_\Pi=0$ and $x=0$. Let $r\ne0$, let $\Pi_f$ be the projection of $\mathcal K$ onto $\mathcal K\ominus\mathbb Cf$, and put $t=\tr(\Pi_f\Delta_\Pi)\ge0$, $d_f=\ip f{\Delta_\Pi f}$ and $w_f=\Pi_f\Delta_\Pi f$. Expanding $e_2=\frac12((\tr)^2-\tr(\cdot)^2)$ along $\mathcal K=\mathbb Cf\oplus\ran\Pi_f$,
\[
e_2(\Delta_\Pi)=d_ft-\norm{w_f}^2+e_2(\Pi_f\Delta_\Pi\Pi_f)\ \le\ d_ft+\tfrac12t^2\ \le\ t\,\tr \Delta_\Pi .
\]

\emph{Step 3.} Since $\Pi_fr=0$, \eqref{eq:AB-split} gives $\tr(\Pi_fA_\Pi)=\tr(\Pi_fM^{\ast}M)\le\tr M^{\ast}M=\tr MM^{\ast}\le\tr B_\Pi$, hence
\[
t=\tr(\Pi_fA_\Pi)-\tr(\Pi_fB_\Pi)\ \le\ \tr B_\Pi-\tr(\Pi_fB_\Pi)=\ip f{B_\Pi f}.
\]

\emph{Step 4.} We have $\tau=\tr(\Theta\rho^{-1}\Theta\cdot\mathsf F^{\ast}\Delta_\Pi\mathsf F)=\tr\bigl(\Delta_\Pi\cdot\mathsf F\,\Theta\rho^{-1}\Theta\,\mathsf F^{\ast}\bigr)$. By the Schur complement formula, the inverse of the compression of $\rho^{-1}$ to $\ran\Theta$ is $\Theta\rho\Theta-\Theta\rho\Theta^{\perp}(\Theta^{\perp}\rho\Theta^{\perp})^{-1}\Theta^{\perp}\rho\Theta\le\Theta\rho\Theta$ ($\Theta^\perp=I-\Theta$), so $\Theta\rho^{-1}\Theta\ge(\Theta\rho\Theta)^{-1}=(\mathsf F^{\ast}\mathsf F)^{-1}$ on $\ran\Theta$, and $\mathsf F\Theta\rho^{-1}\Theta\mathsf F^{\ast}\ge\mathsf F(\mathsf F^{\ast}\mathsf F)^{-1}\mathsf F^{\ast}=I_{\mathcal K}$. As $\Delta_\Pi\ge0$, $\tau\ge\tr \Delta_\Pi$.

\emph{Step 5.} By \eqref{eq:L-blocks}, $L\ge\tr\Theta Q=\tr(\vr\Theta\vr\,ZZ^{\ast})=\tr(\Gamma B_\Pi)$, and since $\ip\eta{K\eta}\le\tr K\,\norm\eta^2$ for $K\ge0$,
\[
\ip f{B_\Pi f}=\ip{\Gamma^{-1/2}f}{\Gamma^{1/2}B_\Pi\Gamma^{1/2}\,\Gamma^{-1/2}f}\ \le\ \tr(\Gamma B_\Pi)\,\ip f{\Gamma^{-1}f}\ \le\ L\,\ip f{\Gamma^{-1}f}.
\]

Combining the non-negative quantities of Steps 1--5, $x\le\gamma_1\gamma_2e_2(\Delta_\Pi)\le\gamma_1\gamma_2\,t\tr \Delta_\Pi\le\gamma_1\gamma_2\ip f{B_\Pi f}\,\tau\le\gamma_1\gamma_2\ip f{\Gamma^{-1}f}L\tau$.
\end{proof}

\begin{theorem}\label{thm:star3}
Let $d=3$, $\rho$ faithful and $Z\in M_3(\mathbb C)$ arbitrary. Then
\begin{equation}\label{eq:star3}
\max(\kappa x-y,\ \kappa y-x)\ \le\ \lambda_1L\tau ,\qquad\kappa=\frac{\lambda_1}{\lambda_3}.
\end{equation}
More precisely, if $n_-=1$, then $y=0$ and $x\le\gamma_1L\tau\le\lambda_3L\tau$, where $\gamma_1=\lambda_{\max}(\Gamma)$. The constant $\lambda_1$ in \eqref{eq:star3} and the constant $\lambda_3$ in $x\le\lambda_3L\tau$ are best possible.
\end{theorem}

\begin{proof}
If $n_-=0$, then $\Delta\ge0$ and $\tr\rho^{-1}\Delta=0$ give $\Delta=0$, and all terms vanish. If $n_+\le1$, then $x=0$ and $\kappa x-y\le0$. Since $d=3$, the remaining case for $\kappa x-y$ is $n_+=2$, $n_-=1$, where $y=0$. Here $\mathcal K$ is two-dimensional, so $\gamma_1\gamma_2\Gamma^{-1}=\adj\Gamma$ and, for a unit vector $v\in\mathcal K$ orthogonal to $f$, $\ip f{\adj\Gamma f}=\tr\Gamma-\ip f{\Gamma f}=\ip v{\Gamma v}\le\gamma_1$. Moreover $\Gamma$ is dominated by the compression of $\rho$ to $\mathcal K$ (as $\Pi\rho\Pi=\Gamma+ww^{\ast}$, Lemma~\ref{lem:weight}), so $\gamma_1\le\lambda_3$. Proposition~\ref{prop:S1} gives $x\le\gamma_1L\tau\le\lambda_3L\tau$, which is $\kappa x\le\lambda_1L\tau$. The inequality for $\kappa y-x$ follows by exchanging $Z$ and $Z^{\ast}$, which exchanges $P$ and $Q$, $x$ and $y$, replaces $\Delta$ by $-\Delta$ and leaves $L$ and $\tau$ unchanged.

For optimality take $\rho=\operatorname{diag}(\lambda_1,\lambda_2,\lambda_3)$ and $Z=E_{12}+\varepsilon E_{23}$. By the proof of Proposition~\ref{prop:W2-sharp}, $\Delta=\operatorname{diag}(-\lambda_1,\lambda_2(1-\varepsilon^2),\lambda_3\varepsilon^2)$, so $y=0$, $x=\lambda_2\lambda_3\varepsilon^2(1-\varepsilon^2)$, $L=\lambda_2\varepsilon^2$ and $\tau=1$; hence $\kappa x/(\lambda_1L\tau)=x/(\lambda_3L\tau)=1-\varepsilon^2\to1$.
\end{proof}

\subsection*{Inertia at most one in every dimension}
Without the restriction $d=3$, Proposition~\ref{prop:S1} and two lemmas on compressions of $\rho$ give a bound by $\min(\tau_+,\tau_-)$ in the class $\min(n_+,n_-)\le1$. Now let $d\ge3$, and keep the notation introduced above for $n_-=1$: $n$, $\Theta$, $m$, $\Pi$, $\mathcal K$, $\Gamma$ with eigenvalues $\gamma_1\ge\dots\ge\gamma_{d-1}$, $\mathsf F$, $\Delta_\Pi$, $A_\Pi$, $B_\Pi$, $M$, $k$, $r$ and \eqref{eq:AB-split}.

\begin{lemma}\label{lem:parts}
Assume $n_-=1$. The inverse of $\Gamma$ is the compression of $\rho^{-1}$ to $\mathcal K$, that is, $\ip e{\Gamma^{-1}e'}=\ip e{\rho^{-1}e'}$ for $e,e'\in\mathcal K$. Consequently $\gamma_1\le\lambda_d$ and $\gamma_2\le\lambda_{d-1}$.
\end{lemma}

\begin{proof}
For $e\in\mathcal K=\vr\ran\Theta$ we have $\vr\Theta\vr e\in\mathcal K$, so $\Gamma e=\vr\Theta\vr e$ and $\rho^{-1}\Gamma e=\vr^{-1}\Theta\vr e=e-\ip n{\vr e}\vr^{-1}n$. Since $\vr^{-1}n$ is a multiple of $m$, $\Pi\vr^{-1}n=0$, so $\Pi\rho^{-1}\Gamma e=e$. As $\Gamma$ is invertible on $\mathcal K$, $\Gamma^{-1}=\Pi\rho^{-1}\Pi$ on $\mathcal K$. By Cauchy interlacing for the compression of $\rho^{-1}$ to the hyperplane $\mathcal K$, the smallest and the second smallest eigenvalues of $\Gamma^{-1}$ are at least $\lambda_d^{-1}$ and $\lambda_{d-1}^{-1}$.
\end{proof}

\begin{lemma}\label{lem:D}
Let $\rho>0$ on $\mathbb C^d$ and let $f,m$ be orthonormal. Then $\lambda_1\lambda_2\ip f{\rho^{-1}f}\le\ip m{\rho m}$.
\end{lemma}

\begin{proof}
For a subspace $W$ write $\rho_W$ for the compression of $\rho$ to $W$, with $\det\rho_{\{0\}}=1$. By Cramer's rule in an orthonormal basis whose first vector is $f$, $\ip f{\rho^{-1}f}=\det\rho_{f^{\perp}}/\det\rho$. Let $\mathcal U=\{f,m\}^{\perp}$. Fischer's inequality \cite[Problem~II.5.6]{Bhatia} for the positive matrix $\rho_{f^{\perp}}$ on $f^{\perp}=\mathbb Cm\oplus\mathcal U$ gives $\det\rho_{f^{\perp}}\le\ip m{\rho m}\det\rho_{\mathcal U}$. By Cauchy interlacing the eigenvalues $\eta_1\le\dots\le\eta_{d-2}$ of $\rho_{\mathcal U}$ satisfy $\eta_i\le\lambda_{i+2}$, so $\det\rho_{\mathcal U}\le\lambda_3\cdots\lambda_d=\det\rho/(\lambda_1\lambda_2)$. Combining, $\ip f{\rho^{-1}f}\le\ip m{\rho m}/(\lambda_1\lambda_2)$.
\end{proof}

\begin{theorem}\label{thm:FCA}
Let $\rho$ be faithful, $d\ge3$, $Z\in M_d(\mathbb C)$ and $n_-=1$. Then $y=0$; if $r=0$, then $x=0$; and if $r\ne0$ and $f=r/\norm r$, then
\[
x\ \le\ \gamma_1\gamma_2\,\frac{\ip f{\rho^{-1}f}}{\ip m{\rho m}}\,L\tau_-\ \le\ \frac{\lambda_{d-1}\lambda_d}{\lambda_1\lambda_2}\,L\tau_- .
\]
Consequently, for faithful $\rho$, arbitrary $d\ge2$ and every $Z$ with $\min(n_+,n_-)\le1$,
\begin{equation}\label{eq:FCA}
\kappa\max(x,y)\ \le\ L\min(\tau_+,\tau_-),\qquad\text{in particular}\qquad \max(\kappa x-y,\ \kappa y-x)\ \le\ L\min(\tau_+,\tau_-).
\end{equation}
\end{theorem}

\begin{proof}
Since $\Delta_-$ has rank one, $y=0$, and $\Delta_-=\tau_-nn^{\ast}$.

By Proposition~\ref{prop:S1}, $x=0$ if $r=0$, and otherwise $x\le\gamma_1\gamma_2\ip f{\Gamma^{-1}f}L\tau$ with $\tau=\tr\rho^{-1}\Delta_-$. By Lemma~\ref{lem:parts}, $\ip f{\Gamma^{-1}f}=\ip f{\rho^{-1}f}$, as $f\in\mathcal K$. Next, $\tau=\tau_-\ip n{\rho^{-1}n}$, and $\ip m{\rho m}=\ip{\vr^{-1}n}{\rho\vr^{-1}n}/\norm{\vr^{-1}n}^2=1/\ip n{\rho^{-1}n}$; hence $\tau=\tau_-/\ip m{\rho m}$, which gives the first inequality. Since $f\in\mathcal K=m^{\perp}$, Lemma~\ref{lem:D} gives $\ip f{\rho^{-1}f}/\ip m{\rho m}\le1/(\lambda_1\lambda_2)$, and $\gamma_1\gamma_2\le\lambda_{d-1}\lambda_d$ by Lemma~\ref{lem:parts}.

For \eqref{eq:FCA}, let first $d\ge3$ and $n_-=1$. Then $y=0$, and the inequality just proved gives $\kappa x\le L\tau_-$. Since $\nu_{>1}=0$, Lemma~\ref{lem:tails}, applied to the tails $\mu_{>1}$ and $\nu_{>1}$, gives $\kappa_1\mu_{>1}\le L$, and Step~2 of the proof of Theorem~\ref{thm:FCD} gives $x\le\mu_{>1}\tau_+$; as $\kappa\le\kappa_1$, $\kappa x\le\kappa_1\mu_{>1}\tau_+\le L\tau_+$. If $n_+=1$, exchange $Z$ and $Z^{\ast}$, which exchanges $x$ and $y$, $\tau_+$ and $\tau_-$, and $n_+$ and $n_-$, and leaves $L$ unchanged. If $n_+=0$ or $n_-=0$, then $\Delta=0$ as in the proof of Theorem~\ref{thm:star3}. Finally, if $d=2$ and $\Delta\ne0$, then $n_+=n_-=1$ and $x=y=0$.
\end{proof}

The first bound of Theorem~\ref{thm:FCA} is attained asymptotically. In an eigenbasis of $\rho$ take distinct $i,j,k$ and $Z=E_{ij}+\varepsilon E_{jk}$. As in the proof of Proposition~\ref{prop:W2-sharp}, $\Delta$ has the entries $-\rho_i$, $\rho_j(1-\varepsilon^2)$, $\rho_k\varepsilon^2$ at the places $i,j,k$ and $0$ elsewhere, so $n_-=1$, $n=m=e_i$, $\tau_-=\rho_i$, $L=\rho_j\varepsilon^2$ and $x=\rho_j\rho_k\varepsilon^2(1-\varepsilon^2)$; moreover $r=e_j$, and $\Gamma$ is $\rho$ restricted to $e_i^{\perp}$. The first bound equals $\gamma_1\gamma_2\varepsilon^2$, so its ratio to $x$ tends to $1$ if $\rho_j$ and $\rho_k$ are the two largest eigenvalues of $\rho$ on $e_i^{\perp}$. For $d=3$ the constant $\kappa$ in \eqref{eq:FCA} is best possible (Theorem~\ref{thm:star3}).

\begin{corollary}\label{cor:FCA}
Let $\rho$ be any state and $A,B$ self-adjoint, and assume that the inertia of $H$ satisfies $\min(n_+,n_-)\le1$. Then
\[
\kappa T\ \le\ \delta\min(a,b),\qquad\text{hence}\qquad \delta\tr\abs H\ \ge\ 2\kappa T\quad\text{and}\quad D\ \ge\ \Btr+2\kappa T+\delta^2 .
\]
Consequently, for faithful $\rho$ and $d\ge3$, $2\kappa\le c^{\ast}_{\le1}(\rho)\le\frac{\lambda_1+\lambda_2}{\lambda_d}$. For $d=3$ and faithful $\rho$ the hypothesis on the inertia holds whenever $T>0$.
\end{corollary}

\begin{proof}
If $\rho$ is not faithful, then $\kappa=0$; if $D=0$, both sides vanish. Otherwise use a balanced $Z$, for which $\Delta=2H$ has the same inertia as $H$, $L=2\delta$, $\tau_+=2a$, $\tau_-=2b$, $x=4e_2(H_+)$ and $y=4e_2(H_-)$. One Jordan part of $H$ has rank at most one, so its $e_2$ vanishes and $T=\max(x,y)/4$. Now \eqref{eq:FCA} reads $4\kappa T\le2\delta\cdot2\min(a,b)$. Since $2\min(a,b)\le a+b=\tr\abs H$, the other two statements follow, the last one by \eqref{eq:product}. The lower bound for $c^{\ast}_{\le1}(\rho)$ follows, and the upper bound is Proposition~\ref{prop:upper}. For $d=3$, $\rho$ faithful and $T>0$, the inertia of $H$ is $(2,1)$ or $(1,2)$ (see the proof of Theorem~\ref{thm:d3}).
\end{proof}

For $\rho=\frac1dI$ the coefficient $2\kappa$ is the best coefficient $2$ of Corollary~\ref{cor:tracial}, and for $d=3$ it is consistent with Theorem~\ref{thm:d3}, since $2\kappa=2\lambda_1/\lambda_3\le(\lambda_1+\lambda_2)/\lambda_3$. Theorem~\ref{thm:star3} is stronger than \eqref{eq:FCA} for $d=3$, because $\lambda_1\tau\le\min(\tau_+,\tau_-)$ by \eqref{eq:tau-min}.

For $d=3$, faithful $\rho$ and $T>0$, Corollary~\ref{cor:FCA} and Theorem~\ref{thm:d3} bound $\delta$ from below by $\kappa T/\min(a,b)$ and by $cT/(a+b)$, respectively, where $c=(\lambda_1+\lambda_2)/\lambda_3$. The first is the larger exactly when $\min(a,b)/(a+b)<\lambda_1/(\lambda_1+\lambda_2)$. If $\lambda_1<\lambda_2<\lambda_3$, both strict orderings occur on the family $\rho=\operatorname{diag}(\rho_1,\rho_2,\lambda_3)$, $Z=E_{12}+\varepsilon E_{23}$ of Proposition~\ref{prop:W2-sharp}, where $\min(a,b)/(a+b)$ equals $\lambda_1/(\lambda_1+\lambda_2+\varepsilon^2(\lambda_3-\lambda_2))$ for $(\rho_1,\rho_2)=(\lambda_1,\lambda_2)$, and $(\lambda_1+s)/(\lambda_1+\lambda_2+s)$ with $s=\varepsilon^2(\lambda_3-\lambda_1)$ for $(\rho_1,\rho_2)=(\lambda_2,\lambda_1)$ and small $\varepsilon$. Hence, if $\lambda_1<\lambda_2<\lambda_3$, neither statement implies the other.

\subsection*{The corrections at the level of equal power sums}
The two-fermion corrections of Corollaries~\ref{cor:tracial-refined}, \ref{cor:C1}, \ref{cor:FCA} and Theorem~\ref{thm:d3}, which depend only on $H$, already hold for the relaxation of Proposition~\ref{prop:level2}. This does not extend to every bound by $H$ alone: for $\rho=\frac14I$ and $iC=\operatorname{diag}(3,1,-2,-2)$, Proposition~\ref{prop:WG}, applied to every pair with $[A,B]=C$, gives $\sqrt{F_\rho(C)}\ge\frac54>\frac98=N^{(2)}(C)$. Theorem~\ref{thm:W2} is not covered either, since $T_{PQ}$ is not determined by $H$ (see the example after Lemma~\ref{lem:TPQ-invariant}). For faithful $\rho$ and $C\in\mathcal V$ we keep writing $H=i\vr C\vr$, and $a,b,T,e_2^{\max},e_2^{\min}$ and the inertia $(n_+,n_-)$ for the quantities of Sections~\ref{sec:prelim}--\ref{sec:FCA} formed from $H$; they depend only on $C$. Two lemmas replace the use of $Z$.

\begin{lemma}\label{lem:e2ratio}
For $v\in\mathbb R^d$ with $v\ge0$ entrywise put $f(v)=e_2(v)/\sum_iv_i$, and $f(0)=0$. Then $f(sv)=sf(v)$ for $s\ge0$, and $0\le u\le v$ entrywise implies $f(u)\le f(v)\le f(u)+\sum_i(v_i-u_i)$.
\end{lemma}

\begin{proof}
Homogeneity is clear. If $u=0$, then $0\le f(v)\le\frac12\sum_iv_i$ because $e_2(v)\le\frac12(\sum_iv_i)^2$. Let $u\ne0$, so that the segment from $u$ to $v$ avoids $0$. At $w\ge0$, $w\ne0$, with $\sigma=\sum_iw_i$ and $r_i=w_i/\sigma$,
\[
\frac{\partial f}{\partial w_i}=\frac{(\sigma-w_i)\sigma-e_2(w)}{\sigma^2}=\tfrac12\Bigl(1-2r_i+\sum_jr_j^2\Bigr)\in[0,1],
\]
since $1-2r_i+\sum_jr_j^2\ge(1-r_i)^2\ge0$ and $\sum_jr_j^2\le1$. Integrating along the segment gives the claim.
\end{proof}

For a positive matrix $W$ we write $f(W)=f(\lambda^{\downarrow}(W))=e_2(W)/\tr W$, with $\lambda^{\downarrow}(W)$ the vector of eigenvalues in non-increasing order.

\begin{lemma}\label{lem:C}
Let $X,Y\ge0$ on $\mathbb C^d$ with $\tr X=\tr Y$ and $\tr X^2=\tr Y^2$, let $m$ be a unit vector and $\Pi=I-mm^{\ast}$, and let $G_\Pi$, $X_\Pi$, $Y_\Pi$ be the compressions of $G=X-Y$, $X$, $Y$ to $\ran\Pi$. If $G_\Pi\ge0$, then $e_2(G_\Pi)\le\tr G_\Pi\cdot\tr Y_\Pi$.
\end{lemma}

\begin{proof}
Put $t=\tr G_\Pi$, $\alpha=\ip m{Xm}$, $\beta=\ip m{Ym}$, $u=\Pi Xm$ and $v=\Pi Ym$. Expanding $e_2=\frac12\bigl((\tr)^2-\tr(\cdot)^2\bigr)$ along $\ran\Pi\oplus\mathbb Cm$ gives $e_2(X)=e_2(X_\Pi)+\alpha\tr X_\Pi-\norm u^2$ and $e_2(Y)=e_2(Y_\Pi)+\beta\tr Y_\Pi-\norm v^2$. The hypotheses give $e_2(X)=e_2(Y)$ and $\alpha-\beta=\tr Y_\Pi-\tr X_\Pi=-t$. By the formula for $e_2$ of a sum used in the proof of Lemma~\ref{lem:identity}, $e_2(G_\Pi)=e_2(X_\Pi)+e_2(Y_\Pi)-\tr X_\Pi\tr Y_\Pi+\tr(X_\Pi Y_\Pi)$; inserting $e_2(X_\Pi)$ from the two expansions, $2e_2(Y_\Pi)=(\tr Y_\Pi)^2-\tr Y_\Pi^2$, $\tr X_\Pi=\tr Y_\Pi+t$ and $\beta=\alpha+t$, one obtains
\[
e_2(G_\Pi)=\tr(G_\Pi Y_\Pi)-t\alpha+\norm u^2-\norm v^2 .
\]
Since $0\le G_\Pi\le t$, $\tr(G_\Pi Y_\Pi)\le t\tr Y_\Pi$. If $\norm u^2\le t\alpha$, the claim follows. Otherwise $u\ne0$, hence $\alpha>0$ as $X\ge0$; put $e=u/\norm u$. Positivity of the compression of $X$ to $\operatorname{span}\{e,m\}$ gives $\norm u^2=\abs{\ip e{Xm}}^2\le\alpha\ip e{X_\Pi e}$, so $\ip e{X_\Pi e}>t$. With $t_e=t-\ip e{G_\Pi e}$ this gives $t_e<\ip e{X_\Pi e}-\ip e{G_\Pi e}=\ip e{Y_\Pi e}\le\tr Y_\Pi$. Expanding $e_2(G_\Pi)$ along $\mathbb Ce$ and its complement in $\ran\Pi$, as in Step~2 of the proof of Proposition~\ref{prop:S1}, $e_2(G_\Pi)\le\ip e{G_\Pi e}\,t_e+\frac12t_e^2\le t\,t_e\le t\tr Y_\Pi$.
\end{proof}

\begin{theorem}\label{thm:dominance}
Let $\rho$ be faithful, $C\in\mathcal V$, $G=iC$, and let $X,Y\ge0$ satisfy $X-Y=G$ and $\tr X^2=\tr Y^2$. Put $\ell=\frac12\tr\rho(X+Y)-N(C)$. Then $\ell\ge0$, and:
\begin{enumerate}
\item $\kappa\,e_2(H_+)-e_2(H_-)\le\ell\max\bigl(b,\frac12(1-\kappa)a\bigr)$, and the same with $+$ and $-$, and $a$ and $b$, exchanged;
\item if $a\le b$, then $\frac{\lambda_1}{\lambda_d}e_2(H_+)-e_2(H_-)\le\ell a$, and the same with $+$ and $-$, and $a$ and $b$, exchanged;
\item $\ell\tr\abs H\ge2\bigl(\kappa\,e_2^{\max}-e_2^{\min}\bigr)$;
\item if $\min(n_+,n_-)\le1$, then $\kappa T\le\ell\min(a,b)$;
\item if $d=3$, then $\ell\tr\abs H\ge\frac{\lambda_1+\lambda_2}{\lambda_3}T$;
\item if $\rho=\frac1dI$, then $T\le\ell\mu_1$, with $\mu_1$ as in Corollary~\ref{cor:tracial-refined}.
\end{enumerate}
Consequently (1)--(6) hold with $\ell$ replaced by $N^{(2)}(C)-N(C)$, the value of Proposition~\ref{prop:level2} minus $N(C)$. For self-adjoint $A,B$ with $[A,B]=C$, $D>0$ and a balanced $Z$, the pair $(\frac12Z^{\ast}Z,\frac12ZZ^{\ast})$ is feasible with $\ell=\delta$, and (1)--(6) become Corollary~\ref{cor:C1}(2), Corollary~\ref{cor:C1}(1), the first inequality of Corollary~\ref{cor:C1}, Corollary~\ref{cor:FCA}, Theorem~\ref{thm:d3} and Corollary~\ref{cor:tracial-refined}, for faithful $\rho$.
\end{theorem}

\begin{proof}
Put $P_0=\vr X\vr$ and $Q_0=\vr Y\vr$. They are positive, $P_0-Q_0=\vr G\vr=H$, and $\ell=\frac12\tr(P_0+Q_0)-\frac12\norm{H}_1=L(P_0,Q_0)\ge0$. By Lemma~\ref{lem:blocks}, $R_0=P_0-H_+=Q_0-H_-$ has trace $\ell$. As $\tr G=0$, $\tr X=\tr Y$, and with $\tr X^2=\tr Y^2$ this gives $e_2(X)=e_2(Y)$. We write $x=e_2(H_+)$ and $y=e_2(H_-)$; in a balanced frame these are one quarter of the $x,y$ of Section~\ref{sec:improved}.

(1) The proof of Theorem~\ref{thm:FCD} uses $Z$ only through Lemma~\ref{lem:A}, and the proof of Lemma~\ref{lem:A} uses only that $\wedge^2(Z^{\ast}Z)$ and $\wedge^2(ZZ^{\ast})$ are positive with the same trace; Lemma~\ref{lem:identity} holds for all positive pairs. Since $\wedge^2(2X)$ and $\wedge^2(2Y)$ are positive with the same trace $e_2(2X)=e_2(2Y)$, Theorem~\ref{thm:FCD} holds for $P=2P_0$, $Q=2Q_0$, where $\Delta=2H$, $\tau_+=2a$, $\tau_-=2b$, $L=2\ell$ and $e_2(\Delta_\pm)=4e_2(H_\pm)$. Dividing by $4$ gives (1).

(2) Let $a\le b$. If $a=0$, then $x=0$. Let $a>0$, so $b>0$. Since $P_0\ge H$ and $P_0\ge0$, monotonicity of eigenvalues gives $\lambda^{\downarrow}(H_+)\le\lambda^{\downarrow}(P_0)$ entrywise, and likewise $\lambda^{\downarrow}(H_-)\le\lambda^{\downarrow}(Q_0)$. As in the proof of Proposition~\ref{prop:WG}, $\lambda_1\lambda^{\downarrow}(X)\le\lambda^{\downarrow}(P_0)\le\lambda_d\lambda^{\downarrow}(X)$ and $\lambda_1\lambda^{\downarrow}(Y)\le\lambda^{\downarrow}(Q_0)\le\lambda_d\lambda^{\downarrow}(Y)$. Moreover $f(X)=f(Y)$, as $e_2(X)=e_2(Y)$ and $\tr X=\tr Y>0$, and $\sum_j\bigl(\lambda^{\downarrow}_j(Q_0)-\lambda^{\downarrow}_j(H_-)\bigr)=\tr R_0=\ell$. Hence, by Lemma~\ref{lem:e2ratio},
\[
\frac{\lambda_1}{\lambda_d}\,x=\frac{\lambda_1}{\lambda_d}\,a\,f(H_+)\le\lambda_1a\,f(X)=\lambda_1a\,f(Y)\le a\,f(Q_0)\le a\bigl(f(H_-)+\ell\bigr)=\frac ab\,y+a\ell\le y+\ell a .
\]
The other statement follows by exchanging $X$ and $Y$, which replaces $G$ and $H$ by their negatives.

(3) If $d=2$, then $\tr\rho^{-1}H=\tr G=0$ forces $H=0$ or $n_+=n_-=1$, and $x=y=0$. Let $d\ge3$, so $\kappa\le\lambda_1/\lambda_d$, and by symmetry $a\le b$. By (2) and $x\ge0$, $\kappa x-y\le\ell a\le\frac12\ell(a+b)$, and by (1), $\kappa y-x\le\ell\max(a,\frac12(1-\kappa)b)\le\frac12\ell(a+b)$. As in the proof of Corollary~\ref{cor:C1}, $\max(\kappa x-y,\kappa y-x)=\kappa e_2^{\max}-e_2^{\min}$.

(4) If $H=0$, then $T=0$. Otherwise $n_+,n_-\ge1$ since $\tr\rho^{-1}H=0$; so let $n_-=1$, exchanging $X$ and $Y$ if necessary. Then $y=0$ and $T=x$, and for $d=2$, $x=0$; let $d\ge3$. If $a\le b$, then $\kappa x\le\frac{\lambda_1}{\lambda_d}x\le\ell a$ by (2). It remains to show $\kappa x\le\ell b$. Let $n$ be a unit eigenvector of $H$ for its eigenvalue $-b$, and define $\Theta$, $m$, $\Pi$, $\mathcal K$, $\mu=\ip m{\rho m}$, $\Gamma$ with eigenvalues $\gamma_1\ge\dots\ge\gamma_{d-1}$, and $\mathsf F$ from $n$ as in Section~\ref{sec:FCA}; these definitions, Lemmas~\ref{lem:parts} and \ref{lem:D}, and Steps~1 and 4 of the proof of Proposition~\ref{prop:S1} use only $n$, and remain valid with $H$ in place of $\Delta$ and the compression $G_\Pi$ of $G$ to $\mathcal K$ in place of $\Delta_\Pi$. For $\theta,\theta'\in\ran\Theta$, $\ip\theta{H\theta'}=\ip{\vr\theta}{G\vr\theta'}$ with $\vr\theta\in\mathcal K$, so $H_+=\Theta H\Theta=\mathsf F^{\ast}G_\Pi\mathsf F$ and $G_\Pi\ge0$. Step~1 gives $x\le\gamma_1\gamma_2\,e_2(G_\Pi)$, and Lemma~\ref{lem:C} gives $e_2(G_\Pi)\le t\tr Y_\Pi$ with $t=\tr G_\Pi$ and the compression $Y_\Pi$ of $Y$. By \eqref{eq:L-blocks} for $(P_0,Q_0)$, whose negative spectral projection is $nn^{\ast}$,
\[
\ell\ \ge\ \tr(\Theta Q_0)=\tr(\vr\Theta\vr\,Y)=\tr(\Gamma Y_\Pi)\ \ge\ \gamma_{d-1}\tr Y_\Pi .
\]
Step~4 gives $t\le\tr\rho^{-1}H_+$, and $\tr\rho^{-1}H_+=\tr\rho^{-1}H_-=b\ip n{\rho^{-1}n}=b/\mu$, as in the proof of Theorem~\ref{thm:FCA}. Finally $\gamma_1\gamma_2\le\lambda_{d-1}\lambda_d$ by Lemma~\ref{lem:parts}, and $\gamma_{d-1}^{-1}=\ip g{\rho^{-1}g}$ for a unit eigenvector $g\in\mathcal K$ for the largest eigenvalue of $\Gamma^{-1}$, the compression of $\rho^{-1}$ to $\mathcal K$ (Lemma~\ref{lem:parts}), so Lemma~\ref{lem:D} gives $\lambda_1\lambda_2\le\mu\gamma_{d-1}$. Combining,
\[
x\ \le\ \gamma_1\gamma_2\cdot\frac b\mu\cdot\frac\ell{\gamma_{d-1}}\ \le\ \frac{\lambda_{d-1}\lambda_d}{\lambda_1\lambda_2}\,\ell b .
\]

(5) If $T=0$, there is nothing to prove. If $T>0$, then, as in the proof of Theorem~\ref{thm:d3}, the inertia of $H$ is $(2,1)$ or $(1,2)$; exchanging $X$ and $Y$ if necessary, $n_-=1$, and we use the notation of (4), now with $\dim\mathcal K=2$. Then $T=x=\det\Gamma\det G_\Pi=\gamma_1\gamma_2e_2(G_\Pi)\le\gamma_1\gamma_2t\tr Y_\Pi\le\gamma_1t\ell$ by Lemma~\ref{lem:C} and the display in (4). Since $\Pi\rho\Pi=\Gamma+ww^{\ast}$ with $w=\Pi\vr n$ (Lemma~\ref{lem:weight}), $\gamma_1$ is at most the largest eigenvalue of the compression of $\rho$ to $\mathcal K$, so $\gamma_1\le\lambda_3$. Step~3 of the proof of Theorem~\ref{thm:d3}, which uses only $n$ and $\tr\rho^{-1}H=0$, gives $\tr\abs H=\tr\bigl((\Pi\rho\Pi+\mu\Pi)G_\Pi\bigr)$, and by the proof of Lemma~\ref{lem:weight} the smallest eigenvalue of $\Pi\rho\Pi+\mu\Pi$ on $\mathcal K$ is at least $\lambda_1+\lambda_2$; so $\tr\abs H\ge(\lambda_1+\lambda_2)t$. Hence $T\le\lambda_3\ell\tr\abs H/(\lambda_1+\lambda_2)$.

(6) For $\rho=\frac1dI$, $P_0=\frac1dX$ and $Q_0=\frac1dY$ have $e_2(P_0)=e_2(Q_0)$, so $\Xi(P_0,Q_0)=x-y$, and $\tr H=\frac1d\tr G=0$. The refined form of Theorem~\ref{thm:W1} gives $-\ell\norm{H_-}\le x-y\le\ell\norm{H_+}$, which is (6).

By Proposition~\ref{prop:level2}, $N^{(2)}(C)$ is attained, so (1)--(6) hold with $\ell=N^{(2)}(C)-N(C)$. For a balanced $Z$, $\frac12Z^{\ast}Z$ and $\frac12ZZ^{\ast}$ are unitarily equivalent, their difference is $\frac12[Z^{\ast},Z]=G$, and $\frac12\tr\rho(X+Y)=\frac14\tr(P+Q)=\sqrt D$, so $\ell=\sqrt D-N(C)=\delta$.
\end{proof}

\begin{remark}\label{rem:bestconst}
Let $\rho$ be faithful. For each inequality of Theorem~\ref{thm:dominance} consider the best constant (the largest admissible weight replacing $\kappa$ or $\lambda_1/\lambda_d$ in (1)--(4), keeping the $\kappa$ inside the maximum in (1) fixed, and the largest admissible factor multiplying $T$ in (5) and (6)) in three versions: with $\delta$ for pairs $A,B$, with $\sqrt{F_\rho(C)}-N(C)$, and with $N^{(2)}(C)-N(C)$. Since $N^{(2)}(C)-N(C)\le\sqrt{F_\rho(C)}-N(C)\le\delta$ whenever $[A,B]=C$, every constant admissible in the third version is admissible in the second and in the first; Theorem~\ref{thm:dominance} shows that the constants of these inequalities are admissible in the third. Hence, wherever a family of pairs shows that such a constant is best possible for $\delta$, it is best possible in all three versions. This applies to: the coefficient of Corollary~\ref{cor:tracial-refined} for $d\ge3$ (the family in the proof of Corollary~\ref{cor:tracial} has $\delta=T/\mu_1$ for $0<\varepsilon^2\le\frac12$), the constant $(\lambda_1+\lambda_2)/\lambda_3$ of Theorem~\ref{thm:d3}, the weight $\lambda_1/\lambda_d$ of Corollary~\ref{cor:C1}(1) when $\lambda_1<\lambda_{d-1}$ (Remark~\ref{rem:C1-sharp}(2)), the weight $\kappa$ of Corollary~\ref{cor:C1}(2), and of the first inequality of Corollary~\ref{cor:C1}, for $d\ge4$ (Remark~\ref{rem:C1-sharp}(1), where $\delta=0$), and the weight $\kappa$ of Corollary~\ref{cor:FCA} for $d=3$ (the family in the proof of Theorem~\ref{thm:star3}, which is balanced). Moreover, if $d\ge4$ and $\lambda_1=\dots=\lambda_{d-1}$, then $2\kappa=(\lambda_1+\lambda_2)/\lambda_d$, so Corollary~\ref{cor:FCA} gives $c^{\ast}_{\le1}(\rho)=2\lambda_1/\lambda_d$.
\end{remark}

\section{Commutant duality}\label{sec:dual}

\subsection*{What is dual to what}
Let $M=M_d(\mathbb C)$ act on the Hilbert--Schmidt space $\mathcal H=M_d(\mathbb C)$ by left multiplication. Its commutant $M'$ is the algebra of right multiplications. The conjugate-linear isometry $J\eta=\eta^{\ast}$ satisfies $J^2=1$ and $JxJ\eta=\eta x^{\ast}$ for $x\in M$, so that
\[
M'=JMJ,\qquad M=JM'J .
\]
This is the standard representation of $M$, and $J$ is its modular conjugation. By \emph{commutant duality} we mean the exchange of the two mutually commuting algebras $M$ and $M'$ in this representation, implemented by $J$. The two bounds $\Btr$ and $\Bv$ arise by restricting one and the same functional to $M'$ and to $M$. The duality thus concerns the algebra on which the functional is evaluated; it is not the duality of a Banach space with its dual, and it does not assert that the two bounds are equal, nor that the functional is invariant under $J$: conjugation by $J$ replaces the vectors $Z\vr$, $Z^{\ast}\vr$ used below by $\vr Z^{\ast}$, $\vr Z$, which are in general different vectors.

The algebras $M$, $M'$ and the conjugation $J$ do not depend on $\rho$, and every state, faithful or not, is represented by the vector $\xi=\vr\in\mathcal H$. The modular operator $\Delta_\rho$ is used only in the two interpolations below, where $\rho$ is faithful, so that $\xi$ is cyclic and separating; $J$ is then also the modular conjugation of $\xi$.

\subsection*{One functional, three restrictions}
For a balanced $Z$ consider the self-adjoint functional on $B(\mathcal H)$
\[
\phi_Z=\omega_{Z\xi}-\omega_{Z^{\ast}\xi},\qquad \omega_\eta(x)=\ip\eta{x\eta}.
\]

\begin{proposition}\label{prop:restrictions}
\begin{enumerate}
\item $\norm{\phi_Z}=4\sqrt D$.
\item The restriction of $\phi_Z$ to $M'$ has norm $\norm{P-Q}_1=4\sqrt{\Btr}$.
\item The restriction of $\phi_Z$ to $M$ has norm $\norm{Z\rho Z^{\ast}-Z^{\ast}\rho Z}_1=2\norm{\hat A\rho\hat B-\hat B\rho\hat A}_1$.
\item The restriction of $\phi_Z$ to $M\cap M'=\mathbb C1$ has norm $\abs{\tr(P-Q)}=2\abs{\tr\rho[A,B]}$.
\end{enumerate}
\end{proposition}

\begin{proof}
For vectors $x,y$, $\norm{xx^{\ast}-yy^{\ast}}_1^2=(\norm x^2+\norm y^2)^2-4\abs{\ip xy}^2$. Here $\norm{Z\xi}^2+\norm{Z^{\ast}\xi}^2=\tr\rho(Z^{\ast}Z+ZZ^{\ast})=4\sqrt D$ and $\ip{Z^{\ast}\xi}{Z\xi}=\tr\rho Z^2=0$, which gives (1). On $M'$, $\omega_{Z\xi}(y)=\tr(\vr Z^{\ast}Z\vr\,y)=\tr(Py)$ and similarly with $Q$, so the restriction has density $P-Q$, giving (2). On $M$, $\omega_{Z\xi}(x)=\tr(xZ\rho Z^{\ast})$, so the density is $Z\rho Z^{\ast}-Z^{\ast}\rho Z=-2i(A_S\rho B_S-B_S\rho A_S)$ with the balanced frame $Z=A_S+iB_S$; the expression $\hat A\rho\hat B-\hat B\rho\hat A$ is bilinear and alternating, hence multiplied by $\det S=1$ under the change of frame. (4) is the case $x=1$.
\end{proof}

Since restriction does not increase the norm, Proposition~\ref{prop:restrictions} yields the chain of Robertson's inequality, Hayashi's inequality \cite{Hayashi}, and a dual inequality. Put
\[
\Bv=\tfrac14\norm{\hat A\rho\hat B-\hat B\rho\hat A}_1^2 .
\]

\begin{proposition}\label{prop:dual}
For every state $\rho$ and self-adjoint $A,B$,
\[
D\ \ge\ \max\{\Btr,\Bv\}\ \ge\ \tfrac14\abs{\tr\rho[A,B]}^2 .
\]
Moreover:
\begin{enumerate}
\item For $D>0$, $D=\Bv$ if and only if $\vr Z^2\vr=0$ for the balanced $Z$; for faithful $\rho$ this is $Z^2=0$. By contrast, $D=\Btr$ if and only if $Z\rho Z=0$ (Lemma~\ref{lem:Hayashi-equality}).
\item For a pure state, $\Bv=D$.
\item For $\rho=\frac1dI$, $\Bv=\Btr$.
\item If $\rho$ is faithful and $\rho\ne\frac1dI$, then $\Bv<\Btr$ occurs, and if moreover $d\ge3$, then $\Bv>\Btr$ occurs. For $d=2$ one always has $\Bv\le D=\Btr$.
\end{enumerate}
\end{proposition}

\begin{proof}
If $D=0$, then $s\hat A\vr+t\hat B\vr=0$ for some real $(s,t)\ne0$, hence $\hat A\rho\hat B=\hat B\rho\hat A$ and $\Bv=\Btr=0$. For $D>0$ the inequalities follow from Proposition~\ref{prop:restrictions}. (1) $\norm{Z\rho Z^{\ast}-Z^{\ast}\rho Z}_1=\tr Z\rho Z^{\ast}+\tr Z^{\ast}\rho Z$ if and only if the two positive matrices are orthogonal, and by cyclicity $\tr(Z\rho Z^{\ast}\cdot Z^{\ast}\rho Z)=\norm{\vr Z^2\vr}_2^2$. (2) For $\rho=\psi\psi^{\ast}$, $\ip{Z^{\ast}\psi}{Z\psi}=\tr\rho Z^2=0$, so $\norm{Z\rho Z^{\ast}-Z^{\ast}\rho Z}_1=\norm{Z\psi}^2+\norm{Z^{\ast}\psi}^2=4\sqrt D$. (3) Both densities equal $\frac1d[Z,Z^{\ast}]$ up to sign. (4) Since $\rho$ is not scalar, there is a vector $u$ with $\rho u\notin\mathbb Cu$, hence a vector $v$ with $\ip v{\rho u}=0$ and $\ip vu\ne0$. The matrix $Z=uv^{\ast}$ satisfies $\tr\rho Z=\ip v{\rho u}=0$, $\tr\rho Z^2=\ip vu\ip v{\rho u}=0$ and $Z\rho Z=0$, so it is balanced and $D=\Btr>0$ by Lemma~\ref{lem:Hayashi-equality}, while $\vr Z^2\vr=\ip vu\,\vr uv^{\ast}\vr\ne0$, so $\Bv<D=\Btr$ by (1). If $d\ge3$, choose an orthonormal basis with $\rho_{12}\ne0$ and let $A=E_{11}$, $B=E_{22}$. Then $[A,B]=0$ and $\Btr=0$, while the $(1,2)$ entry of $\hat A\rho\hat B-\hat B\rho\hat A$ equals $\rho_{12}(1-\rho_{11}-\rho_{22})\ne0$ (as $\rho_{11}+\rho_{22}<1$ for faithful $\rho$ and $d\ge3$), so $\Bv>0=\Btr$. For $d=2$ every pair satisfies $D=\Btr$ (Section~\ref{sec:prelim}).
\end{proof}

Thus Hayashi's bound and $\Bv$ come from the restrictions of one functional to the commutant $M'$ and to the algebra $M$, respectively, and they exchange their roles: Hayashi's bound is exact on $Z\rho Z=0$ and $\Bv$ on $\vr Z^2\vr=0$. Since $\Bv$ need not vanish for commuting $A$ and $B$, it measures the non-commutativity of the triple $(A,B,\rho)$ rather than that of the observables alone, and we do not regard $D\ge\Bv$ as an uncertainty relation in the usual sense; for pure states it is an identity.

Part (2) of Proposition~\ref{prop:restrictions} is not new: it is the standard-form expression of Hayashi's term due to Ozawa \cite{Ozawa14} and Okamura--Ozawa \cite[(14)--(16)]{OkamuraOzawa}. Both restrictions are suprema over self-adjoint contractions $W$. Put $\eta_A=\hat A\xi$ and $\eta_B=\hat B\xi$ in the Hilbert--Schmidt space. Ozawa's term $D_{AB}=\frac12\tr\abs{\vr[\hat A,\hat B]\vr}$ is $\sup_W\abs{\operatorname{Im}\ip{\eta_B}{W\eta_A}}$ with $W$ acting by right multiplication, i.e.\ in $M'$ (the ancilla of the canonical purification). With $W$ acting by left multiplication, i.e.\ in $M$, one has $\tr(W\hat A\rho\hat B)=\ip{\eta_B}{W\eta_A}$ and $\tr(W\hat B\rho\hat A)=\overline{\ip{\eta_B}{W\eta_A}}$, so the same supremum is
\[
\tfrac12\norm{\hat A\rho\hat B-\hat B\rho\hat A}_1=\sup_W\abs{\operatorname{Im}\ip{\eta_B}{W\eta_A}}.
\]
The bound $D\ge\Bv$ is therefore Ozawa's construction with the roles of $M$ and $M'$ exchanged. We have not seen the comparison of the two restrictions, in particular the exchange of the equality conditions $Z\rho Z=0$ and $\vr Z^2\vr=0$, in the literature we checked, which includes \cite{Ozawa14,OkamuraOzawa}, the Nagaoka bound \cite{Nagaoka89,Nagaoka91} (whose commutator term coincides with Hayashi's) and the skew-information relations \cite{Luo03}, where the observables are separated by fractional powers of $\rho$.

In terms of $\phi_Z$, Section~\ref{sec:W} expresses the remainder $D-\Btr$ through the overlap $L(P,Q)=2\delta$ of the positive functionals $\omega_{Z\xi}|_{M'}$ and $\omega_{Z^{\ast}\xi}|_{M'}$, whose densities are $P$ and $Q$, and bounds it from below by two-fermion quantities.

\subsection*{An interpolating family}
Let $\rho$ be faithful, so that $\xi=\vr$ is cyclic and separating with modular operator $\Delta_\rho x=\rho x\rho^{-1}$, and let $0\le\alpha\le\frac12$. Put
\begin{gather*}
N_\alpha=\bigl\lVert\rho^{\alpha}\bigl(\hat A\rho^{1-2\alpha}\hat B-\hat B\rho^{1-2\alpha}\hat A\bigr)\rho^{\alpha}\bigr\rVert_1 ,\\
g_\alpha=\bigl(\operatorname{Re}\ip{\Delta_\rho^{\alpha}X\xi}{\Delta_\rho^{\alpha}Y\xi}\bigr)_{X,Y\in\{\hat A,\hat B\}},\qquad D_\alpha=\det g_\alpha .
\end{gather*}
Thus $\frac14N_0^2=\Bv$, $\frac14N_{1/2}^2=\Btr$ and $g_0=g_{1/2}=g$. The normalisation differs from that of Section~\ref{sec:prelim}: $N_\alpha$, and likewise $\mathcal N_p$ and $N_{\mathrm{am}}$ below, are full trace norms, one half of which bounds $\sqrt D$ from below, whereas the factor $\frac12$ is included in $N(C)$; thus $N_{1/2}=2N([A,B])$. Since $\Delta_\rho^{\alpha}X\xi=\rho^{\alpha}X\rho^{1/2-\alpha}$, the entries of $g_\alpha$ are $\operatorname{Re}\tr(\rho^{2\alpha}X\rho^{1-2\alpha}Y)$ (by cyclicity and complex conjugation), and a direct expansion gives
\[
g_\alpha=g-I_{2\alpha},\qquad I_p(X,Y)=-\tfrac12\tr\bigl([\rho^{p},X][\rho^{1-p},Y]\bigr),
\]
which is real for self-adjoint $X,Y$, and where $I_p(X,X)$ is the Wigner--Yanase--Dyson skew information \cite{WignerYanase,Lieb73}. So $D_\alpha$ is the determinant of the covariance matrix from which the skew-information matrix has been subtracted. For comparison, Kosaki \cite[Theorem~5]{Kosaki05} proved that $\det I_p\le D$ for $0<p<1$.

\begin{proposition}\label{prop:Nalpha}
Let $\rho$ be faithful and $0\le\alpha\le\frac12$. Then
\[
D\ \ge\ D_\alpha\ \ge\ \tfrac14\max\bigl(N_\alpha,N_{1/2-\alpha}\bigr)^2 .
\]
Moreover $g_\alpha=g_{1/2-\alpha}\le g$, and $\alpha\mapsto g_\alpha$ is convex. If $D>0$ and $0<\alpha<\frac12$, then $D_\alpha=D$ if and only if $\hat A$ and $\hat B$ commute with $\rho$.
\end{proposition}

\begin{proof}
Put $\eta_A=\Delta_\rho^{\alpha}\hat A\xi$, $\eta_B=\Delta_\rho^{\alpha}\hat B\xi$, $\zeta_\pm=\eta_A\pm i\eta_B=\rho^{\alpha}(\hat A\pm i\hat B)\rho^{1/2-\alpha}$, and $\Phi_\alpha=\omega_{\zeta_+}-\omega_{\zeta_-}$ on $B(\mathcal H)$; in a balanced frame, $\Phi_0=\phi_Z$. As in the proof of Proposition~\ref{prop:restrictions}, $\norm{\Phi_\alpha}^2=(\norm{\zeta_+}^2+\norm{\zeta_-}^2)^2-4\abs{\ip{\zeta_-}{\zeta_+}}^2=16\bigl(\norm{\eta_A}^2\norm{\eta_B}^2-(\operatorname{Re}\ip{\eta_A}{\eta_B})^2\bigr)=16D_\alpha$. On $M$ the density of $\Phi_\alpha$ is $\zeta_+\zeta_+^{\ast}-\zeta_-\zeta_-^{\ast}=-2i\rho^{\alpha}(\hat A\rho^{1-2\alpha}\hat B-\hat B\rho^{1-2\alpha}\hat A)\rho^{\alpha}$, and on $M'$ it is $\zeta_+^{\ast}\zeta_+-\zeta_-^{\ast}\zeta_-=2i\rho^{1/2-\alpha}(\hat A\rho^{2\alpha}\hat B-\hat B\rho^{2\alpha}\hat A)\rho^{1/2-\alpha}$. Hence $\norm{\Phi_\alpha|_M}=2N_\alpha$ and $\norm{\Phi_\alpha|_{M'}}=2N_{1/2-\alpha}$, and restriction does not increase the norm.

For real $s,t$ and $X=s\hat A+t\hat B$, in an eigenbasis of $\rho$ and with $\abs{X_{jk}}=\abs{X_{kj}}$,
\[
g_\alpha(X,X)=\tfrac12\sum_{j,k}\bigl(\lambda_j^{2\alpha}\lambda_k^{1-2\alpha}+\lambda_k^{2\alpha}\lambda_j^{1-2\alpha}\bigr)\abs{X_{jk}}^2 .
\]
Each coefficient is convex in $\alpha$, invariant under $\alpha\mapsto\frac12-\alpha$, and at most $\lambda_j+\lambda_k$ by the weighted arithmetic--geometric mean inequality, strictly so if $\lambda_j\ne\lambda_k$ and $0<\alpha<\frac12$. This gives $g_\alpha=g_{1/2-\alpha}$, the convexity, and $0\le g_\alpha\le g_0=g$, hence $D_\alpha\le D$. If $D>0$ and $D_\alpha=D$, then $g^{-1/2}g_\alpha g^{-1/2}\le I$ has determinant $1$, so $g_\alpha=g$; for $0<\alpha<\frac12$ the strict inequality forces $X_{jk}=0$ whenever $\lambda_j\ne\lambda_k$, for $X=\hat A,\hat B$. The converse is clear.
\end{proof}

For $\alpha=0$ the proposition is the inequality $D\ge\max\{\Btr,\Bv\}$ of Proposition~\ref{prop:dual}, and $\alpha\leftrightarrow\frac12-\alpha$ is the exchange of $M$ and $M'$ (Remark~\ref{rem:Araki}). By the last statement, for $D>0$ and $0<\alpha<\frac12$ the bound $D\ge\frac14N_\alpha^2$ is strict unless both $\hat A$ and $\hat B$ commute with $\rho$. It can nevertheless be non-trivial when both $\Btr$ and $\Bv$ vanish.

\begin{example}\label{ex:Nalpha}
Let $d=4$, $0<t<1$, $\omega=e^{2\pi i/3}$, $u=e_1+e_3+e_4$,
\[
\rho=\tfrac14I+\tfrac{t}{4\sqrt3}\bigl(e_2u^{\ast}+ue_2^{\ast}\bigr),\qquad Z=\operatorname{diag}(1,0,\omega,\bar\omega),\qquad A=\operatorname{Re}Z,\ B=\operatorname{Im}Z.
\]
The eigenvalues of $\rho$ are $\frac14(1\pm t)$, with eigenvectors $e_2\pm u/\sqrt3$, and $\frac14$ on $\operatorname{span}\{e_1,e_3,e_4\}\ominus\mathbb Cu$. Since $\tr\rho Z=\frac14(1+\omega+\bar\omega)=0$, $A$ and $B$ are centred, $\Var(A)=\Var(B)=\frac38$, $\Cov(A,B)=0$ and $D=\frac9{64}$. As $A$ and $B$ commute, $\Btr=0$. For any $s$, $\hat A\rho^{s}\hat B-\hat B\rho^{s}\hat A=\frac i2(Z\rho^{s}Z^{\ast}-Z^{\ast}\rho^{s}Z)$ and $(Z\rho^{s}Z^{\ast}-Z^{\ast}\rho^{s}Z)_{jk}=2i\operatorname{Im}(z_j\bar z_k)(\rho^{s})_{jk}$; for $s=1$ the off-diagonal entries of $\rho$ are non-zero only in row and column $2$, where $z_2=0$, so $\Bv=0$. For $0<s<1$ and $j\ne k$ in $\{1,3,4\}$, $(\rho^{s})_{jk}=-\frac13h_s$ with $h_s=4^{-s}\bigl(1-\frac12((1+t)^{s}+(1-t)^{s})\bigr)>0$ by strict concavity of $t\mapsto t^{s}$, and $Z\rho^{s}Z^{\ast}-Z^{\ast}\rho^{s}Z$ has eigenvalues $0$ (on $u$) and $\pm h_s$ on $\operatorname{span}\{e_1,e_3,e_4\}\ominus\mathbb Cu$, on which $\rho^{\alpha}=4^{-\alpha}$. Hence $N_\alpha=4^{-2\alpha}h_{1-2\alpha}$, that is,
\[
N_\alpha=\tfrac14\Bigl(1-\tfrac12\bigl((1+t)^{1-2\alpha}+(1-t)^{1-2\alpha}\bigr)\Bigr),
\]
which is positive for $0<\alpha<\frac12$, while $N_0=N_{1/2}=0$. Here $\frac14N_\alpha^2<\frac1{64}$, far below $D=\frac9{64}$: the example only shows that the family detects non-commutativity that both endpoints miss.
\end{example}

\begin{remark}\label{rem:Araki}
The vectors $\Delta_\rho^{\alpha}\hat A\xi$ and $\Delta_\rho^{\alpha}\hat B\xi$ lie in the real span of Araki's cone $V^{\alpha}_\xi=\overline{\Delta_\rho^{\alpha}M_+\xi}$ \cite{Araki74}, which interpolates between $\overline{M_+\xi}$ ($\alpha=0$), the natural cone ($\alpha=\frac14$) and $\overline{M'_+\xi}$ ($\alpha=\frac12$). The symmetry $\alpha\leftrightarrow\frac12-\alpha$ of Proposition~\ref{prop:Nalpha} is implemented by the modular conjugation $J$, which maps $V^{\alpha}_\xi$ onto $V^{1/2-\alpha}_\xi$, while $JMJ=M'$. Explicitly, $J\Delta_\rho^{\alpha}X\xi=\Delta_\rho^{1/2-\alpha}X\xi$ for self-adjoint $X\in M$, so $J$ maps the vectors $\zeta_\pm$ of the proof of Proposition~\ref{prop:Nalpha} for $\alpha$ to the vectors $\zeta_\mp$ for $\frac12-\alpha$, and hence $\Phi_\alpha(Jx^{\ast}J)=-\Phi_{1/2-\alpha}(x)$ for $x\in B(\mathcal H)$. Thus $J$ exchanges the restriction to one algebra at $\alpha$ with the restriction to the other algebra at $\frac12-\alpha$; it does not fix a single functional $\Phi_\alpha$. At $\alpha=\frac14$ the vectors $\Delta_\rho^{1/4}\hat A\xi$ and $\Delta_\rho^{1/4}\hat B\xi$ are fixed by $J$, and the restrictions of $\Phi_{1/4}$ to $M$ and to $M'$ have the same norm $2N_{1/4}$. The proof of Proposition~\ref{prop:Nalpha} uses only the explicit formula for $g_\alpha$. In terms of the modular group $\sigma_t(x)=\Delta_\rho^{it}x\Delta_\rho^{-it}$, here $\sigma_t(x)=\rho^{it}x\rho^{-it}$, one has $\Delta_\rho^{\alpha}x\xi=\sigma_{-i\alpha}(x)\xi$ for $x\in M$, so, for $y\in M$, $-i\alpha$ is an imaginary time in the strip $-1\le\operatorname{Im}z\le0$, to which $t\mapsto\varphi(y\sigma_t(x))$ with $\varphi=\omega_\xi$ extends as a bounded analytic function; it corresponds to the point $i(1-\alpha)$ of the strip $0\le\operatorname{Im}z\le1$ in the modular (KMS) condition \cite[Definition~VIII.1.1]{TakesakiII}. Moreover, if $x\in M$ and $x\xi\in V^{\alpha}_\xi$, then $\Delta_\rho^{iz}x\Delta_\rho^{-iz}$ is bounded for $0\le\operatorname{Im}z\le2\alpha$ \cite[Theorem~3\,(7)]{Araki74}.
\end{remark}

\subsection*{Splittings of the covariance}
Let $\rho$ be faithful, and work in an eigenbasis of $\rho$, $\rho e_j=\lambda_je_j$. A \emph{splitting} is a Borel function $p:(0,\infty)\to[0,1]$ with $p(t)+p(1/t)=1$. Put
\[
K_p(j,k)=\bigl((\lambda_j+\lambda_k)\,p(\lambda_j/\lambda_k)\bigr)^{1/2},\qquad a_p=K_p\circ\hat A,\quad b_p=K_p\circ\hat B,\qquad \mathcal N_p=\norm{a_pb_p^{\ast}-b_pa_p^{\ast}}_1,
\]
where $\circ$ is the Schur product of matrices in this basis. Since $\Delta_\rho$ multiplies the $(j,k)$ entry by $\lambda_j/\lambda_k$ and the $(j,k)$ entry of $X\xi$ is $X_{jk}\lambda_k^{1/2}$, one has $K_p\circ X=F_p(\Delta_\rho)X\xi$ with $F_p(t)=((1+t)p(t))^{1/2}$.

\begin{proposition}\label{prop:splitting}
Let $\rho$ be faithful and $p$ a splitting. Then:
\begin{enumerate}
\item $\operatorname{Re}\tr(a_p^{\ast}a_p)=\Var(A)$, $\operatorname{Re}\tr(a_p^{\ast}b_p)=\Cov(A,B)$, $\operatorname{Re}\tr(b_p^{\ast}b_p)=\Var(B)$;
\item $a_p^{\ast}=a_{1-p}$ and $b_p^{\ast}=b_{1-p}$;
\item $D\ge\frac14\max(\mathcal N_p,\mathcal N_{1-p})^2$;
\item for $p(t)=\frac1{1+t}$ one has $\mathcal N_p=N_0$ and $\mathcal N_{1-p}=N_{1/2}$, so the two bounds in (3) are $\Bv$ and $\Btr$; for the constant splitting $p\equiv\frac12$, $a_p$ and $b_p$ are self-adjoint and $\mathcal N_p=\mathcal N_{1-p}=\norm{[a_p,b_p]}_1=:N_{\mathrm{am}}$.
\end{enumerate}
\end{proposition}

\begin{proof}
(1) For self-adjoint $X,Y$, $\operatorname{Re}\tr\bigl((K_p\circ X)^{\ast}(K_p\circ Y)\bigr)=\sum_{j,k}(\lambda_j+\lambda_k)p(\lambda_j/\lambda_k)\operatorname{Re}(\overline{X_{jk}}Y_{jk})$, and $\operatorname{Re}(\overline{X_{jk}}Y_{jk})$ is symmetric in $(j,k)$ because $X_{kj}=\overline{X_{jk}}$ and $Y_{kj}=\overline{Y_{jk}}$. Symmetrising and using $p(t)+p(1/t)=1$, the sum is $\frac12\sum_{j,k}(\lambda_j+\lambda_k)\operatorname{Re}(\overline{X_{jk}}Y_{jk})=\operatorname{Re}\tr(\rho XY)$. (2) The $(j,k)$ entry of $(K_p\circ\hat A)^{\ast}$ is $K_p(k,j)\hat A_{jk}$, and $K_p(k,j)=K_{1-p}(j,k)$. (3) Put $\zeta_\pm=a_p\pm ib_p$ and $\Phi_p=\omega_{\zeta_+}-\omega_{\zeta_-}$ on $B(\mathcal H)$. As in the proof of Proposition~\ref{prop:Nalpha}, (1) gives $\norm{\Phi_p}=4\sqrt D$. On $M$ the density of $\Phi_p$ is $\zeta_+\zeta_+^{\ast}-\zeta_-\zeta_-^{\ast}=-2i(a_pb_p^{\ast}-b_pa_p^{\ast})$, and on $M'$ it is $\zeta_+^{\ast}\zeta_+-\zeta_-^{\ast}\zeta_-=2i(a_p^{\ast}b_p-b_p^{\ast}a_p)=2i(a_{1-p}b_{1-p}^{\ast}-b_{1-p}a_{1-p}^{\ast})$ by (2). Hence $\norm{\Phi_p|_M}=2\mathcal N_p$ and $\norm{\Phi_p|_{M'}}=2\mathcal N_{1-p}$, and restriction does not increase the norm. (4) For $p(t)=\frac1{1+t}$, $K_p(j,k)=\lambda_k^{1/2}$ and $K_{1-p}(j,k)=\lambda_j^{1/2}$, so $a_p=\hat A\vr$, $a_{1-p}=\vr\hat A$, and $\mathcal N_p=\norm{\hat A\rho\hat B-\hat B\rho\hat A}_1$, $\mathcal N_{1-p}=\norm{\vr[\hat A,\hat B]\vr}_1$. For $p\equiv\frac12$ the kernel is symmetric and (2) gives $a_p^{\ast}=a_p$, $b_p^{\ast}=b_p$.
\end{proof}

By (2), the modular conjugation satisfies $Ja_p=a_{1-p}$ and $Jb_p=b_{1-p}$; it exchanges the splittings $p$ and $1-p$, and $p\equiv\frac12$ is the only splitting that this exchange leaves unchanged.

The splittings $p_c(t)=\frac{(1-c)+ct}{1+t}$, $0\le c\le1$, form a segment from $\Bv$ ($c=0$) through the symmetric split ($c=\frac12$) to $\Btr$ ($c=1$). For $p_c$ the kernel is $K_{p_c}(j,k)^2=c\lambda_j+(1-c)\lambda_k$, so the Gram form is the inner product $\tr Y^{\ast}E_{\rho,p}(X)$ of \cite[(6.11)--(6.13)]{Hayashi} with the measure $c\delta_1+(1-c)\delta_0$: $c=1$ is the RLD and $c=\frac12$ the SLD inner product. In general $\norm{F_p(\Delta_\rho)\hat A\xi}^2$ is the quasi-entropy $S^{\hat A}_f(\rho\Vert\rho)$ of \cite[(7.9)]{HiaiPetz} with $f(t)=(1+t)p(t)$, and the condition $p(t)+p(1/t)=1$ says that its symmetrisation is the SLD inner product. The family of Proposition~\ref{prop:Nalpha} uses instead the $\lambda$-inner products $\rho^{\lambda}X\rho^{1-\lambda}$, $\lambda=2\alpha$ \cite[(6.12)]{Hayashi}, i.e.\ Kosaki's embeddings \cite[\S7]{Kosaki84}, whose symmetrisation is the Heinz mean \cite[Ch.~6]{HiaiKosaki}; this is why its ceiling is $D_\alpha$ rather than $D$. The two families share the endpoints $\Bv$ and $\Btr$. Inside the segment the bound can exceed both endpoints.

\begin{example}\label{ex:splitting}
Let $\rho=\frac18\operatorname{diag}(1,2,5)$ and
\[
A=\begin{pmatrix}1&0&-i\\0&0&0\\i&0&-1\end{pmatrix},\qquad B=\begin{pmatrix}-1&0&-i\\0&-1&0\\i&0&1\end{pmatrix}.
\]
Then $D=\frac{67}{32}$. The matrix $i(a_pb_p^{\ast}-b_pa_p^{\ast})$ has the eigenvalues $\pm\frac98,0$ for $p=p_0$, $\pm\frac{\sqrt5}2,0$ for $p=p_1$, and $\pm\frac1{32}\sqrt{738+330\sqrt5},0$ for $p\equiv\frac12$. Hence $N_0=\frac94$, $N_{1/2}=\sqrt5$ and
\[
N_{\mathrm{am}}=\tfrac1{16}\sqrt{738+330\sqrt5}=2.4010\ldots,
\]
which exceeds $N_0$ because $\sqrt5>\frac{93}{55}$, and $N_0>N_{1/2}$. So $\frac14N_{\mathrm{am}}^2>\max\{\Bv,\Btr\}$.
\end{example}

\subsection*{The symmetric split and the tracial corollary}
The symmetric split $p\equiv\frac12$ extends to arbitrary states, because its kernel does not involve the quotients $\lambda_j/\lambda_k$. For an arbitrary state $\rho$ put, in an eigenbasis of $\rho$,
\[
h_A=K\circ\hat A,\qquad h_B=K\circ\hat B,\qquad K(j,k)=\Bigl(\frac{\lambda_j+\lambda_k}2\Bigr)^{1/2},
\]
which are self-adjoint, and let
\begin{gather*}
C_{\mathrm{am}}=i[h_A,h_B],\qquad N_{\mathrm{am}}=\tr\abs{C_{\mathrm{am}}},\\
T_{\mathrm{am}}=\bigl\lvert e_2((C_{\mathrm{am}})_+)-e_2((C_{\mathrm{am}})_-)\bigr\rvert,\qquad \delta_{\mathrm{am}}=\sqrt D-\tfrac12N_{\mathrm{am}} .
\end{gather*}
For faithful $\rho$, $h_A$ and $h_B$ are the matrices $a_p$ and $b_p$ of Proposition~\ref{prop:splitting} for $p\equiv\frac12$, and $N_{\mathrm{am}}$ is the quantity defined there. The expression of the symmetrised covariance as a Hilbert--Schmidt inner product, $\Cov(A,B)=\tr(h_Ah_B)$ with $h_A=E_{\rho,s}^{1/2}(\hat A)$ and $E_{\rho,s}(X)=\frac12(\rho X+X\rho)$, is the SLD inner product of \cite[(6.8), (6.13)]{Hayashi}; in an eigenbasis of $\rho$ the square root is the Schur multiplication by $\bigl(\sqrt{(\lambda_j+\lambda_k)/2}\bigr)_{jk}$, cf.\ \cite[(1.1)]{HiaiKosaki} and \cite[Eq.~(7) of arXiv:0712.1208v1]{GHP09}. Applied to $h_A,h_B$, the proof of \cite[(7.28) and Exercise~7.15]{Hayashi} with $\sqrt\rho$ replaced by $I$ gives $D\ge\frac14N_{\mathrm{am}}^2$, and Theorem~\ref{thm:W1} gives the additional term $2T_{\mathrm{am}}+\delta_{\mathrm{am}}^2$.

\begin{theorem}\label{thm:symmetric}
Let $\rho$ be any state on $\mathbb C^d$ and $A,B$ self-adjoint. Then $\delta_{\mathrm{am}}\ge0$, $\delta_{\mathrm{am}}N_{\mathrm{am}}\ge2T_{\mathrm{am}}$, and hence
\[
D\ \ge\ \tfrac14N_{\mathrm{am}}^2+2T_{\mathrm{am}}+\delta_{\mathrm{am}}^2 .
\]
For $\rho=\frac1dI$ this is Corollary~\ref{cor:tracial}. If $\rho$ is faithful and $d\ge3$, the coefficient $2$ is best possible, with or without the term $\delta_{\mathrm{am}}^2$.
\end{theorem}

\begin{proof}
As in Proposition~\ref{prop:splitting}(1), whose computation does not use faithfulness for this kernel, $\tr h_A^2=\Var(A)$, $\tr h_Ah_B=\Cov(A,B)$ and $\tr h_B^2=\Var(B)$; so the Gram matrix of $(h_A,h_B)$ in the real Hilbert--Schmidt inner product is $g$. If $D=0$, then $h_A,h_B$ are linearly dependent, $C_{\mathrm{am}}=0$ and the claims reduce to $0\ge0$. Let $D>0$, take $S\in SL_2(\mathbb R)$ with $S^{\top}gS=\sqrt D\,I$ (Lemma~\ref{lem:balanced}), and put $(h_{A,S},h_{B,S})=(h_A,h_B)S$ and $Y=h_{A,S}+ih_{B,S}$. Then $\tr h_{A,S}^2=\tr h_{B,S}^2=\sqrt D$, $\tr h_{A,S}h_{B,S}=0$ and $[h_{A,S},h_{B,S}]=[h_A,h_B]$. Let $P=Y^{\ast}Y$ and $Q=YY^{\ast}$. Then $\tr(P+Q)=2\tr(h_{A,S}^2+h_{B,S}^2)=4\sqrt D$ and $P-Q=2i[h_A,h_B]=2C_{\mathrm{am}}$, so $\norm{P-Q}_1=2N_{\mathrm{am}}$ and $L(P,Q)=2\delta_{\mathrm{am}}$, which is non-negative by Lemma~\ref{lem:blocks}. The matrices $P$ and $Q$ are unitarily equivalent, so $e_2(P)=e_2(Q)$ and $\tr(P-Q)=0$, i.e.\ $\tau_+=\tau_-=N_{\mathrm{am}}$; moreover $e_2((P-Q)_\pm)=4e_2((C_{\mathrm{am}})_\pm)$. Theorem~\ref{thm:W1} gives $4T_{\mathrm{am}}\le2\delta_{\mathrm{am}}N_{\mathrm{am}}$, and $D=(\frac12N_{\mathrm{am}}+\delta_{\mathrm{am}})^2=\frac14N_{\mathrm{am}}^2+\delta_{\mathrm{am}}N_{\mathrm{am}}+\delta_{\mathrm{am}}^2$.

For $\rho=\frac1dI$, $K$ is the constant $d^{-1/2}$, $h_A=d^{-1/2}\hat A$, $h_B=d^{-1/2}\hat B$ and $C_{\mathrm{am}}=\frac id[A,B]=H$, so $N_{\mathrm{am}}=2\sqrt{\Btr}$, $T_{\mathrm{am}}=T$ and $\delta_{\mathrm{am}}=\delta$.

For sharpness let $\rho$ be faithful, $d\ge3$, and $Y_\varepsilon=E_{12}+\varepsilon E_{23}$ in an eigenbasis of $\rho$. Put $A=K^{\circ-1}\circ\frac12(Y_\varepsilon+Y_\varepsilon^{\ast})$ and $B=K^{\circ-1}\circ\frac1{2i}(Y_\varepsilon-Y_\varepsilon^{\ast})$, where $K^{\circ-1}$ is the entrywise inverse of $K$. These are self-adjoint with zero diagonal, so $\tr\rho A=\tr\rho B=0$, $\hat A=A$, $\hat B=B$, and $h_A+ih_B=Y_\varepsilon$. Here $\tr Y_\varepsilon^2=0$, $Y_\varepsilon^{\ast}Y_\varepsilon=\operatorname{diag}(0,1,\varepsilon^2,0,\dots,0)$ and $Y_\varepsilon Y_\varepsilon^{\ast}=\operatorname{diag}(1,\varepsilon^2,0,\dots,0)$, so $S=I$, $\sqrt D=\frac12(1+\varepsilon^2)$, $P-Q=\operatorname{diag}(-1,1-\varepsilon^2,\varepsilon^2,0,\dots,0)$, $N_{\mathrm{am}}=1$, $\delta_{\mathrm{am}}=\frac12\varepsilon^2$ and $T_{\mathrm{am}}=\frac14\varepsilon^2(1-\varepsilon^2)$. Hence
\[
\frac{D-\frac14N_{\mathrm{am}}^2-\delta_{\mathrm{am}}^2}{T_{\mathrm{am}}}=\frac2{1-\varepsilon^2},\qquad \frac{D-\frac14N_{\mathrm{am}}^2}{T_{\mathrm{am}}}=\frac{2+\varepsilon^2}{1-\varepsilon^2},
\]
independently of $\rho$, and both tend to $2$.
\end{proof}

Corollary~\ref{cor:tracial} is thus a statement about pairs of self-adjoint matrices, and the symmetric split carries it to every state. Hayashi's split does not: with $p(t)=\frac t{1+t}$ the vectors are $\vr\hat A$, $\vr\hat B$, the analogues of $N_{\mathrm{am}}$ and $T_{\mathrm{am}}$ are $2\sqrt{\Btr}$ and $T$, and by Corollary~\ref{cor:no-weight} no inequality $D\ge\Btr+cT$ with $c>0$ holds for $d\ge4$ and $\rho\ne\frac1dI$ of rank at least two. The price is the leading term: $\frac14N_{\mathrm{am}}^2$ and $\Btr$ are not comparable. The former is larger in Example~\ref{ex:splitting}, while for $d=2$, $\rho=\operatorname{diag}(\lambda_1,\lambda_2)$ and the Pauli matrices $A=\sigma_x$, $B=\sigma_z$ one finds $\frac14N_{\mathrm{am}}^2=2\lambda_1\lambda_2(\sqrt{\lambda_1}+\sqrt{\lambda_2})^2\le4\lambda_1\lambda_2=\Btr=D$, with equality for faithful $\rho$ only if $\lambda_1=\lambda_2$. As for $\Bv$, $N_{\mathrm{am}}$ need not vanish for commuting $A$ and $B$ when $d\ge3$. For instance, let $\rho=\operatorname{diag}(\lambda_1,\lambda_2,\lambda_3)$ be faithful with $\lambda_1\ne\lambda_2$, $A=E_{11}+E_{22}$ and $B=E_{12}+E_{21}$. Then $[A,B]=0$, whereas the first two diagonal entries of $\hat A$ are $\lambda_3$, and
\[
[h_A,h_B]_{12}=\lambda_3\bigl(\sqrt{\lambda_1}-\sqrt{\lambda_2}\bigr)\sqrt{\tfrac12(\lambda_1+\lambda_2)}\ \ne\ 0 .
\]
We therefore do not regard Theorem~\ref{thm:symmetric} as an uncertainty relation in the usual sense.

As for $\rho=\frac1dI$ (Corollary~\ref{cor:tracial-refined} and Remark~\ref{rem:symmetric-spectrum}), the refined form of Theorem~\ref{thm:W1} and monotonicity of eigenvalues give more.

\begin{proposition}\label{prop:symmetric-refined}
Let $\rho$ be any state and $A,B$ self-adjoint, let $x_1\ge\dots\ge x_d$ and $y_1\ge\dots\ge y_d$ be the eigenvalues of $(C_{\mathrm{am}})_+$ and $(C_{\mathrm{am}})_-$, and let $\mu_{\mathrm{am}}$ be the largest eigenvalue of that Jordan part of $C_{\mathrm{am}}$ whose $e_2$ is the larger one (either part if the two values agree). Then, with $T_{\mathrm{am}}/\mu_{\mathrm{am}}=0$ when $T_{\mathrm{am}}=0$,
\[
\delta_{\mathrm{am}}\ \ge\ \frac{T_{\mathrm{am}}}{\mu_{\mathrm{am}}}\qquad\text{and}\qquad \sqrt D\ \ge\ \sum_j\max(x_j,y_j)=\tfrac12N_{\mathrm{am}}+\tfrac12\sum_j\abs{x_j-y_j}.
\]
Since $\tr C_{\mathrm{am}}=0$, $\mu_{\mathrm{am}}\le\frac12N_{\mathrm{am}}$, so the first inequality implies $\delta_{\mathrm{am}}N_{\mathrm{am}}\ge2T_{\mathrm{am}}$.
\end{proposition}

\begin{proof}
If $D=0$, then $C_{\mathrm{am}}=0$. Otherwise let $P=Y^{\ast}Y$ and $Q=YY^{\ast}$ be as in the proof of Theorem~\ref{thm:symmetric}: they are unitarily equivalent, $P-Q=2C_{\mathrm{am}}$, $\tr(P+Q)=4\sqrt D$ and $L(P,Q)=2\delta_{\mathrm{am}}$. In particular $\tr C_{\mathrm{am}}=0$ and $e_2(P)=e_2(Q)$, so the first inequality follows from the refined form of Theorem~\ref{thm:W1} as in the proof of Corollary~\ref{cor:tracial-refined}. As in Remark~\ref{rem:symmetric-spectrum}, $\lambda^{\downarrow}_j(P)=\lambda^{\downarrow}_j(Q)\ge2\max(x_j,y_j)$, so $4\sqrt D=2\tr P\ge4\sum_j\max(x_j,y_j)$; and $\sum_j(x_j+y_j)=N_{\mathrm{am}}$.
\end{proof}

\begin{remark}\label{rem:theta}
The symmetric split and Hayashi's split are also the ends of a path of splittings that can be written with self-adjoint matrices. Let $\rho$ be faithful and $0\le\theta\le1$, and in an eigenbasis of $\rho$ put $m_\theta(j,k)=\bigl((\lambda_j+\lambda_k)/(\lambda_j^{\theta}+\lambda_k^{\theta})\bigr)^{1/2}$, $A_\theta=m_\theta\circ\hat A$ and $B_\theta=m_\theta\circ\hat B$, which are self-adjoint. Then
\[
\sqrt D\ \ge\ \tfrac12\tr\bigl\lvert\rho^{\theta/2}[A_\theta,B_\theta]\rho^{\theta/2}\bigr\rvert .
\]
For $\theta=0$, $A_0=h_A$, $B_0=h_B$, and this is $\sqrt D\ge\frac12N_{\mathrm{am}}$; for $\theta=1$, $A_1=\hat A$, $B_1=\hat B$, and this is Hayashi's relation. The inequality is a special case of Proposition~\ref{prop:splitting}(3). Indeed, $q_\theta(t)=t^{\theta}/(1+t^{\theta})$ satisfies $q_\theta(t)+q_\theta(1/t)=1$, and
\[
K_{q_\theta}(j,k)^2=(\lambda_j+\lambda_k)\,\frac{\lambda_j^{\theta}}{\lambda_j^{\theta}+\lambda_k^{\theta}}=\lambda_j^{\theta}\,m_\theta(j,k)^2 .
\]
The factor $\lambda_j^{\theta/2}$ depends on the row index, so it is a left multiplication: $a_{q_\theta}=\rho^{\theta/2}A_\theta$ and $b_{q_\theta}=\rho^{\theta/2}B_\theta$. Hence $a_{q_\theta}b_{q_\theta}^{\ast}-b_{q_\theta}a_{q_\theta}^{\ast}=\rho^{\theta/2}[A_\theta,B_\theta]\rho^{\theta/2}$, whose trace norm is $\mathcal N_{q_\theta}$. The splittings $1-q_\theta$ give, in the same way, a path from the symmetric split to $\Bv$.
\end{remark}

\section{Remarks}\label{sec:remarks}

\begin{remark}[Commuting pairs]
For commuting $P,Q$, i.e.\ non-negative vectors $p,q\in\mathbb R^d$, Theorem~\ref{thm:W1} is the elementary inequality
\[
\Bigl\lvert e_2\bigl((p-q)_+\bigr)-e_2\bigl((p-q)_-\bigr)-e_2(p)+e_2(q)\Bigr\rvert\le\Bigl(\sum_i\min(p_i,q_i)\Bigr)\max\Bigl(\sum_i(p_i-q_i)_+,\ \sum_i(p_i-q_i)_-\Bigr),
\]
and its example of equality is commutative. The non-commutative content of the proof is that only the diagonal blocks of $P+Q-\abs{P-Q}$ enter.
\end{remark}

\begin{remark}[A finite-dimensional correction]
For $\rho=\frac1dI$ and $G=i[A,B]$, $T=\frac1{2d^2}\abs{\tr(G\abs G)}\le\frac1{2d}\cdot\frac1d\tr G^2$, whereas $D$ and $\Btr$ are of order one when the normalised mixed moments (with respect to $\frac1d\tr$) of $\hat A,\hat B,G$ are held fixed, with $D>0$ and $G\ne0$ (for $\Btr$ the moments of $G$ of orders two and four suffice, since $\frac1d\tr\abs G\ge(\frac1d\tr G^2)^{3/2}(\frac1d\tr G^4)^{-1/2}$). Thus $T/D=O(\frac1d)$ in this regime, and so is the gain $T/a$ over $\sqrt{\Btr}$ in the equivalent form $\delta\ge T/a$ of Corollary~\ref{cor:tracial} (by \eqref{eq:product}). This does not apply to the refined forms. For $d=3k$ and $i[A,B]=\operatorname{diag}(2,\dots,2,-1,\dots,-1)$ with $k$ entries $2$ and $2k$ entries $-1$, one has $\frac12\tr\abs H=\frac23$, $T=\frac1{9k}$ and $T/a=\frac1{6k}$, whereas $\mu_1=\frac1d$ and $T/\mu_1=\frac13$ in Corollary~\ref{cor:tracial-refined}, and the gain $\frac12\sum_j\abs{x_j-y_j}$ of Proposition~\ref{prop:WG} is also $\frac13$, for every $k$. We make no claim about II$_1$ factors.
\end{remark}

\begin{remark}[General von Neumann algebras]
Proposition~\ref{prop:restrictions} uses only the standard form. For a von Neumann algebra $M$ with a cyclic and separating unit vector $\xi$ and bounded self-adjoint $A,B\in M$, let $\hat A,\hat B$ be centred with respect to $\omega_\xi$, assume that the determinant $D$ of their covariance matrix is positive, and let $Z=A_S+iB_S$ with $(A_S,B_S)=(\hat A,\hat B)S$, $S\in SL_2(\mathbb R)$, be balanced, i.e.\ $\ip{\xi}{Z^2\xi}=0$ (such $S$ exists as in Lemma~\ref{lem:balanced}). Then the functional $\phi_Z=\omega_{Z\xi}-\omega_{Z^{\ast}\xi}$ and its restrictions to $M$, $M'$ and $M\cap M'$ are defined without any domain issue, and the chain $\norm{\phi_Z}\ge\norm{\phi_Z|_{M'}},\norm{\phi_Z|_{M}}$ persists, with the trace norms of Section~\ref{sec:dual} replaced by norms of normal functionals. For a factor the restriction to $M\cap M'$ gives Robertson's term; in general the centre is larger, and the restriction to it has norm at least $\abs{\phi_Z(1)}$ and at most both $\norm{\phi_Z|_{M'}}$ and $\norm{\phi_Z|_{M}}$, so it gives a bound between Robertson's and both $\Btr$ and $\Bv$. We do not treat unbounded observables, for which domain questions arise; Okamura and Ozawa \cite{OkamuraOzawa} also state their bounds for bounded $A,B\in M$.
\end{remark}

\noindent\textit{Comparison with ordered layerings.}
For the comparison in Section~\ref{sec:intro}, let $C=[A,B]\ne0$ and write $a_1\ge\cdots\ge a_m>0$ for the positive eigenvalues of $F$ and $b_1\ge\cdots\ge b_n>0$ for the absolute values of its negative eigenvalues,
where $F=iC$ or $F=-iC$ is chosen so that $e_2(a)\ge e_2(b)$.
The notation in this comparison is local.
Put $p_*=\sum a_j=\sum b_i$ and $\mu=a_1$.

We recall the bound of \cite{ErikssonMn}. Choose integers $v_1,\dots,v_n\ge0$ with $\min_iv_i=0$ and place $-b_i$ at level $v_i$. For $l\ge1$ the capacity of level $l$ is the number $\#\{i:v_i<l\}$ of the $-b_i$ at lower levels. Place $a_1,a_2,\dots$, in this order, at the levels $1,2,\dots$, filling each level to its capacity before passing to the next one; only the last level used, $\ell_{\max}$, may remain partly empty. The choice is admissible if $v_i\le\ell_{\max}$ for all $i$ \cite[Definition~3.1]{ErikssonMn}. If $a_j$ is placed at level $t_j$, the cost is
\[
 \sum_j t_ja_j-\sum_i v_ib_i
\]
\cite[Lemma~2.1]{ErikssonMn}. By \cite[Theorem~1]{ErikssonMn}, for every matrix $W$ with $[W,W^{\ast}]=2F$, the number $\frac12\tr W^{\ast}W$ is at least the cost of every admissible choice. Let $L_*$ be the maximum of these costs.
We claim
\[
 L_*\ge p_*+\frac{\sum_i b_i^2-\sum_j a_j^2}{2\mu}
       =p_*+\frac{e_2(a)-e_2(b)}{\mu}.
\]
Set $u_i=(b_1-b_i)/\mu$ and assign the $a_j$ in decreasing order
to the first $m$ slots of the increasing multiset
$\{u_i+k:1\le i\le n,\ k=1,2,\ldots\}$, breaking ties arbitrarily.
Let $a_{ik}$ be the entry assigned to slot $(i,k)$, zero for an
unused slot, and $S_i=\sum_k a_{ik}$.
Let $r$ be the value of the $m$th slot. Then $r\ge b_1/\mu$:
indeed, the number of slots strictly below $b_1/\mu$ is
\[
 \sum_i\#\{k\in\mathbb N:k\ge1,\ k<b_i/\mu\}
 < \sum_i b_i/\mu=p_*/\mu\le m.
\]
For $0\le t<1$, put $v_i=\lfloor u_i+t\rfloor$, and place the entry
in slot $(i,k)$ at level $v_i+k=\lfloor u_i+k+t\rfloor$. We check that this is an
admissible choice. Since $u_1=0$, $\min_i v_i=0$. The slots at level $l$ are the
$(i,k)$ with $k=l-v_i\ge1$, so there are $\#\{i:v_i<l\}$ of them, which is the capacity.
Rounding preserves the weak order of the slots, so the first $m$ slots fill the levels
$1,2,\dots$ one after the other, up to the level $\ell_{\max}=\lfloor r+t\rfloor$ of the $m$th slot, and the $a_j$ are
placed in decreasing order; ties within a level do not affect the cost. Finally
$u_i<b_1/\mu\le r$ gives $v_i\le\ell_{\max}$. The cost of this choice is
$\sum_{i,k}(v_i+k)a_{ik}-\sum_i v_i b_i$.
Since $\int_0^1\lfloor u+t\rfloor\,dt=u$, averaging in $t$ gives
\[
 L_*\ge p_*+\sum_{i,k}(k-1)a_{ik}+\sum_i u_i(S_i-b_i).
\]
Since $\sum_{h<k}a_{ih}\le(k-1)\mu$, the middle sum is at least
$(\sum_i S_i^2-\sum_j a_j^2)/(2\mu)$. Since $\sum_i(S_i-b_i)=0$, the last sum is $\sum_i(b_i^2-b_iS_i)/\mu$. Substitution yields the
claimed bound with the additional nonnegative term
$\sum_i(S_i-b_i)^2/(2\mu)$. For $\rho=I/d$ we have $\frac12\tr\abs H=p_*/d$, $\mu_1=\mu/d$ for the chosen sign and $T=(e_2(a)-e_2(b))/d^2$. In a centred balanced frame take $W=Z^\ast$ for $F=iC$ and $W=Z$ for $F=-iC$. Then $[W,W^\ast]=2F$ and $\tr(W^\ast W)/2=d\sqrt D$. Thus \cite[Theorem~1]{ErikssonMn} gives $d\sqrt D\ge L_*$ for every pair with commutator $C$. Hence $L_*/d$ dominates the right side of Corollary~\ref{cor:tracial-refined}.

The same comparison applies to the symmetric split of an arbitrary state. Let $C_{\mathrm{am}}\ne0$, so that $D>0$, and take $F=\pm C_{\mathrm{am}}$ in the comparison, with the sign chosen as above. The matrix $Y$ of the proof of Theorem~\ref{thm:symmetric} satisfies $[Y^{\ast},Y]=2C_{\mathrm{am}}$ and $\frac12\tr Y^{\ast}Y=\sqrt D$. With $W=Y^{\ast}$ for $F=C_{\mathrm{am}}$ and $W=Y$ for $F=-C_{\mathrm{am}}$, \cite[Theorem~1]{ErikssonMn} and the claim give
\[
 \sqrt D\ \ge\ L_*\ \ge\ \tfrac12N_{\mathrm{am}}+\frac{T_{\mathrm{am}}}{\mu_{\mathrm{am}}},
\]
so the ordered-layering bound also dominates the first inequality of Proposition~\ref{prop:symmetric-refined}. This concerns $C_{\mathrm{am}}$ only. It does not apply to $H$ itself when $\rho$ is not tracial, because $P=\vr Z^{\ast}Z\vr$ and $Q=\vr ZZ^{\ast}\vr$ need not then be unitarily equivalent.

\begin{remark}[Scope of the numerical checks]
The finite-dimensional identities and inequalities stated in this paper were also tested numerically on random and adversarial samples in dimensions $2\le d\le6$; the tests found no violation beyond rounding. They are not used in any proof or example; the values in Remark~\ref{rem:P39} are exact or rounded evaluations at the stated matrices.
\end{remark}

\raggedbottom

\end{document}